\documentclass[11pt,a4paper]{amsart}
\usepackage[margin=3cm]{geometry}
\usepackage{amsmath,amssymb,amsthm}
\usepackage{tikz}
\usepackage{booktabs}
\usepackage{longtable}
\usepackage[utf8]{inputenc}
\IfFileExists{lmodern.sty}{\usepackage[T1]{fontenc}\usepackage{lmodern}}{}
\usepackage{enumitem}
\setlist[enumerate,1]{label=\upshape(\arabic*), ref=\arabic*}
\usepackage{microtype}
\usepackage{url}
\usepackage[hidelinks]{hyperref}

\newcommand{\R}{\mathbb{R}}
\newcommand{\Z}{\mathbb{Z}}

\newcommand{\cR}{\mathcal{R}}

\theoremstyle{plain}
\newtheorem{theorem}{Theorem}[section]
\newtheorem{lemma}[theorem]{Lemma}
\newtheorem{corollary}[theorem]{Corollary}

\newtheorem{fact}[theorem]{Fact}

\theoremstyle{definition}
\newtheorem{definition}[theorem]{Definition}

\theoremstyle{remark}
\newtheorem{remark}[theorem]{Remark}
\theoremstyle{plain}
\newcommand{\namedthmname}{}
\newtheorem*{namedthmx}{\namedthmname}
\newenvironment{namedtheorem}[1]{\renewcommand{\namedthmname}{#1}\begin{namedthmx}}{\end{namedthmx}}

\title{A proof of Miller's conjecture}
\author{Philipp Hieronymi}
\address{Mathematisches Institut, Universit\"at Bonn\\ Endenicher Allee 60, 53115 Bonn, Germany}
\email{hieronymi@math.uni-bonn.de} 
\author{Erik Walsberg} 

\address{Department of Mathematics, Universit\"at Wien\\ Kolingasse 14--16, 1090 Wien, Austria}
\email{erik.walsberg@gmail.com}
\date{\today}
\begin{document}
\maketitle

\section*{Abstract}
We prove the Miller conjecture on first-order expansions of the real field.
Let $\mathcal{R}$ be an expansion of the real field that does not define $\mathbb{Z}$ (equivalently: does not define every projective subset of every $\mathbb{R}^n$).
We show that the open core of $\mathcal{R}$ satisfies the maximal generalization of o-minimality: every definable set is the union of an open set and a nowhere dense set.
The proof goes through an infinitary cell decomposition for definable sets in the open core.
It follows that topological and Assouad dimensions coincide on such sets, answering a question of Hieronymi and Miller.


\section{Introduction}\label{sec:1} 
The contrasting theorems of G\"odel and Tarski are foundational to mathematical logic.
G\"odel proved the incompleteness theorem; it follows as a byproduct that definable sets in $(\Z, +, \cdot)$ are extraordinarily complex.
Tarski showed that $(\R, +, \cdot)$ is decidable; it follows as a byproduct  that definable sets in the real field are remarkably tame.
Later work by descriptive set theorists showed that definable sets in $(\R, +, \cdot, \mathbb{Z})$ are even more complex than those in $(\Z, +, \cdot)$.
By now-routine coding arguments this structure defines every Borel subset of every $\R^n$, and hence that the definable sets are exactly the projective sets.
Even basic properties of definable sets in this structure, such as Lebesgue measurability, are independent of $\mathrm{ZFC}$.
It is natural to ask which expansions of $(\R, +, \cdot)$ lie in between these two extremes.

Van den Dries wished to show that definable sets in $(\R, +, \cdot, \exp)$ are as geometrically tame as those in $(\R, +, \cdot)$.
He reduced this to showing that definable subsets of $\R$ satisfy strong tameness properties~\cite{vdD84}.
Through the work of Pillay and Steinhorn~\cite{PS86}, this developed into the theory of o-minimal expansions, i.e. expansions of $(\R, +, \cdot)$ in which every definable subset of $\R$ either has interior or is finite.
About ten years later, Wilkie showed that $(\R, +, \cdot, \exp)$ is indeed o-minimal~\cite{Wilkie1996}.
This led to a spectacular series of results, continuing into the present day, showing that many natural expansions are o-minimal.
In recent years o-minimality  has found  applications in arithmetic geometry, starting with the counting theorem of Pila and Wilkie \cite{PW06} and Pila's proof \cite{P11} of the Andr\'e--Oort conjecture for $\mathbb{C}^{n}$, and in Hodge theory, for instance in the work of Bakker, Klingler and Tsimerman \cite{BKT20} on the algebraicity of Hodge loci. However, o-minimality excludes every set with infinitely many connected components, such as discrete sequences and Cantor sets.
In an influential paper, Miller~\cite{M05} proposed to look for tameness beyond o-minimality.
An important example of such tameness had already been provided by van den Dries~\cite{vanDenDries1985PowersOfTwo}: definable sets in $(\R, +, \cdot, \lambda^\Z)$ are geometrically tame.
(Here $\lambda^\Z$ is the set of integer powers of some fixed $\lambda > 1$.)
The same technique covers the expansion of $(\R, +, \cdot)$ by a logarithmic spiral.

Miller boldly proposed that definable sets in any expansion of $(\R, +, \cdot)$ that does not define $\Z$ should be tame.
The breakthrough result in this direction is due to Hieronymi~\cite{H10}.
Answering a question of van den Dries, he showed that $(\R, +, \cdot, \lambda^\Z, \eta^\Z)$ defines $\Z$ whenever $\lambda, \eta > 1$ are not rational powers of each other.
He proved this as a consequence of a general result: any expansion that defines a closed discrete $D \subseteq \R$ and a function $D^n \to \R$ with somewhere dense image defines $\Z$.
This opened the door to a series of results culminating in the present work.
For example, if an expansion of the real field does not define $\mathbb{Z}$, then by \cite{FHM13} every nowhere dense bounded definable subset of $\mathbb{R}$ has Minkowski dimension zero, and by \cite{HM20} the topological dimension and the Assouad dimension coincide on all projections of closed definable sets.
The latter result essentially shows that any expansion that defines a fractal subset of $\R^n$ must define $\Z$.

These results concern special classes of definable sets, and they cannot be extended to all definable sets. For example, the expansion of the real field by a predicate for the field of real algebraic numbers does not define $\mathbb{Z}$, since its theory is decidable by Robinson \cite{R59}, but this field is dense and codense in $\mathbb{R}$.
Stronger limitations on what can be said about dense and codense definable sets are given in \cite{HieronymiNellWalsberg2018}.
A key idea of the present work is that, following Miller and Speissegger \cite{MS99}, we can understand definable sets in the \emph{open core} $\cR^\circ$ of an expansion $\cR$ of $(\R, +, \cdot)$.
This is the reduct generated by all open (equivalently: closed) definable sets.
Call a subset of $\mathbb{R}^{n}$ \emph{constructible} if it is a finite Boolean combination of open sets.
By Dougherty and Miller \cite{DM01}, every definable constructible set is a Boolean combination of definable open sets. 
Hence $\cR^\circ$ is the reduct generated by all constructible definable sets.
In other words, we focus attention on those expansions of $(\R, +, \cdot)$ that are generated by constructible sets.

The structure $\cR$ is \emph{noiseless} if every definable subset of $\mathbb{R}$ either has interior or is nowhere dense, that is, if it defines no subset of $\mathbb{R}$ that is dense and codense in an open interval. 
Miller \cite{M05} showed that noiselessness implies basic forms of tameness, such as the same dichotomy for definable subsets of every $\mathbb{R}^{n}$, a monotonicity theorem and the continuity of definable functions on dense open sets.
Noiselessness is weaker than o-minimality and allows Cantor sets. Indeed, by Friedman, Kurdyka, Miller and Speissegger \cite{FKMS10}, there is a Cantor set $\mathcal{C}$ such that the expansion of the real field by $\mathcal{C}$ is noiseless.

Miller conjectured that $\cR^\circ$ is noiseless when $\cR$ does not define $\Z$.
Equivalently: any expansion of $(\R, +, \cdot)$ by constructible sets that does not define $\Z$ is noiseless.
In this paper, we prove Miller's conjecture.

\begin{namedtheorem}{Theorem A}[{Miller's conjecture}] The open core of any expansion of the real field that does not define $\mathbb{Z}$ is noiseless.
\end{namedtheorem}

Two earlier results provide evidence for the conjecture. Miller and Speissegger \cite{MS99} proved that if every closed definable subset of $\mathbb{R}$ has interior or is finite, then $\mathcal{R}^{\circ}$ is o-minimal. Walsberg \cite{W22} proved the conjecture for NIP expansions. Further general results on open cores are due to Dolich, Miller and Steinhorn \cite{DMS10}. It is natural to try to run the argument of \cite{MS99} with \emph{nowhere dense} in place of \emph{finite}. The first step of this argument is available, since by the strong Baire category theorem of \cite{FH15} and \cite{FHW17} every $D_{\Sigma}$ set (Definition~\ref{def:2.1}) in an expansion of the real field that does not define $\mathbb{Z}$ has interior or is nowhere dense. The main obstruction is that the open core contains sets that are neither $D_{\Sigma}$ nor complements of $D_{\Sigma}$ sets, and before this paper nothing was known about the dichotomy for such sets.

We overcome this obstruction by proving a grid decomposition theorem for the sets definable in the open core. We believe that this theorem, an analogue of the cell decomposition theorem for o-minimal structures, is of independent interest. Write $\mathbb{B} := (-1, 1)$.

\begin{namedtheorem}{Theorem B}[{decomposition}] Let $\mathcal{R}$ be an expansion of the real field that does not define $\mathbb{Z}$. Then every finite family of subsets of $\mathbb{B}^{n}$ definable in $\mathcal{R}^{\circ}$ is compatible with a cylindrical grid decomposition of $\mathbb{B}^{n}$ definable in $\mathcal{R}^{\circ}$.
\end{namedtheorem}

A \emph{cylindrical grid decomposition} of $\mathbb{B}^{n}$ is a sequence of finite partitions of $\mathbb{B}^{0}, \mathbb{B}^{1}, \dots, \mathbb{B}^{n}$ into definable grids such that, over each connected component of a grid of the partition of $\mathbb{B}^{i-1}$, a grid of the partition of $\mathbb{B}^{i}$ is a union of bands, that is, open regions between the graphs of two continuous maps, or of graphs of continuous maps indexed by a zero-dimensional space (Definition~\ref{def:6.1}). The connected components of the grids are the \emph{cells}. They are graphs of continuous maps over connected open subsets of coordinate subspaces. The grids that are not open are nowhere dense. A set is \emph{compatible} with the decomposition if it is a union of grids. Cylindrical grid decompositions are analogues of the grid decompositions of Farris and Hieronymi \cite{FH} for d-minimal structures. No such analogue was previously known for noiseless structures.

Theorem B also has consequences for the dimension theory of the open core. Recall that, by \cite{HM20}, for $D_{\Sigma}$ sets the topological dimension, the naive dimension and the Assouad dimension coincide, and that this coincidence characterizes the expansions of the real field that do not define $\mathbb{Z}$. Here the naive dimension of a set is the largest $k$ such that some coordinate projection of the set to $\mathbb{R}^{k}$ has interior. In \cite[Section 5]{HM20} it is asked whether the same holds for all sets definable in the open core. Using Theorem B, we answer this question positively.

\begin{namedtheorem}{Theorem C}[{dimension}] Let $\mathcal{R}$ be an expansion of the real field that does not define $\mathbb{Z}$. Then every subset of $\mathbb{R}^{n}$ definable in $\mathcal{R}^{\circ}$ has the same topological dimension, naive dimension and Assouad dimension.
\end{namedtheorem}

Consequently the dimension theory of $D_{\Sigma}$ sets of Fornasiero, Hieronymi and Walsberg \cite{FHW17} extends to $\mathcal{R}^{\circ}$, together with a fiber formula for the topological dimension (Theorem~\ref{thm:7.2}).

\textbf{Strategy of the proof.} In the form of Lemma~\ref{lem:2.6}, the strong Baire category theorem states that every Boolean combination $A$ of $D_{\Sigma}$ subsets of an open set $U$ is, off a definable closed nowhere dense set $E$, a union of connected components of $U \setminus E$. We prove this statement for every set definable in $\mathcal{R}^{\circ}$ (Corollary~\ref{cor:6.8} and the proof of Lemma~\ref{lem:2.6}), and Theorem A follows from its case of subsets of $\mathbb{R}$. Sets definable in $\mathcal{R}^{\circ}$ are obtained from $D_{\Sigma}$ sets by Boolean operations and coordinate projections, so they lie in the levels $\operatorname{Bool}(\Sigma_{k})$ of the projective hierarchy over the $D_{\Sigma}$ sets (Lemma~\ref{lem:2.11}), and by normalizing (Section~\ref{sec:2.4}) it suffices to treat subsets of the box $\mathbb{B}^{n}$. The main difficulty lies in the projection of $A \cap E$, a subset of a nowhere dense set about which the strong Baire category theorem says nothing. To control it, we need a version of the strong Baire category theorem that holds uniformly over a base, with a definable exceptional set in the base.

Arguably, the key new notion in our argument is that of a laminated set. A closed definable set $X \subseteq \mathbb{B}^{m} \times \mathbb{B}^{j}$ is \emph{laminated} over an open set $U \subseteq \mathbb{B}^{m}$ if for every connected component $W$ of $U$ there is a homeomorphism $\Psi : W \times T \to X \cap (W \times \mathbb{B}^{j})$ commuting with the projections to $W$, for some zero-dimensional locally compact space $T$, the \emph{transversal}. The sets $\Psi(W \times \{t\})$ are the \emph{leaves} of $X$ over $W$. They are the connected components of $X \cap (W \times \mathbb{B}^{j})$, and in general they are not definable. For instance, every closed definable $Z \subseteq \mathbb{B}^{m} \times \mathbb{B}$ with empty interior is laminated over the complement of a closed nowhere dense definable subset of $\mathbb{B}^{m}$ (Theorem~\ref{thm:4.7}). The strong Baire category theorem holds uniformly along laminated sets. More precisely, let $E_{0} \subseteq \mathbb{B}^{m}$ be a closed nowhere dense definable set, let $X \subseteq \mathbb{B}^{m} \times \mathbb{B}^{j}$ be closed, definable and laminated over $\mathbb{B}^{m} \setminus E_{0}$, and let $A \subseteq \mathbb{B}^{m} \times \mathbb{B}^{j}$ be a Boolean combination of $D_{\Sigma}$ sets. Then there is a closed nowhere dense definable set $E \subseteq \mathbb{B}^{m}$ with $E \supseteq E_{0}$ such that over every connected component of $\mathbb{B}^{m} \setminus E$ the set $A \cap X$ is a union of leaves of $X$ (Theorem~\ref{thm:5.2}). The exceptional set $E$ is a single definable subset of the base, although the leaves need not be definable. This uniformity is in the base and not across the leaves. Indeed, the leaves contained in $A$ may correspond to an arbitrary $D_{\Sigma}$ subset of the transversal.

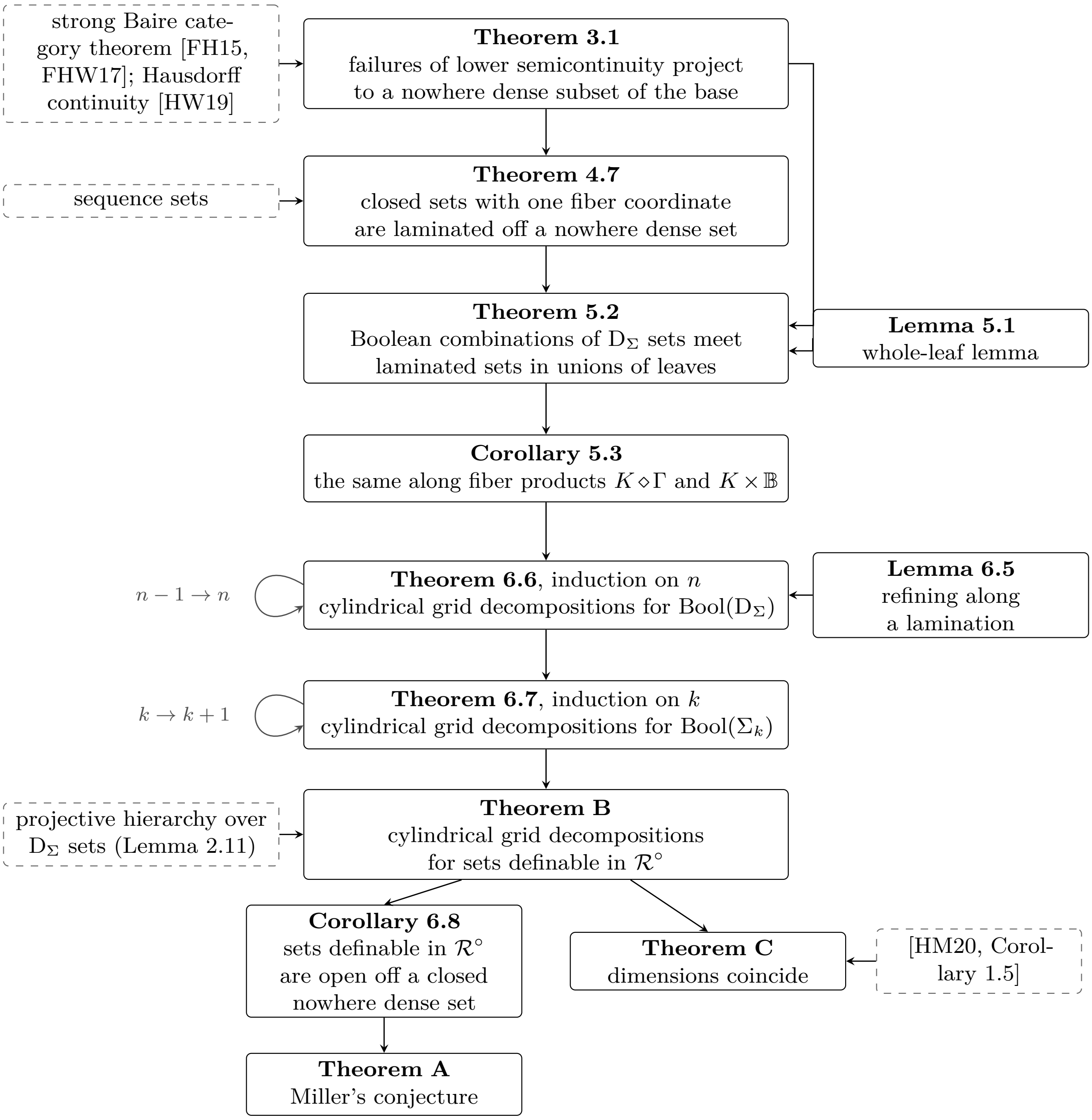
\begin{figure}[htbp]\centering
\begin{tikzpicture}[
    main/.style={draw, rounded corners=2pt, text width=6.6cm, align=center, inner sep=4pt, font=\footnotesize},
    side/.style={draw, rounded corners=2pt, text width=3.7cm, align=center, inner sep=3pt, font=\footnotesize},
    lit/.style={side, dashed, draw=black!60},
    arr/.style={->, >=stealth, line width=0.5pt},
    loop/.style={->, >=stealth, line width=0.5pt, black!70}]
  \node[main] (m1) at (0,0)      {\textbf{Theorem 3.1}\\ failures of lower semicontinuity project to a nowhere dense subset of the base};
  \node[main] (m2) at (0,-1.95)  {\textbf{Theorem 4.7}\\ closed sets with one fiber coordinate are laminated off a nowhere dense set};
  \node[main] (m3) at (0,-3.9)   {\textbf{Theorem 5.2}\\ Boolean combinations of D$_\Sigma$ sets meet laminated sets in unions of leaves};
  \node[main] (m4) at (0,-5.75)  {\textbf{Corollary 5.3}\\ the same along fiber products $K \diamond \Gamma$ and $K \times \mathbb{B}$};
  \node[main] (m5) at (0,-7.55)   {\textbf{Theorem 6.6}, induction on $n$\\ cylindrical grid decompositions for Bool(D$_\Sigma$)};
  \node[main] (m6) at (0,-9.25)  {\textbf{Theorem 6.7}, induction on $k$\\ cylindrical grid decompositions for Bool($\Sigma_k$)};
  \node[main] (m7) at (0,-10.95)   {\textbf{Theorem B}\\ cylindrical grid decompositions\\ for sets definable in $\mathcal{R}^\circ$};
  \node[side] (c8) at (-2.3,-12.75) {\textbf{Corollary 6.8}\\ sets definable in $\mathcal{R}^\circ$ are open off a closed nowhere dense set};
  \node[side] (ta) at (-2.3,-14.5) {\textbf{Theorem A}\\ Miller's conjecture};
  \node[side] (tc) at (2.3,-12.75) {\textbf{Theorem C}\\ dimensions coincide};
  \foreach \a/\b in {m1/m2, m2/m3, m3/m4, m4/m5, m5/m6, m6/m7} \draw[arr] (\a) -- (\b);
  \draw[arr] ([xshift=-1.2cm]m7.south) -- (c8.north);
  \draw[arr] ([xshift=1.2cm]m7.south) -- (tc.north);
  \draw[arr] (c8) -- (ta);
  \draw[arr] (m1.east) -- ++(0.35,0) |- ([yshift=0.18cm]m3.east);
  \node[side] (r1) at (5.75,-3.9) {\textbf{Lemma 5.1}\\ whole-leaf lemma};
  \node[side] (r2) at (5.75,-7.55) {\textbf{Lemma 6.5}\\ refining along a lamination};
  \draw[arr] (r1.west) -- ([yshift=-0.18cm]m3.east -| r1.west) -- ([yshift=-0.18cm]m3.east);
  \draw[arr] (r2) -- (m5);
  \node[lit] (l1) at (-5.75,0)     {strong Baire category theorem [FH15, FHW17]; Hausdorff continuity [HW19]};
  \node[lit] (l2) at (-5.75,-1.95) {sequence sets};
  \node[lit] (l3) at (-5.75,-10.95)  {projective hierarchy over D$_\Sigma$ sets (Lemma 2.11)};
  \node[lit, text width=2.7cm] (l4) at (6.15,-12.75) {[HM20, Corollary 1.5]};
  \draw[arr] (l1) -- (m1);
  \draw[arr] (l2) -- (m2);
  \draw[arr] (l3) -- (m7);
  \draw[arr] (l4) -- (tc);
  \draw[loop] ([yshift=0.15cm]m5.west) .. controls +(-0.9,0.55) and +(-0.9,-0.55) .. ([yshift=-0.15cm]m5.west);
  \node[font=\scriptsize, black!70, anchor=east] at (-4.35,-7.55) {$n-1 \to n$};
  \draw[loop] ([yshift=0.15cm]m6.west) .. controls +(-0.9,0.55) and +(-0.9,-0.55) .. ([yshift=-0.15cm]m6.west);
  \node[font=\scriptsize, black!70, anchor=east] at (-4.35,-9.25) {$k \to k+1$};
\end{tikzpicture}
\caption{Structure of the proof. Solid boxes are proved in this paper, dashed boxes are taken from the literature or from Section 2. The loops indicate the induction on $n$ in Theorem 6.6, which uses (GD)$_{n-1}$ and (Dim)$_{n-1}$, and the induction on the level $k$ of the projective hierarchy in Theorem 6.7.}\label{fig-flow}
\end{figure}

The proof proceeds in four steps. First, the lower-semicontinuity failures of the fiber map of a closed definable set project to a nowhere dense subset of the base (Theorem~\ref{thm:3.1}). This is the step in which the strong Baire category theorem, a statement about single sets, becomes uniform over a base. Second, every closed definable $Z \subseteq \mathbb{B}^{m} \times \mathbb{B}$ with empty interior is laminated off a closed nowhere dense definable subset of $\mathbb{B}^{m}$ (Theorem~\ref{thm:4.7}). The widths of the gaps of the fibers of $Z$ are measured against the elements of a definable sequence set $D \subseteq (0, 1]$ (Definition~\ref{def:2.12}). For each $d \in D$ only finitely many gaps of a fiber are wider than $d$, and their number is a lower semicontinuous function of the base point that jumps only on a nowhere dense set. Since $D$ is definable, the union of these sets over $d \in D$ is again nowhere dense. Third, a closed subset of a laminated set whose fiber map is lower semicontinuous is a union of whole leaves (Lemma~\ref{lem:5.1}, the \emph{whole-leaf lemma}). Together with the first step, this shows that every Boolean combination of $D_{\Sigma}$ sets intersects a laminated set in a union of leaves, off a nowhere dense subset of the base (Theorem~\ref{thm:5.2}). Applied to the fiber products $K \diamond \Gamma$ and $K \times \mathbb{B}$ of a laminated set $K$ with a closed laminated set $\Gamma$ in one more coordinate (Section~\ref{sec:4.2}), it shows that, along every leaf of $K$, every Boolean combination of $D_{\Sigma}$ sets is a union of whole graphs and whole bands with boundary data $\Gamma$ independent of the leaf (Corollary~\ref{cor:5.3}). Fourth, a recursion on $n$ produces, for every finite family of Boolean combinations of $D_{\Sigma}$ subsets of $\mathbb{B}^{n}$, a cylindrical grid decomposition of $\mathbb{B}^{n}$ compatible with it (Theorem~\ref{thm:6.6}). Each step applies Corollary~\ref{cor:5.3} to a laminated set built from the projections of a grid one level down, and a bound on the dimension of these projections, proved along the way, keeps the exceptional sets in grids of smaller dimension. A second induction, on the level $k$ of the projective hierarchy, extends this to $\operatorname{Bool}(\Sigma_{k})$ (Theorem~\ref{thm:6.7}). Here projections of unions of grids are only unions of cells of the truncated decomposition, and a refinement makes them unions of grids again. Hence every set definable in $\mathcal{R}^{\circ}$ is a union of grids of such a decomposition, which is Theorem B, and Theorem A follows, because the grids that are not open are nowhere dense (Lemma~\ref{lem:6.2}(5)). Finally, Theorem C follows from Theorem B and \cite[Corollary 1.5]{HM20} (Section~\ref{sec:7}). Figure \ref{fig-flow} shows how these results depend on each other.

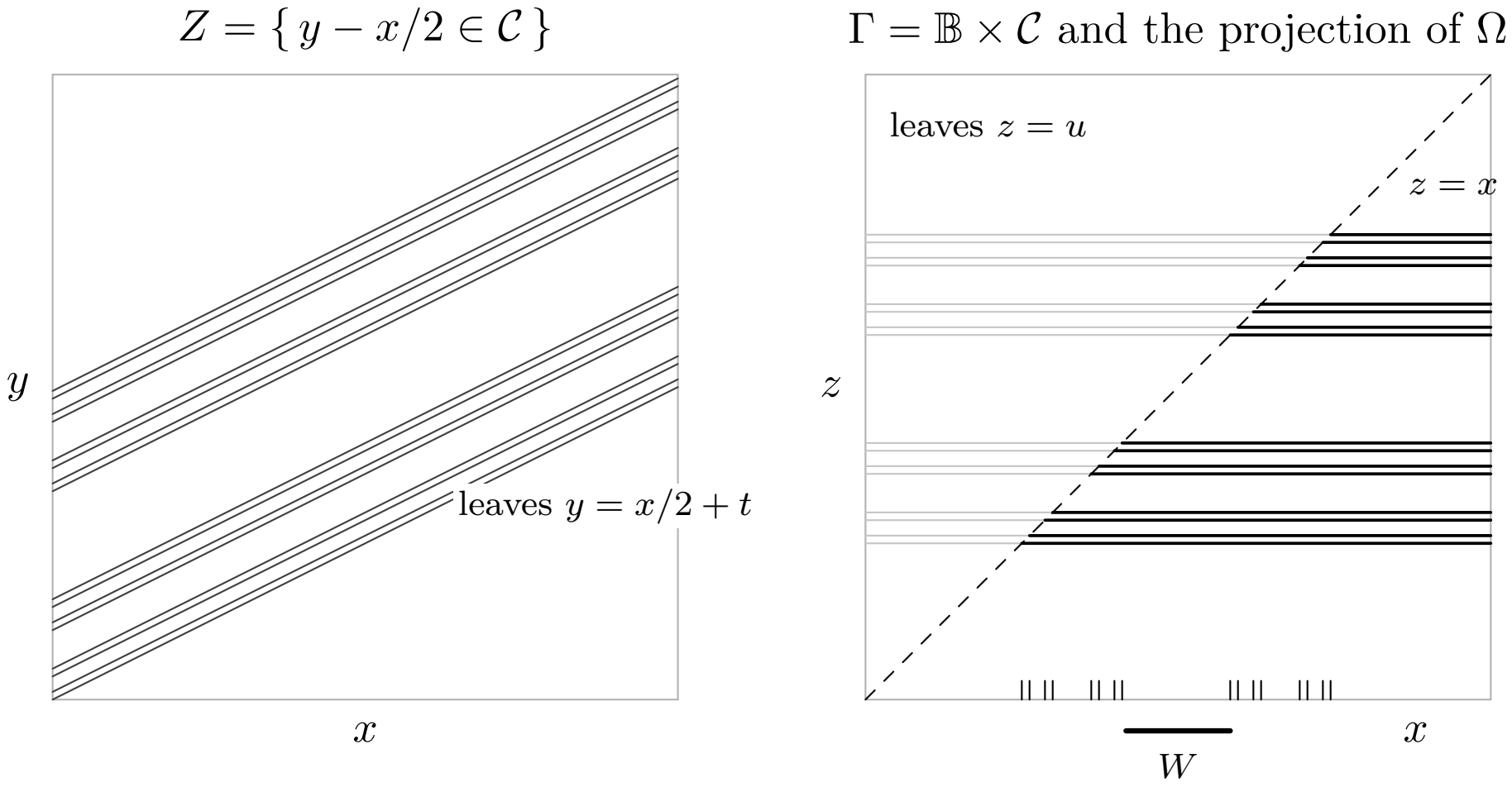
\begin{figure}[htbp]\centering
\begin{tikzpicture}[x=1cm,y=1cm,line cap=round]
  \def\cantorpts{-0.5000, -0.4753, -0.4259, -0.4012, -0.2778, -0.2531, -0.2037, -0.1790, 0.1667, 0.1914, 0.2407, 0.2654, 0.3889, 0.4136, 0.4630, 0.4877}
  \begin{scope}[shift={(0,0)}]
    \draw[gray!60] (0,0) rectangle (5,5);
    \node[anchor=north] at (2.5,-0.05) {\small $x$};
    \node[anchor=east] at (-0.05,2.5) {\small $y$};
    \node[anchor=south] at (2.5,5.05) {\small $Z = \{\,y - x/2 \in \mathcal{C}\,\}$};
    \foreach \t in \cantorpts {
      \draw[black!75, line width=0.4pt] (0,{2.5*(-0.5+\t+1)}) -- (5,{2.5*(0.5+\t+1)});
    }
    \node[anchor=west,fill=white,inner sep=1pt] at (3.2,1.55) {\scriptsize leaves $y = x/2 + t$};
  \end{scope}
  \begin{scope}[shift={(6.5,0)}]
    \draw[gray!60] (0,0) rectangle (5,5);
    \node[anchor=north] at (4.4,-0.05) {\small $x$};
    \node[anchor=east] at (-0.05,2.5) {\small $z$};
    \node[anchor=south] at (2.5,5.05) {\small $\Gamma = \mathbb{B} \times \mathcal{C}$ and the projection of $\Omega$};
    \foreach \u in \cantorpts {
      \draw[gray!45, line width=0.4pt] (0,{2.5*(\u+1)}) -- (5,{2.5*(\u+1)});
    }
    \foreach \u in \cantorpts {
      \draw[black, line width=0.7pt] ({2.5*(\u+1)},{2.5*(\u+1)}) -- (5,{2.5*(\u+1)});
    }
    \draw[dashed] (0,0) -- (5,5);
    \node[anchor=west,inner sep=1pt] at (4.3,4.1) {\scriptsize $z = x$};
    \foreach \u in \cantorpts {
      \draw[line width=0.4pt] ({2.5*(\u+1)},0) -- ({2.5*(\u+1)},0.15);
    }
    \draw[very thick] ({2.5*(-0.1667+1)},-0.25) -- ({2.5*(0.1667+1)},-0.25);
    \node[anchor=north] at ({2.5*(0+1)},-0.3) {\scriptsize $W$};
    \node[anchor=west,fill=white,inner sep=1pt] at (0.15,4.6) {\scriptsize leaves $z = u$};
  \end{scope}
\end{tikzpicture}
\caption{The example of the introduction, with finitely many points of $\mathcal{C}$. Left: the set $Z$, a union of slanted leaves $y = x/2 + t$. Right: the set $\Gamma = \mathbb{B} \times \mathcal{C}$, a union of horizontal leaves $z = u$ (light), and the projection of $\Omega$, where $x \ge u$ (dark). Over each gap of $\mathcal{C}$, marked on the $x$-axis, $\Omega$ is a union of whole leaves of $Z \diamond \Gamma$.}\label{fig-example}
\end{figure}

\textbf{An example.} Let $\mathcal{C}$ be a Cantor set such that the expansion of the real field by $\mathcal{C}$ does not define $\mathbb{Z}$, for instance one of the Cantor sets of \cite{FKMS10} mentioned above, or the Cantor set constructed in \cite{H18}. The middle-thirds Cantor set is not one of them. Its Minkowski dimension is positive. By \cite{FHM13}, the expansion of the real field by it therefore defines $\mathbb{Z}$. After an affine change of coordinates we may assume $\mathcal{C} \subseteq [-1/2, 1/2]$ with $\pm1/2 \in \mathcal{C}$. In $\mathbb{B}^{3} = (-1, 1)^{3}$ with coordinates $(x, y, z)$ consider the closed definable set
\[
\Omega  := \{(x, y, z) \in \mathbb{B}^3 : y - x/2 \in \mathcal{C},\ z \in \mathcal{C},\ z \le x\}.
\]
Its fibers over the points $(x, y)$ with $y - x/2 \in \mathcal{C}$ are the sets $\{u \in \mathcal{C} : u \le x\}$, which have no interior, its fibers over the other points of the $(x, y)$-plane are empty, and its projections to the $(x, y)$-plane and to the $(x, z)$-plane lie in the closed nowhere dense sets
\[
Z := \{(x, y) \in \mathbb{B}^2 : y - x/2 \in \mathcal{C}\}, \qquad \Gamma := \mathbb{B} \times \mathcal{C}.
\]
Each of these has one fiber coordinate over the $x$-axis, and each is laminated over $\mathbb{B}$ in the sense above (Definition~\ref{def:4.1}). The set $Z$ is laminated by $\Psi(x, t) := (x, x/2 + t)$, whose leaves are the segments of the lines $y = x/2 + t$ with $t \in \mathcal{C}$. The set $\Gamma$ is laminated by $(x, u) \mapsto (x, u)$, whose leaves are the horizontal segments $z = u$ with $u \in \mathcal{C}$. Their fiber product
\[
Z \diamond \Gamma := \{(x, y, z) : (x, y) \in Z,\ (x, z) \in \Gamma\}
\]
is then laminated over $\mathbb{B}$ with transversal $\mathcal{C} \times \mathcal{C}$, its leaves being the segments
\[
L_{t,u} := \{(x,\ x/2 + t,\ u) : x \in \mathbb{B}\}, \qquad (t, u) \in \mathcal{C} \times \mathcal{C},
\]
and $\Omega \subseteq Z \diamond \Gamma$. In general the laminations are given by the lamination theorem of Section~\ref{sec:4}, off a nowhere dense subset of the base. Here they are explicit. Figure \ref{fig-example} shows the sets $Z$ and $\Gamma$ and the projection of $\Omega$.

Now $\Omega$ is not a union of leaves, since $\Omega \cap L_{t,u}$ is the half-segment on which $x \ge u$. For $x \in \mathbb{B}$ the set
\[
S_x := \{(t, u) : (x,\ x/2 + t,\ u) \in \Omega \} = \mathcal{C} \times \bigl(\mathcal{C} \cap (-\infty, x]\bigr)
\]
of leaves through $\Omega$ over $x$ depends on $x$. But it changes only when $x$ crosses a point of $\mathcal{C}$. On each connected component $W$ of $\mathbb{B} \setminus \mathcal{C}$ it is constant, with value $S_{W}$ equal to $\emptyset$ on $(-1, -1/2)$, to $\mathcal{C} \times \mathcal{C}$ on $(1/2, 1)$, and to $\mathcal{C} \times (\mathcal{C} \cap (-\infty, \ell])$ on each gap $(\ell, r)$ of $\mathcal{C}$. Hence
\[
\Omega  \cap (W \times \mathbb{B}^2) = \bigcup_{(t,u) \in S_W} L_{t,u} \cap (W \times \mathbb{B}^2).
\]
Over each $W$, the set $\Omega$ is a union of whole leaves. This is Theorem~\ref{thm:5.2} for $\Omega$ and $X := Z \diamond \Gamma$, with $E := \mathcal{C}$. The exceptional set is a single definable nowhere dense subset of the base, although the leaves are indexed by the uncountable set $\mathcal{C} \times \mathcal{C}$. The lower semicontinuity theorem of Section~\ref{sec:3.1} (Theorem~\ref{thm:3.1}) locates $E$. The fiber map $x \mapsto \Omega_{x}$ fails to be lower semicontinuous exactly at the points $(x, x/2 + t, x)$ for which $x$ is the right endpoint of a gap of $\mathcal{C}$, since just to the left of such an $x$ the fiber has no point near height $z = x$. These points project to a dense subset of $\mathcal{C}$. There is then a decomposition as in Theorem B with only two grids inside $\Omega$. The first is the part of $\Omega$ over $\mathbb{B} \setminus \mathcal{C}$, whose cells are the segments $L_{t,u} \cap (W \times \mathbb{B}^{2})$ with $(t, u) \in S_{W}$, graphs over the connected components $W$ of the base. The second is the part over $\mathcal{C}$, which is zero-dimensional. In the general case the laminations of $Z$ and $\Gamma$ are not explicit, and the index sets $S_{W}$ are given by the whole-leaf lemma of Section~\ref{sec:5} (Lemma~\ref{lem:5.1}). The part of $\Omega$ over the exceptional set is then decomposed by induction. We return to this example throughout Sections~\ref{sec:3} to 7, in paragraphs headed \emph{Running example}.

\textbf{What is used from the hypothesis.} For Theorems A and B, the non-definability of $\mathbb{Z}$ enters only through the strong Baire category theorem of \cite{FH15} and \cite{FHW17} and two further results, which make it uniform. By Fact~\ref{fact:2.7}, an increasing definable family of nowhere dense sets has nowhere dense union. By Fact~\ref{fact:2.8}, a theorem of Hieronymi and Walsberg \cite[Proposition 3.4]{HW19}, definable families of $D_{\Sigma}$ sets vary continuously in the Hausdorff metric off a nowhere dense set. These two results enter only through Lemma~\ref{lem:2.13} and Theorem~\ref{thm:3.1}. Everything else is point-set topology and does not use the hypothesis. Theorem C also uses the dimension theory of \cite{HM20}.

\textbf{Outline.} Section~\ref{sec:2} collects the preliminaries: $D_{\Sigma}$ sets and the strong Baire category theorem, unions of an open set and a nowhere dense set, the projective hierarchy on the open core, sequence sets, and the normalization to the open box. Section~\ref{sec:3} proves the lower semicontinuity theorem, Section~\ref{sec:4} the lamination theorem and the facts on fiber products, and Section~\ref{sec:5} the laminated strong Baire category theorem. Section~\ref{sec:6} constructs cylindrical grid decompositions and proves Theorems A and B. Section~\ref{sec:7} proves Theorem C and the fiber formula.

\textbf{Extensions and Lean.} The argument can be extended to type A expansions of the real ordered additive group. Since the argument is more involved, we decided to first post the result over the real field. The extended argument and the Lean formalization of the current paper will be posted on the authors' website.

\subsection*{AI disclosure}
The AI assistant Claude (Anthropic, Claude Fable and Opus models, 2026) was used in every aspect of the research for and the preparation of this paper. The overall strategy of the proof was developed by the authors prior to the emergence of powerful AI models. The authors had similar (or sometimes exactly the same) arguments for many of the statements represented in this paper. However, there was one crucial step missing that Claude provided: the idea to use fiber products to get around the non-definability of individual leaves. The authors had ideas for this step as well, but their ideas, in addition to being less elegant, turned out be insufficient. All arguments and references have been checked by the authors, who take full responsibility for the content of this paper.

\textbf{Acknowledgements.} The first author was partially supported by the Hausdorff Center for Mathematics at the University of Bonn, funded by the Deutsche Forschungsgemeinschaft (DFG, German Research Foundation) under Germany's Excellence Strategy -- EXC-2047/1 -- 390685813.
The second author is supported by the Austrian Science Fund (FWF) 10.55776/PAT1673125.

\textbf{Notation.} Throughout the paper, the structure $\mathcal{R}$ is an expansion of the real field, and \emph{definable} means definable in $\mathcal{R}$ with parameters. We write $\mathbb{N} := \{0, 1, 2, \dots\}$. For $X \subseteq \mathbb{R}^{m} \times \mathbb{R}^{j}$ and $x \in \mathbb{R}^{m}$, the set $X_{x} := \{y : (x, y) \in X\}$ is the fiber over $x$, and $\pi$ denotes the coordinate projection onto the first $m$ coordinates (the base). For sets $X$ and $Y$ we write $\operatorname{pr}_{X} : X \times Y \to X$ and $\operatorname{pr}_{Y} : X \times Y \to Y$ for the projections onto the factors. We write cl, int and bd for closure, interior and boundary. We write $|\cdot|$ for the maximum norm, and $B_{\varepsilon}(y)$ and $\bar{B}_{\varepsilon}(y)$ for the open and closed balls for it. A set is \emph{nowhere dense} if its closure has empty interior. For $u \in \{0,1\}^{n}$ we write $\pi_{u}$ for the projection of $\mathbb{R}^{n}$ onto the coordinates $j$ with $u_{j} = 1$ and $\mathbb{R}^{u}$ for its image. We write $|u|$ for the number of ones in $u$ and set $\bar{u} := (1, \dots, 1) - u$. Finally, we write $e_{j}$ for the $j$-th unit vector and $\pi_{m}$ for the projection of $\mathbb{R}^{n}$ onto the first $m$ coordinates. All topological notions for subsets of an open set $U \subseteq \mathbb{R}^{n}$ (closed, nowhere dense, $\dots$) are taken relative to $U$ unless said otherwise. For nowhere density this makes no difference.

\section{Preliminaries}\label{sec:2} 
This section collects the preliminaries: $D_{\Sigma}$ sets and the strong Baire category theorem, the projective hierarchy on the open core, sequence sets, and the normalization to the open box. From now on $\mathcal{R}$ is an expansion of the real field that does not define $\mathbb{Z}$.

\subsection{\texorpdfstring{$D_{\Sigma}$}{DSigma} sets and the strong Baire category theorem}\label{sec:2.1} 
We recall the $D_{\Sigma}$ sets of Miller and Speissegger and the strong Baire category theorem, and collect the consequences of it that we use.

\begin{definition}[{\cite{MS99}}]\label{def:2.1} A set $A \subseteq \mathbb{R}^{n}$ is called $D_{\Sigma}$ if there is a definable set $X \subseteq \mathbb{R}_{>0} \times \mathbb{R}^{n}$ with compact fibers such that $X_{r} \subseteq X_{s}$ for all $r, s > 0$ with $r \le s$ and $A = \bigcup_{r>0} X_{r}$.
\end{definition}

Compact may be replaced by closed in Definition~\ref{def:2.1} without changing the notion. By \cite[Corollary p. 202]{MS99}, a set is $D_{\Sigma}$ if and only if it is the image of a closed definable set under a coordinate projection. Every $D_{\Sigma}$ set is $F_{\sigma}$ and is definable in $\mathcal{R}^{\circ}$.

If $X \subseteq \mathbb{R}_{>0} \times \mathbb{R}^{n}$ is a definable family of compact sets that is \emph{decreasing} in the parameter $(X_{r} \subseteq X_{s} \text{ for } r \ge s)$, then the union of its fibers is again $D_{\Sigma}$, via the reindexing $r \mapsto 1/r$. We use this freely. Definable open sets, definable closed sets, and more generally definable locally closed sets are $D_{\Sigma}$. Relatively closed definable subsets of a definable open set $U \subseteq \mathbb{R}^{n}$ are $D_{\Sigma}$, as one sees by exhausting $U$ by the compact definable sets $\{x : |x| \le r, \operatorname{dist}(x, \mathbb{R}^{n} \setminus U) \ge 1/r\}$.

\begin{fact}[{\cite[2.9--2.11]{HM20}}]\label{fact:2.2} \leavevmode

\begin{enumerate}
\item The image of a $D_{\Sigma}$ set under a continuous definable map is $D_{\Sigma}$.
\item Finite unions and intersections of $D_{\Sigma}$ sets are $D_{\Sigma}$.
\item Let $A \subseteq \mathbb{R}^{m} \times \mathbb{R}^{n}$ be $D_{\Sigma}$. Then $A_{x}$ is $D_{\Sigma}$ for every $x \in \mathbb{R}^{m}$.
\item Let $A \subseteq \mathbb{R}^{m} \times \mathbb{R}^{n}$ be $D_{\Sigma}$. Then $\{x \in \mathbb{R}^{m} : A_{x} \text{ has interior }\}$ is $D_{\Sigma}$.
\end{enumerate}
\end{fact}

\begin{fact}[{Kuratowski--Ulam theorem; see \cite[1.5(3)]{MS99}}]\label{fact:2.3} Let $A \subseteq \mathbb{R}^{m+n}$ be $F_{\sigma}$ with empty interior. Then $\{x \in \mathbb{R}^{m} : A_{x} \text{ has interior }\}$ has empty interior.
\end{fact}

The hypothesis that $\mathcal{R}$ does not define $\mathbb{Z}$ enters Sections~\ref{sec:2}--\ref{sec:6} only through the following fact and Facts~\ref{fact:2.5}, \ref{fact:2.7} and \ref{fact:2.8} below.

\begin{fact}[{Strong Baire Category Theorem; \cite{FH15}, \cite{FHW17}}]\label{fact:2.4} Every $D_{\Sigma}$ set either has interior or is nowhere dense.
\end{fact}

We use the following consequences of Fact~\ref{fact:2.4}. Fact~\ref{fact:2.8} is proved in \cite{HW19} for expansions of $(\mathbb{R}, <, +)$ that do not define a dense $\omega$-order. This includes our setting, since by \cite[Fact 1.3]{HW21} an expansion of the real field that defines a dense $\omega$-order defines every compact set, and hence $\mathbb{Z}$.

\begin{fact}[{see \cite[Corollary 6.1]{FHW17}}]\label{fact:2.5} Let $A \subseteq \mathbb{R}^{n}$ be $D_{\Sigma}$. Then $\operatorname{bd}(A)$ is nowhere dense. Hence $A = \operatorname{int}(A) \cup (A \cap \operatorname{bd}(A))$ is a union of an open set and a nowhere dense set.
\end{fact}

\begin{lemma}[{connected component form of the strong Baire category theorem}]\label{lem:2.6} Let $U \subseteq \mathbb{R}^{n}$ be a definable open set, and let $A \subseteq U$ be a Boolean combination of $D_{\Sigma}$ sets. Then there is a definable closed nowhere dense set $E \subseteq U$ such that $A \setminus E$ is a union of connected components of $U \setminus E$.
\end{lemma}

\begin{proof} There are $D_{\Sigma}$ sets $B_{1}, \dots, B_{k}$ such that $A$ is a Boolean combination of them. Since $\operatorname{bd}(\mathbb{R}^{n} \setminus S) = \operatorname{bd}(S)$ and $\operatorname{bd}(S_{1} \cup S_{2}) \subseteq \operatorname{bd}(S_{1}) \cup \operatorname{bd}(S_{2})$ for all $S, S_{1}, S_{2} \subseteq \mathbb{R}^{n}$, we have
\[
\operatorname{bd}(A) \subseteq \operatorname{bd}(B_1) \cup \dots \cup \operatorname{bd}(B_k).
\]
By Fact~\ref{fact:2.5}, this set is nowhere dense. Hence $E := \operatorname{bd}(A) \cap U$ is nowhere dense. It is definable, since $U$ and $A$ are, and it is closed in $U$. The open set $U \setminus E$ is the disjoint union of the open sets $\operatorname{int}(A)$ and $U \setminus \operatorname{cl}(A)$. Thus $\operatorname{int}(A)$ is open and closed in $U \setminus E$, and $A \setminus E = \operatorname{int}(A)$ is a union of connected components of $U \setminus E$.
\end{proof}

Corollary~\ref{cor:6.8} extends Lemma~\ref{lem:2.6} to all sets definable in $\mathcal{R}^{\circ}$. The proof makes it uniform: along the leaves of laminated sets (Theorem~\ref{thm:5.2}), along the leaves of their fiber products with a laminated set in one more coordinate (Corollary~\ref{cor:5.3}), and along the cells of a cylindrical grid decomposition (Theorem~\ref{thm:6.6}).

\begin{fact}[{see \cite[Corollary after Theorem D]{FHW17}}]\label{fact:2.7} Let $(A_{t})_{t>0}$ be an increasing definable family of nowhere dense subsets of $\mathbb{R}^{n}$. Then $\bigcup_{t>0} A_{t}$ is nowhere dense.
\end{fact}

\begin{fact}[{\cite[Proposition 3.4]{HW19}}]\label{fact:2.8} Let $U \subseteq \mathbb{R}^{m}$ be a definable open set, and let $A \subseteq \mathbb{R}^{m} \times \mathbb{R}^{n}$ be a $D_{\Sigma}$ set such that $A_{x} \ne \emptyset$ for every $x \in U$ and all fibers of $A$ lie in a fixed bounded subset of $\mathbb{R}^{n}$. Then there is a dense definable open set $V \subseteq U$ such that the map $x \mapsto \operatorname{cl}(A_{x})$ is continuous on $V$ with respect to the Hausdorff distance.
\end{fact}

A classical theorem of Fort \cite{F51} states that a semicontinuous compact-valued map on a Baire space is continuous on a residual set. Fact~\ref{fact:2.8} is a definable analogue for families of $D_{\Sigma}$ sets, in which the set of continuity points contains a dense definable open set.

\subsection{The projective hierarchy on the open core}\label{sec:2.2} 
Every set definable in $\mathcal{R}^{\circ}$ is obtained from $D_{\Sigma}$ sets by finitely many Boolean operations and coordinate projections. We organize these sets in a hierarchy over the $D_{\Sigma}$ sets, show that its levels are closed under the operations we need (Lemma~\ref{lem:2.10}), and show that they exhaust the sets definable in $\mathcal{R}^{\circ}$ (Lemma~\ref{lem:2.11}). These facts are elementary, but as far as we know they have not been written down explicitly before.

In this subsection all sets are subsets of cartesian powers of $\mathbb{R}$. We write $\pi : \mathbb{R}^{n+1} \to \mathbb{R}^{n}$ for the projection that forgets the last coordinate, and $\operatorname{Bool}(\mathcal{K})$ for the class of finite Boolean combinations, relative to the ambient space $\mathbb{R}^{n}$, of sets in a class $\mathcal{K}$ of subsets of $\mathbb{R}^{n}$ (for all $n \in \mathbb{N}$).

\begin{definition}\label{def:2.9} Let $\Sigma_{1}$ be the class of all $D_{\Sigma}$ subsets of all $\mathbb{R}^{n}$, and for $k \in \mathbb{N}$ with $k \ge 1$ let
\[
\Sigma_{k+1} := \{\pi(A) : A \in \mathrm{Bool}(\Sigma_k),\ A \subseteq \mathbb{R}^{n+1},\ n \in \mathbb{N}\}.
\]
\end{definition}

Let $\mathcal{G}$ denote the set of all maps $F = (f_{1} \times \cdots \times f_{n}) \circ \sigma$ with a permutation $\sigma$ of the coordinates of $\mathbb{R}^{n}$ and definable homeomorphisms $f_{i} : I_{i} \to J_{i}$ between open intervals of $\mathbb{R}$ (bounded or not). Such a map has domain $\operatorname{dom} F = \sigma^{-1}(I_{1} \times \cdots \times I_{n})$ and codomain $\operatorname{codom} F = J_{1} \times \cdots \times J_{n}$. Examples are coordinate permutations, the maps $H_{n}$ of Section~\ref{sec:2.4}, and the maps $\mathrm{id} \times h$ and $\mathrm{id} \times h^{-1}$ that normalize a single coordinate. The domain and codomain of a map in $\mathcal{G}$ are definable open sets, hence $D_{\Sigma}$. Moreover, the class $\mathcal{G}$ is closed under $F \mapsto F \times \mathrm{id}_{\mathbb{R}}$.

\begin{lemma}\label{lem:2.10} Let $k \in \mathbb{N}$ with $k \ge 1$. Then:

\begin{enumerate}
\item The class $\Sigma_{k}$ is contained in $\Sigma_{k+1}$, and hence $\operatorname{Bool}(\Sigma_{k})$ is contained in $\operatorname{Bool}(\Sigma_{k+1})$.
\item The class $\Sigma_{k}$ is closed under intersection with definable open sets.
\item Let $F \in \mathcal{G}$, and let $A \in \operatorname{Bool}(\Sigma_{k})$ with $A \subseteq \operatorname{dom} F$. Then $F(A) \in \operatorname{Bool}(\Sigma_{k})$, and $F(A) \in \Sigma_{k}$ if $A \in \Sigma_{k}$.
\item Let $A \in \operatorname{Bool}(\Sigma_{k})$. Then $A \times \mathbb{R} \in \operatorname{Bool}(\Sigma_{k})$, and $A \times \mathbb{R} \in \Sigma_{k}$ if $A \in \Sigma_{k}$.
\end{enumerate}
\end{lemma}

\begin{proof} All four statements are proved by induction on $k$.

(1) For $k = 1$, let $S$ be $D_{\Sigma}$, and let $X$ witness this, so that $S = \bigcup_{r>0} X_{r}$ with compact sets $X_{r}$ increasing in $r$. Then the sets $X_{r} \times [-r, r]$ are compact and increase with $r$, and their union is $S \times \mathbb{R}$. Thus $S \times \mathbb{R}$ is $D_{\Sigma}$, and $S = \pi(S \times \mathbb{R}) \in \Sigma_{2}$. Now let $k \ge 2$, let $S \in \Sigma_{k}$, and let $A \in \operatorname{Bool}(\Sigma_{k-1})$ be such that $S = \pi(A)$. By the induction hypothesis $\Sigma_{k-1} \subseteq \Sigma_{k}$, so $A \in \operatorname{Bool}(\Sigma_{k})$. Thus $S \in \Sigma_{k+1}$.

(2) For $k = 1$ this is Fact~\ref{fact:2.2}(2), since definable open sets are $D_{\Sigma}$. Let $S \in \Sigma_{k+1}$, let $A \in \operatorname{Bool}(\Sigma_{k})$ be such that $S = \pi(A)$, and let $O$ be definable and open. Then
\[
S \cap O = \pi\bigl(A \cap (O \times \mathbb{R})\bigr),
\]
and $A \cap (O \times \mathbb{R}) \in \operatorname{Bool}(\Sigma_{k})$, because $O \times \mathbb{R} \in \Sigma_{1} \subseteq \Sigma_{k}$ by (1).

(3) We first show that the second assertion implies the first. Let $F \in \mathcal{G}$, and suppose that $F(S) \in \Sigma_{k}$ for every $S \in \Sigma_{k}$ with $S \subseteq \operatorname{dom} F$. Let $A \in \operatorname{Bool}(\Sigma_{k})$ with $A \subseteq \operatorname{dom} F$, and let $S_{1}, \dots, S_{p} \in \Sigma_{k}$ be such that $A$ is a Boolean combination of $S_{1}, \dots, S_{p}$. Then $A$ is the same Boolean combination, relative to $\operatorname{dom} F$, of the sets $S_{i} \cap \operatorname{dom} F$, which lie in $\Sigma_{k}$ by (2). Since $F$ is a bijection from $\operatorname{dom} F$ onto $\operatorname{codom} F$, the set $F(A)$ is that Boolean combination, relative to $\operatorname{codom} F$, of the sets $F(S_{i} \cap \operatorname{dom} F)$, which lie in $\Sigma_{k}$ by assumption. As $\operatorname{codom} F$ is a definable open set, it lies in $\Sigma_{1} \subseteq \Sigma_{k}$ by (1). Thus $F(A) \in \operatorname{Bool}(\Sigma_{k})$.

It remains to show that $F(S) \in \Sigma_{k}$ for every $F \in \mathcal{G}$ and every $S \in \Sigma_{k}$ with $S \subseteq \operatorname{dom} F$, by induction on $k$. For $k = 1$ this is Fact~\ref{fact:2.2}(1), applied to the restriction of $F$ to $S$. Suppose that it holds for $k$, let $F \in \mathcal{G}$, let $S \in \Sigma_{k+1}$ with $S \subseteq \operatorname{dom} F$, and let $B \in \operatorname{Bool}(\Sigma_{k})$ with $B \subseteq \mathbb{R}^{n+1}$ be such that $S = \pi(B)$. Then
\[
F(S) = \pi\bigl(G(B \cap (\operatorname{dom} F \times \mathbb{R}))\bigr) \quad \text{with } G := F \times \mathrm{id}_{\mathbb{R}} \in \mathcal{G},
\]
and $B \cap (\operatorname{dom} F \times \mathbb{R}) \in \operatorname{Bool}(\Sigma_{k})$, since $\operatorname{dom} F \times \mathbb{R}$ is a definable open set and hence lies in $\Sigma_{1} \subseteq \Sigma_{k}$ by (1). By the induction hypothesis and the first part of the proof, applied to $G$, the set $G(B \cap (\operatorname{dom} F \times \mathbb{R}))$ lies in $\operatorname{Bool}(\Sigma_{k})$. So $F(S) \in \Sigma_{k+1}$.

(4) For $\Sigma_{1}$ this was shown in the proof of (1). Let $S \in \Sigma_{k+1}$, and let $B \in \operatorname{Bool}(\Sigma_{k})$ be such that $S = \pi(B)$. Then
\[
S \times \mathbb{R} = \pi\bigl(\tau(B \times \mathbb{R})\bigr),
\]
where $\tau$ swaps the last two coordinates. Here $B \times \mathbb{R} \in \operatorname{Bool}(\Sigma_{k})$ by induction, and $\tau(B \times \mathbb{R}) \in \operatorname{Bool}(\Sigma_{k})$ by (3). Finally, if $A$ is a Boolean combination of sets $S_{1}, \dots, S_{p} \in \Sigma_{k+1}$, then $A \times \mathbb{R}$ is the same Boolean combination of the sets $S_{i} \times \mathbb{R}$.
\end{proof}

\begin{lemma}\label{lem:2.11} Every subset of $\mathbb{R}^{n}$ definable in $\mathcal{R}^{\circ}$ belongs to $\operatorname{Bool}(\Sigma_{k})$ for some $k$.
\end{lemma}

\begin{proof} The structure $\mathcal{R}^{\circ}$ is the reduct of $\mathcal{R}$ to the relational language $L^{\circ}$ with one relation symbol for every definable open subset of every $\mathbb{R}^{p}$. Parameters can be eliminated, since a parameter $c \in \mathbb{R}$ is named by the definable open set $\mathbb{R} \setminus \{c\}$. Thus it suffices to show, by induction on $L^{\circ}$-formulas $\varphi(x_{1}, \dots, x_{q})$, that the set defined by $\varphi$ in $\mathbb{R}^{q}$ lies in some $\operatorname{Bool}(\Sigma_{k})$. An atomic formula $U(x_{i_{1}}, \dots, x_{i_{p}})$ defines the preimage of the open set $U$ under a coordinate map $\mathbb{R}^{q} \to \mathbb{R}^{p}$, which is a definable open set and hence lies in $\Sigma_{1}$. An equation $x_{i} = x_{j}$ defines a definable closed set, which also lies in $\Sigma_{1}$. If $\varphi$ and $\psi$ define sets in $\operatorname{Bool}(\Sigma_{k_{1}})$ and $\operatorname{Bool}(\Sigma_{k_{2}})$, then $\neg \varphi$ and $\varphi \wedge \psi$ define sets in $\operatorname{Bool}(\Sigma_{\max(k_{1},k_{2})})$ by Lemma~\ref{lem:2.10}(1). Now let $\varphi$ define a set $A \subseteq \mathbb{R}^{q}$ in $\operatorname{Bool}(\Sigma_{k})$, let $j \in \{1, \dots, q\}$, and let $\sigma$ be the permutation moving the $j$-th coordinate to the last place. Then $\exists x_{j} \varphi$ defines $\pi(\sigma(A))$. By Lemma~\ref{lem:2.10}(3), the set $\sigma(A)$ lies in $\operatorname{Bool}(\Sigma_{k})$, so $\pi(\sigma(A))$ lies in $\Sigma_{k+1}$. Since $\forall x_{j} \varphi$ is equivalent to $\neg\exists x_{j} \neg \varphi$, universal quantifiers are covered as well. Finally, regarding $\varphi$ as a formula in more variables, or with its variables in a different order, changes the defined set by products with $\mathbb{R}$ and by coordinate permutations. This is covered by Lemma~\ref{lem:2.10}(3) and (4).
\end{proof}

\subsection{Sequence sets}\label{sec:2.3} 
Sequence sets replace $\mathbb{N}$ in our counting arguments. They provide the thresholds against which the widths of gaps of fibers are measured in Section~\ref{sec:3.2}, and a union of nowhere dense sets indexed by a sequence set is again nowhere dense (Lemma~\ref{lem:2.13}).

\begin{definition}\label{def:2.12} A set $D \subseteq (0, 1]$ is a \emph{sequence set} if $D$ is an infinite discrete definable set with $1 \in D$ such that $D \cup \{0\}$ is closed.
\end{definition}

A sequence set $D$ is countable, accumulates only at 0, and intersects every interval $[d, 1]$ with $d > 0$ in a finite set. If $\mathcal{R}^{\circ}$ is not o-minimal, then by \cite[2.8]{HM20} the structure $\mathcal{R}$ defines an infinite closed discrete set $\Delta \subseteq \mathbb{R}$. After replacing $\Delta$ by a subset and changing sign we may assume $\Delta \subseteq [1, \infty$). Then, by \cite[Lemma 2.3]{FH}, the set
\[
D := \{1\} \cup \{1/e : e \in \Delta\}
\]
is a sequence set. If $\mathcal{R}^{\circ}$ is o-minimal, Theorems A and B follow from o-minimal cell decomposition, since every cell is a grid and the cells that are not open are finitely many and nowhere dense, and Theorem C follows from \cite{HM20}, since then every set definable in $\mathcal{R}^{\circ}$ is $D_{\Sigma}$. \emph{We therefore assume from now on that $\mathcal{R}^{\circ}$ is not o-minimal and fix a sequence set $D$.}

The following reformulation of Fact~\ref{fact:2.7} is the form in which it is used throughout.

\begin{lemma}[{D-union lemma}]\label{lem:2.13} Let $(A_{d})_{d\in D}$ be a definable family of nowhere dense subsets of $\mathbb{R}^{n}$. Then $\bigcup_{d\in D} A_{d}$ is nowhere dense.
\end{lemma}

\begin{proof} For $t > 0$ let
\[
B_t := \bigcup\{A_d : d \in D,\ d \ge 1/t\}.
\]
Since $D \cap [1/t, 1]$ is finite, the set $B_{t}$ is a finite union of nowhere dense sets. So $B_{t}$ is nowhere dense. The family $(B_{t})_{t>0}$ is definable and increasing, and its union is $\bigcup_{d\in D} A_{d}$. Fact~\ref{fact:2.7} gives the claim.
\end{proof}

\subsection{Normalization to the open box}\label{sec:2.4} 
Several compactness arguments below require bounded fibers. We achieve this once and for all with the definable homeomorphism
\[
h : \mathbb{R} \to (-1,1), \qquad h(y) = \frac{y}{1+|y|},
\]
applied coordinatewise:
\[
H_n := h \times \cdots \times h : \mathbb{R}^n \to \mathbb{B}^n, \qquad \mathbb{B} := (-1, 1),
\]
so that $\mathbb{B}^{n}$ is the open box $(-1, 1)^{n}$. The map $H_{n}$ is a homeomorphism, is definable in the real field (hence in $\mathcal{R}^{\circ}$), and commutes with coordinate projections and permutations. It maps definable sets to definable sets, sets definable in $\mathcal{R}^{\circ}$ to sets definable in $\mathcal{R}^{\circ}$, open sets to open sets, nowhere dense sets to nowhere dense sets, and $D_{\Sigma}$ sets to $D_{\Sigma}$ sets (Fact~\ref{fact:2.2}(1)). The same holds for its inverse on subsets of $\mathbb{B}^{n}$.

\begin{corollary}\label{cor:2.14} Let $k, n \in \mathbb{N}$ with $k \ge 1$, and let $S \in \Sigma_{k+1}$ with $S \subseteq \mathbb{B}^{n}$. Then there is $B \in \operatorname{Bool}(\Sigma_{k})$ with $B \subseteq \mathbb{B}^{n+1}$ and $S = \pi(B)$.
\end{corollary}

\begin{proof} Let $A \in \operatorname{Bool}(\Sigma_{k})$ with $A \subseteq \mathbb{R}^{n+1}$ be such that $S = \pi(A)$. The definable open set $\mathbb{B}^{n} \times \mathbb{R}$ lies in $\Sigma_{1} \subseteq \Sigma_{k}$ by Lemma~\ref{lem:2.10}(1). Hence $A \cap (\mathbb{B}^{n} \times \mathbb{R})$ lies in $\operatorname{Bool}(\Sigma_{k})$, and it still projects onto $S$. The set
\[
B := (\mathrm{id}_{\mathbb{B}^n} \times h)\bigl(A \cap (\mathbb{B}^n \times \mathbb{R})\bigr)
\]
therefore lies in $\operatorname{Bool}(\Sigma_{k})$ by Lemma~\ref{lem:2.10}(3). It is contained in $\mathbb{B}^{n+1}$ and satisfies $\pi(B) = S$.
\end{proof}

\textbf{Convention.} In Sections~\ref{sec:3}--\ref{sec:6} all sets are subsets of a box $\mathbb{B}^{n}$, \emph{closed} means relatively closed in $\mathbb{B}^{n}$, and fibers $Z_{x}$ of a set $Z \subseteq \mathbb{B}^{m} \times \mathbb{B}^{j}$ are subsets of $\mathbb{B}^{j}$. Relatively closed definable subsets of $\mathbb{B}^{n}$ are $D_{\Sigma}$ and $F_{\sigma}$. Hence the facts of Section~\ref{sec:2.1} apply to them. A relatively closed subset of $\mathbb{B}$ with empty interior is nowhere dense, zero-dimensional (it has a basis of clopen sets), and locally compact.

\section{Fiber maps and lower semicontinuity}\label{sec:3} 
In this section we prove the first step of the strategy, namely that the points where the fiber map of a closed definable set fails to be lower semicontinuous project to a nowhere dense subset of the base (Theorem~\ref{thm:3.1}). We then count the gaps of the fibers against the sequence set $D$. This prepares the lamination theorem in Section~\ref{sec:4}.

\subsection{Lower semicontinuity of fiber maps}\label{sec:3.1} 
We first recall lower semicontinuity for maps whose values are subsets of a topological space. Let $W$ and $T$ be topological spaces, and let $Z \subseteq W \times T$. For $x \in W$ let $Z_{x} := \{t \in T : (x, t) \in Z\}$. The fiber map $x \mapsto Z_{x}$ is \emph{lower semicontinuous at} $(x, t) \in Z$ if for every neighborhood $O$ of $t$ there is a neighborhood $V$ of $x$ such that $Z_{u} \cap O \ne \emptyset$ for all $u \in V$. We write $\Lambda(Z)$ for the set of points of $Z$ at which the fiber map is not lower semicontinuous, and say that the fiber map is lower semicontinuous \emph{over} $x$ if $\Lambda(Z)_{x} = \emptyset$. For $W \subseteq \mathbb{B}^{m}$ and $T = \mathbb{B}^{j}$ it suffices to take the balls $B_{\varepsilon}(t)$ with $\varepsilon > 0$ for $O$. Equivalently, the projection $Z \to W$ is open at $(x, t)$, that is, it maps every neighborhood of $(x, t)$ in $Z$ onto a neighborhood of $x$. In particular, lower semicontinuity of fiber maps is preserved by homeomorphisms over $W$.

Lower semicontinuity can fail, but if $\mathcal{R}$ does not define $\mathbb{Z}$, then it fails only over a nowhere dense set. This is the step in which the strong Baire category theorem, a statement about single sets, becomes uniform over a base. For a closed definable $Z \subseteq \mathbb{B}^{m} \times \mathbb{B}^{j}$ we set
\[
E_{\mathrm{lsc}}(Z) := \operatorname{cl} \pi(\Lambda(Z)).
\]

\begin{theorem}[{lower semicontinuity theorem}]\label{thm:3.1} Let $Z \subseteq \mathbb{B}^{m} \times \mathbb{B}^{j}$ be closed and definable. Then $\pi(\Lambda(Z))$ is nowhere dense. Consequently $E_{\mathrm{lsc}}(Z)$ is a definable closed nowhere dense subset of $\mathbb{B}^{m}$, and the fiber map of $Z$ is lower semicontinuous over every point of $\mathbb{B}^{m} \setminus E_{\mathrm{lsc}}(Z)$.
\end{theorem}

\begin{proof} For $j = 0$, the set $\pi(\Lambda(Z))$ is $Z \setminus \operatorname{int}(Z)$, which is contained in $\operatorname{bd}(Z)$ and hence nowhere dense by Fact~\ref{fact:2.5}, since $Z$ is $D_{\Sigma}$. Now let $j \ge 1$. Fix $c := (2, 0, \dots, 0) \in \mathbb{R}^{j}$, a point outside $\operatorname{cl}(\mathbb{B}^{j})$, and set $A := Z \cup (\mathbb{B}^{m} \times \{c\})$. The set $Z$ is relatively closed in the open set $\mathbb{B}^{m} \times \mathbb{B}^{j}$, hence $D_{\Sigma}$, and so is $\mathbb{B}^{m} \times \{c\}$. Thus $A$ is $D_{\Sigma}$ by Fact~\ref{fact:2.2}(2). For every $x \in \mathbb{B}^{m}$ the fiber $A_{x} = Z_{x} \cup \{c\}$ is nonempty and contained in $[-2, 2]^{j}$. Let $V \subseteq \mathbb{B}^{m}$ be the dense definable open set given by Fact~\ref{fact:2.8}, applied with $U := \mathbb{B}^{m}$.

Let $x \in V$ and $y \in Z_{x}$, and let $\varepsilon > 0$. Shrinking $\varepsilon$, we may assume that $B_{\varepsilon}(y) \subseteq \mathbb{B}^{j}$. Since the map $u \mapsto \operatorname{cl}(A_{u})$ is continuous at $x$ with respect to the Hausdorff distance $d_{H}$, there is a neighborhood $O$ of $x$ such that $d_{H}(\operatorname{cl}(A_{u}), \operatorname{cl}(A_{x})) < \varepsilon$ for every $u \in O$. Let $u \in O$. Since $y \in \operatorname{cl}(A_{x})$, there is a point $z \in \operatorname{cl}(A_{u})$ with $|z - y| < \varepsilon$. Then $z \in B_{\varepsilon}(y) \subseteq \mathbb{B}^{j}$, so $z \ne c$. As $\operatorname{cl}(A_{u}) = \operatorname{cl}(Z_{u}) \cup \{c\}$, it follows that $z \in \operatorname{cl}(Z_{u}) \cap \mathbb{B}^{j} = Z_{u}$, since $Z_{u}$ is closed in $\mathbb{B}^{j}$. Hence $Z_{u} \cap B_{\varepsilon}(y) \ne \emptyset$ for every $u \in O$, and the fiber map of $Z$ is lower semicontinuous at $(x, y)$. This shows that $\pi(\Lambda(Z)) \subseteq \mathbb{B}^{m} \setminus V$, which is nowhere dense, because $V$ is open and dense. In both cases, the set $\pi(\Lambda(Z))$ is definable, so $E_{\mathrm{lsc}}(Z)$ is a definable closed nowhere dense subset of $\mathbb{B}^{m}$, and $\Lambda(Z)_{x} = \emptyset$ for every $x \in \mathbb{B}^{m} \setminus E_{\mathrm{lsc}}(Z)$.
\end{proof}

Theorem~\ref{thm:3.1} complements the Main Lemma of \cite{M05}, which shows that in a noiseless expansion of the real field the closures of the fibers of a definable set behave well off a nowhere dense subset of the base. Lower semicontinuity of the fiber map is a different statement, and we obtain it from Fact~\ref{fact:2.8}.

\begin{remark}\label{rem:3.2} The statement is uniform in parameters. If $(Z_{p})_{p\in P}$ is a definable family of closed sets, then $(\Lambda(Z_{p}))_{p\in P}$ and $(E_{\mathrm{lsc}}(Z_{p}))_{p\in P}$ are definable families. This is used in Section~\ref{sec:5}, where the theorem is applied to the compact sets $X_{r}$ of Definition~\ref{def:2.1}.
\end{remark}

\begin{definition}[{gaps}]\label{def:3.3} Let $F \subseteq \mathbb{B}$ be closed. A \emph{gap} of $F$ is a connected component of $\mathbb{B} \setminus F$, that is, an open interval $(\ell, r)$ with
\[
-1 \le \ell < r \le 1, \qquad \ell \in F \cup \{-1\}, \qquad r \in F \cup \{1\}.
\]
\end{definition}

Its \emph{width} is $r - \ell$. For intervals $h_{1}, h_{2} \subseteq \mathbb{B}$ we write $h_{1} < h_{2}$ if every point of $h_{1}$ is smaller than every point of $h_{2}$.

The width of a gap lies in $(0, 2]$. The gaps of $F$ are pairwise disjoint, so they are linearly ordered by $<$. Their union is $\mathbb{B} \setminus F$, which is dense in $\mathbb{B}$ if $F$ is nowhere dense.

\emph{Running example.} We return to the set $\Omega = \{(x, y, z) \in \mathbb{B}^{3} : y - x/2 \in \mathcal{C}, z \in \mathcal{C}, z \le x\}$ of the introduction, where $\mathcal{C} \subseteq [-1/2, 1/2]$ is a Cantor set with $\pm1/2 \in \mathcal{C}$. We view $\Omega$ as a subset of $\mathbb{B} \times \mathbb{B}^{2}$, over the base $\mathbb{B}$ of the coordinate $x$. The gaps of $\mathcal{C}$ are the two \emph{outer gaps} $(-1, -1/2)$ and $(1/2, 1)$ and the \emph{inner gaps} $(\ell, r)$ with $-1/2 < \ell < r < 1/2$. Let $\mathcal{C}_{r}$ be the set of points of $\mathcal{C}$ that are the right endpoint of a gap of $\mathcal{C}$. It contains $-1/2$ and is a countable dense subset of $\mathcal{C}$. The fiber of $\Omega$ over $x \in \mathbb{B}$ is
\[
\Omega _x = (x/2 + \mathcal{C}) \times \bigl(\mathcal{C} \cap (-\infty, x]\bigr).
\]
Its fiber map is lower semicontinuous at a point $(x, y, z) \in \Omega$ with $z < x$, since the point $(y - x/2, z)$ of $\mathcal{C} \times \mathcal{C}$ provides points of the fibers over all bases close to $x$. If $z = x$, then for bases $b < x$ the fiber $\Omega_{b}$ contains a point near height $x$ if and only if $x$ is a limit of points of $\mathcal{C}$ from the left. Therefore
\[
\Lambda(\Omega ) = \{(x,\ x/2 + t,\ x) : x \in \mathcal{C}_r,\ t \in \mathcal{C}\},
\]
so $\pi(\Lambda(\Omega)) = \mathcal{C}_{r}$. This set is countable and nowhere dense, as Theorem~\ref{thm:3.1} predicts, and $E_{\mathrm{lsc}}(\Omega) = \operatorname{cl}(\mathcal{C}_{r}) = \mathcal{C}$. The fiber map of the set $Z = \{(x, y) \in \mathbb{B}^{2} : y - x/2 \in \mathcal{C}\}$ is lower semicontinuous over every point of $\mathbb{B}$. The gaps of the fiber $Z_{x} = x/2 + \mathcal{C}$ are the translates $(x/2 + \ell, x/2 + r)$ of the inner gaps $(\ell, r)$ of $\mathcal{C}$ and the two outer gaps $(-1, x/2 - 1/2)$ and $(x/2 + 1/2, 1)$. If $y$ lies in the gap $(a/2 + \ell, a/2 + r)$ of $Z_{a}$, then for $b$ close to $a$ the gap of $Z_{b}$ containing $y$ is $(b/2 + \ell, b/2 + r)$.

\subsection{The good base and the gap counts}\label{sec:3.2} 
For a closed definable set with one fiber coordinate, we now count, for each $d \in D$, the gaps of the fibers that are wider than $d$. These counts are lower semicontinuous on the good base (Definition~\ref{def:3.4}), and constant on the connected components of the complement of a closed nowhere dense set (Lemma~\ref{lem:3.6}). This is what the lamination theorem needs.

\begin{definition}[{good base, gap counts and exceptional set}]\label{def:3.4} Let $Z \subseteq \mathbb{B}^{m} \times \mathbb{B}$ be closed and definable with empty interior, and let $B_{0} := \{x \in \mathbb{B}^{m} : Z_{x} \text{ has interior }\}$. The \emph{good base} of $Z$ is
\[
O_Z := \mathbb{B}^m \setminus \operatorname{cl}\bigl(B_0 \cup \pi(\Lambda(Z))\bigr).
\]
\end{definition}

For $x \in \mathbb{B}^{m}$ and $y \in \mathbb{B} \setminus Z_{x}$ let $g_{Z}(x, y)$ be the gap of $Z_{x}$ containing $y$. For $d \in D$ and $x \in O_{Z}$ let $n_{d}(x)$ be the number of gaps of $Z_{x}$ of width greater than $d$. Let $J_{d}$ be the set of points $x \in O_{Z}$ for which there are $\ell, r \in [-1, 1]$ with $r - \ell = d$ such that for every $\varepsilon > 0$ there are a point $b \in O_{Z}$ with $|b - x| < \varepsilon$ and a gap of $Z_{b}$ of width greater than $d$ whose endpoints lie within $\varepsilon$ of $\ell$ and $r$. The \emph{exceptional set of the lamination} is
\[
E_{\mathrm{lam}}(Z) := (\mathbb{B}^m \setminus O_Z) \cup \operatorname{cl}\Bigl(\bigcup_{d \in D} J_d\Bigr).
\]
By Fact~\ref{fact:2.2}(4), the set $B_{0}$ is $D_{\Sigma}$. By Fact~\ref{fact:2.3} it has empty interior. Therefore it is nowhere dense by Fact~\ref{fact:2.4}. Together with Theorem~\ref{thm:3.1} this shows that the good base $O_{Z}$ is a definable dense open subset of $\mathbb{B}^{m}$ such that for every $x \in O_{Z}$ the fiber $Z_{x}$ is nowhere dense and the fiber map of $Z$ is lower semicontinuous over $x$. For $x \in O_{Z}$ the gaps of $Z_{x}$ of width greater than $d$ are pairwise disjoint subintervals of $(-1, 1)$ of length greater than $d$. So there are at most $2/d$ of them, and $n_{d}(x) \le 2/d$. The family $(J_{d})_{d\in D}$ is definable. Its members consist of the base points over which some gap of width exactly $d$ is a limit of gaps of width greater than $d$ at nearby base points. A gap of width exactly $d$ near $x$ contributes to $J_{d}$ only if it is a limit of wider gaps.

Lemmas~\ref{lem:3.5} and \ref{lem:3.6} adapt the uniform finiteness argument of o-minimality, due to Knight, Pillay and Steinhorn \cite{KPS86} (see also \cite[Chapter 3]{vdD98}), and its d-minimal version in \cite{FH}. They follow the gaps of the fibers instead of their points. The lower semicontinuity given by Theorem~\ref{thm:3.1} is the main tool.

\begin{lemma}[{following finitely many gaps}]\label{lem:3.5} Let $Z \subseteq \mathbb{B}^{m} \times \mathbb{B}$ be closed and definable with empty interior, with good base $O_{Z}$.

\begin{enumerate}
\item Let $a \in O_{Z}$, and let $y \in \mathbb{B}$ be such that $(a, y) \notin Z$. Then $g_{Z}(b, y)$ is defined for all $b$ in a neighborhood of $a$, and its endpoints depend continuously on $b$ there.
\item Let $x \in O_{Z}$, let $g_{1}, \dots, g_{n}$ be gaps of $Z_{x}$ with $g_{1} < \cdots < g_{n}$, and for every $i \in \{1, \dots, n\}$ let $y_{i} \in g_{i}$. Then there is a neighborhood $V \subseteq O_{Z}$ of $x$ such that for every $b \in V$ the gaps $g_{Z}(b, y_{1}), \dots, g_{Z}(b, y_{n})$ are defined and satisfy $g_{Z}(b, y_{1}) < \cdots < g_{Z}(b, y_{n})$, and their endpoints depend continuously on $b \in V$.
\item Let $x \in O_{Z}$, let $(b_{k})_{k\in \mathbb{N}}$ be a sequence in $O_{Z}$ converging to $x$, let $\ell, r \in [-1, 1]$ be such that $\ell < r$, and let $(\ell_{k}, r_{k})$ be a gap of $Z_{b_{k}}$ for every $k \in \mathbb{N}$, such that $\ell_{k} \to \ell$ and $r_{k} \to r$ as $k \to \infty$. Then $(\ell, r)$ is a gap of $Z_{x}$, and for every $y \in (\ell, r)$ we have $(\ell_{k}, r_{k}) = g_{Z}(b_{k}, y)$ for all large $k$.
\end{enumerate}
\end{lemma}

\begin{proof} (1) Since $Z$ is closed and $O_{Z}$ is open, there is a neighborhood $V \subseteq O_{Z}$ of a with $(b, y) \notin Z$ for all $b \in V$. It suffices to show continuity at $a$, since the same argument applies at every point of $V$. Let $\ell, r \in [-1, 1]$ be such that $g_{Z}(a, y) = (\ell, r)$, let $(b_{k})_{k\in \mathbb{N}}$ be a sequence in $V$ converging to $a$, and for every $k \in \mathbb{N}$ let $\ell_{k}, r_{k} \in [-1, 1]$ be such that $g_{Z}(b_{k}, y) = (\ell_{k}, r_{k})$. We show that $\ell_{k} \to \ell$ as $k \to \infty$; the argument for $r_{k}$ is symmetric. First, towards a contradiction, suppose that $\ell_{k} \ge \ell + \eta$ for some $\eta > 0$ and infinitely many $k$. For those $k$ we have $\ell_{k} \in Z_{b_{k}}$, and a subsequence of these points converges to some $z \in [\ell + \eta, y]$. Then $(a, z) \in Z$ since $Z$ is closed, which contradicts ($\ell, y] \cap Z_{a} = \emptyset$. Hence $\lim \sup \ell_{k} \le \ell$. If $\ell = -1$, this gives $\ell_{k} \to \ell$ as $k \to \infty$, since $\ell_{k} \ge -1$. Suppose next that $\ell > -1$, so that $\ell \in Z_{a}$, and let $\eta > 0$ be such that $\eta < y - \ell$. Since $a \in O_{Z}$, the fiber map of $Z$ is lower semicontinuous at $(a, \ell)$. Thus for large $k$ there is $z_{k} \in Z_{b_{k}}$ with $|z_{k} - \ell| < \eta$. Then $z_{k} < y$, and therefore $\ell_{k} \ge z_{k} > \ell - \eta$. Hence $\lim \inf \ell_{k} \ge \ell - \eta$. Since $\eta > 0$ was arbitrary and $\lim \sup \ell_{k} \le \ell$, we get $\ell_{k} \to \ell$ as $k \to \infty$.

(2) By (1) there is a neighborhood $V$ of $x$ such that for every $b \in V$ the gaps $g_{Z}(b, y_{i})$ are defined and their endpoints depend continuously on $b \in V$. Let $i \in \{1, \dots, n - 1\}$. Since $y_{i} \in g_{i}$, we have $g_{Z}(x, y_{i}) = g_{i}$. Since $g_{i} < g_{i+1}$, the right endpoint of $g_{i}$ is smaller than $y_{i+1}$. By continuity, the right endpoint of $g_{Z}(b, y_{i})$ is smaller than $y_{i+1}$ for every $b$ in a neighborhood of $x$, and we shrink $V$ accordingly. Then for every $b \in V$ the point $y_{i+1}$ lies above $g_{Z}(b, y_{i})$, so $g_{Z}(b, y_{i})$ and $g_{Z}(b, y_{i+1})$ are distinct, hence disjoint, gaps of $Z_{b}$, and $g_{Z}(b, y_{i}) < g_{Z}(b, y_{i+1})$.

(3) Since $Z_{x}$ is nowhere dense, there is $y_{0} \in (\ell, r) \setminus Z_{x}$. For large $k$ we have $y_{0} \in (\ell_{k}, r_{k})$, so $(\ell_{k}, r_{k}) = g_{Z}(b_{k}, y_{0})$. By (1), these gaps converge to $g_{Z}(x, y_{0})$. So $(\ell, r) = g_{Z}(x, y_{0})$ is a gap of $Z_{x}$. Every $y \in (\ell, r)$ lies in $(\ell_{k}, r_{k})$ for large $k$, and then $(\ell_{k}, r_{k}) = g_{Z}(b_{k}, y)$.
\end{proof}

\begin{lemma}\label{lem:3.6} Let $Z \subseteq \mathbb{B}^{m} \times \mathbb{B}$ be closed and definable with empty interior, with good base $O_{Z}$, let $d \in D$, and let $n_{d}, J_{d}$ and $E_{\mathrm{lam}}(Z)$ be as in Definition~\ref{def:3.4}.

\begin{enumerate}
\item The function $n_{d}$ is lower semicontinuous on $O_{Z}$.
\item The function $n_{d}$ is locally constant on $O_{Z} \setminus J_{d}$, and $J_{d}$ is nowhere dense.
\item The set $E_{\mathrm{lam}}(Z)$ is a definable closed nowhere dense subset of $\mathbb{B}^{m}$, and $n_{d}$ is constant on every connected component of $\mathbb{B}^{m} \setminus E_{\mathrm{lam}}(Z)$.
\end{enumerate}
\end{lemma}

\begin{proof} (1) Let $x \in O_{Z}$, and let $n := n_{d}(x)$. Let $g_{1}, \dots, g_{n}$ be the gaps of $Z_{x}$ of width greater than $d$, with $g_{1} < \cdots < g_{n}$, for every $i \in \{1, \dots, n\}$ let $y_{i} \in g_{i}$, and let $V \subseteq O_{Z}$ be as in Lemma~\ref{lem:3.5}(2). For every $b \in V$ the gaps $g_{Z}(b, y_{1}) < \cdots < g_{Z}(b, y_{n})$ are $n$ distinct gaps of $Z_{b}$. Their endpoints depend continuously on $b$, and for $b = x$ they are $g_{1}, \dots, g_{n}$, whose widths exceed $d$. Shrinking $V$, we may therefore assume that all of them have width greater than $d$ for every $b \in V$. Thus $n_{d}(b) \ge n = n_{d}(x)$ for every $b \in V$. Since $n_{d}$ takes values in $\mathbb{N}$ and $x \in O_{Z}$ was arbitrary, $n_{d}$ is lower semicontinuous on $O_{Z}$.

(2) Let $x \in O_{Z}$, and let $n, g_{1}, \dots, g_{n}, y_{1}, \dots, y_{n}$ and $V$ be as in the proof of (1). Suppose first that $n_{d}$ is not locally constant at $x$. Since $n_{d} \ge n$ on $V$, every neighborhood of $x$ contains a point $b$ with $n_{d}(b) > n$. Thus there is a sequence $(x_{k})_{k\in \mathbb{N}}$ in $V$ converging to $x$ with $n_{d}(x_{k}) > n$ for every $k \in \mathbb{N}$. For every $k \in \mathbb{N}$ there is then a gap $(\ell_{k}, r_{k})$ of $Z_{x_{k}}$ of width greater than $d$ that differs from $g_{Z}(x_{k}, y_{1}), \dots, g_{Z}(x_{k}, y_{n})$. Passing to a subsequence, we may assume that there are $\ell, r \in [-1, 1]$ such that $\ell_{k} \to \ell$ and $r_{k} \to r$ as $k \to \infty$. Since $r_{k} - \ell_{k} > d$ for every $k \in \mathbb{N}$, we have $r - \ell \ge d$. Towards a contradiction, suppose that $r - \ell > d$. By Lemma~\ref{lem:3.5}(3), the interval $(\ell, r)$ is then a gap of $Z_{x}$ of width greater than $d$, so it is some $g_{i}$, and $(\ell_{k}, r_{k}) = g_{Z}(x_{k}, y_{i})$ for large $k$. This contradicts the choice of the gaps $(\ell_{k}, r_{k})$. So $r - \ell = d$, and $x \in J_{d}$ by Definition~\ref{def:3.4}. Hence $n_{d}$ is locally constant on $O_{Z} \setminus J_{d}$.

Now let $x \in J_{d}$, and let $n, g_{1}, \dots, g_{n}, y_{1}, \dots, y_{n}$ and $V$ be as in the proof of (1) for this $x$. By Definition~\ref{def:3.4}, there are $\ell, r \in [-1, 1]$ with $r - \ell = d$, a sequence $(x_{k})_{k\in \mathbb{N}}$ in $V$ converging to $x$ and, for every $k \in \mathbb{N}$, a gap $(\ell_{k}, r_{k})$ of $Z_{x_{k}}$ of width greater than $d$, such that $\ell_{k} \to \ell$ and $r_{k} \to r$ as $k \to \infty$. By Lemma~\ref{lem:3.5}(2), the gaps $g_{Z}(x_{k}, y_{1}), \dots, g_{Z}(x_{k}, y_{n})$ converge to $g_{1}, \dots, g_{n}$, whose widths exceed $d$. Since the width of $(\ell_{k}, r_{k})$ converges to $d$, for large $k$ the gap $(\ell_{k}, r_{k})$ differs from $g_{Z}(x_{k}, y_{1}), \dots, g_{Z}(x_{k}, y_{n})$. Thus $n_{d}(x_{k}) \ge n + 1$ for large $k$. By (1), the set $\{b \in O_{Z} : n_{d}(b) \ge n + 1\}$ is open. Since $n_{d}(x) = n$, the point $x$ lies in its closure but not in it, that is, in its boundary. Moreover $n + 1 \le 2/d$, since $n_{d} \le 2/d$. So $J_{d}$ is contained in the union of the boundaries of the finitely many open sets $\{b \in O_{Z} : n_{d}(b) \ge p\}$ with $p \in \mathbb{N}$ and $1 \le p \le 2/d$. Boundaries of open sets are nowhere dense, so $J_{d}$ is nowhere dense.

(3) The family $(J_{d})_{d\in D}$ is definable, as noted after Definition~\ref{def:3.4}, and it consists of nowhere dense sets by (2). Hence $\bigcup_{d\in D} J_{d}$ is nowhere dense by Lemma~\ref{lem:2.13}, and $E_{\mathrm{lam}}(Z)$ is nowhere dense, being the union of the closed nowhere dense set $\mathbb{B}^{m} \setminus O_{Z}$ and the closure of a nowhere dense set. It is definable and closed. Let $W$ be a connected component of $\mathbb{B}^{m} \setminus E_{\mathrm{lam}}(Z)$. Then $W$ is an open connected subset of $O_{Z} \setminus J_{d}$. By (2), the function $n_{d}$ is locally constant on $W$. Since $W$ is connected, $n_{d}$ is constant on $W$.
\end{proof}

\begin{figure}[htbp]\centering
\begin{tikzpicture}[x=1cm,y=1cm,line cap=round]
  \def\cantorints{-0.5/-0.4630, -0.4259/-0.3889, -0.2778/-0.2407, -0.2037/-0.1667, 0.1667/0.2037, 0.2407/0.2778, 0.3889/0.4259, 0.4630/0.5}
  \begin{scope}[shift={(0,0)}]
    \fill[gray!12] (0,0) -- (5,0) -- (5,2.5) -- cycle;
    \fill[gray!12] (0,2.5) -- (5,5) -- (0,5) -- cycle;
    \foreach \a/\b in \cantorints {
      \fill[gray!60] ({0},{2.5*(-0.5+\a+1)}) -- ({5},{2.5*(0.5+\a+1)}) -- ({5},{2.5*(0.5+\b+1)}) -- ({0},{2.5*(-0.5+\b+1)}) -- cycle;
    }
    \draw[gray!60] (0,0) rectangle (5,5);
    \node[anchor=east] at (-0.05,2.5) {\small $y$};
    \node[anchor=south] at (2.5,5.05) {\small $Z = \{\,y - x/2 \in \mathcal{C}\,\}$};
    \node[anchor=west,inner sep=1pt] at (5.1,0.6) {\scriptsize $(-1,\ x/2 - 1/2)$};
    \node[anchor=east,inner sep=1pt] at (-0.1,4.4) {\scriptsize $(x/2 + 1/2,\ 1)$};
    \draw[dashed] (1.5,-2.75) -- (1.5,5);
    \draw[dashed] (3.5,-2.75) -- (3.5,5);
    \draw[<->,>=stealth,thick] (1.5,0) -- (1.5,0.75) node[midway,left] {\scriptsize $d$};
    \draw[<->,>=stealth,thick] (3.5,4.25) -- (3.5,5) node[midway,right] {\scriptsize $d$};
    \draw[<->,>=stealth] (4.4,{2.5*(0.7/2-0.1667+1)}) -- (4.4,{2.5*(0.7/2+0.1667+1)}) node[midway,right] {\scriptsize $> d$};
  \end{scope}
  \begin{scope}[shift={(0,-2.6)}]
    \draw[->,>=stealth] (0,0) -- (5.3,0) node[right] {\small $x$};
    \draw[->,>=stealth] (0,0) -- (0,1.7);
    \node[anchor=south] at (0,1.72) {\small $n_d(x)$};
    \foreach \v/\h in {2/0.6, 3/1.2} {
      \draw (0,\h) -- (-0.08,\h) node[left] {\scriptsize $\v$};
      \draw[gray!40,densely dotted] (0,\h) -- (5,\h);
    }
    \draw[very thick] (0,0.6) -- (1.5,0.6);
    \draw[very thick] (1.5,1.2) -- (3.5,1.2);
    \draw[very thick] (3.5,0.6) -- (5,0.6);
    \fill (1.5,0.6) circle (1.6pt);
    \fill (3.5,0.6) circle (1.6pt);
    \draw[fill=white] (1.5,1.2) circle (1.6pt);
    \draw[fill=white] (3.5,1.2) circle (1.6pt);
    \node[anchor=north] at (1.5,-0.05) {\scriptsize $2d - 1$};
    \node[anchor=north] at (3.5,-0.05) {\scriptsize $1 - 2d$};
    \node[anchor=north] at (0,-0.05) {\scriptsize $-1$};
    \node[anchor=north] at (5,-0.05) {\scriptsize $1$};
  \end{scope}
\end{tikzpicture}
\caption{The running example of the introduction, as discussed in Section~3.2: the set $Z$ with its two outer gaps, and the number $n_d(x)$, which jumps at the two points of $J_d$.}\label{fig-jumps}
\end{figure}
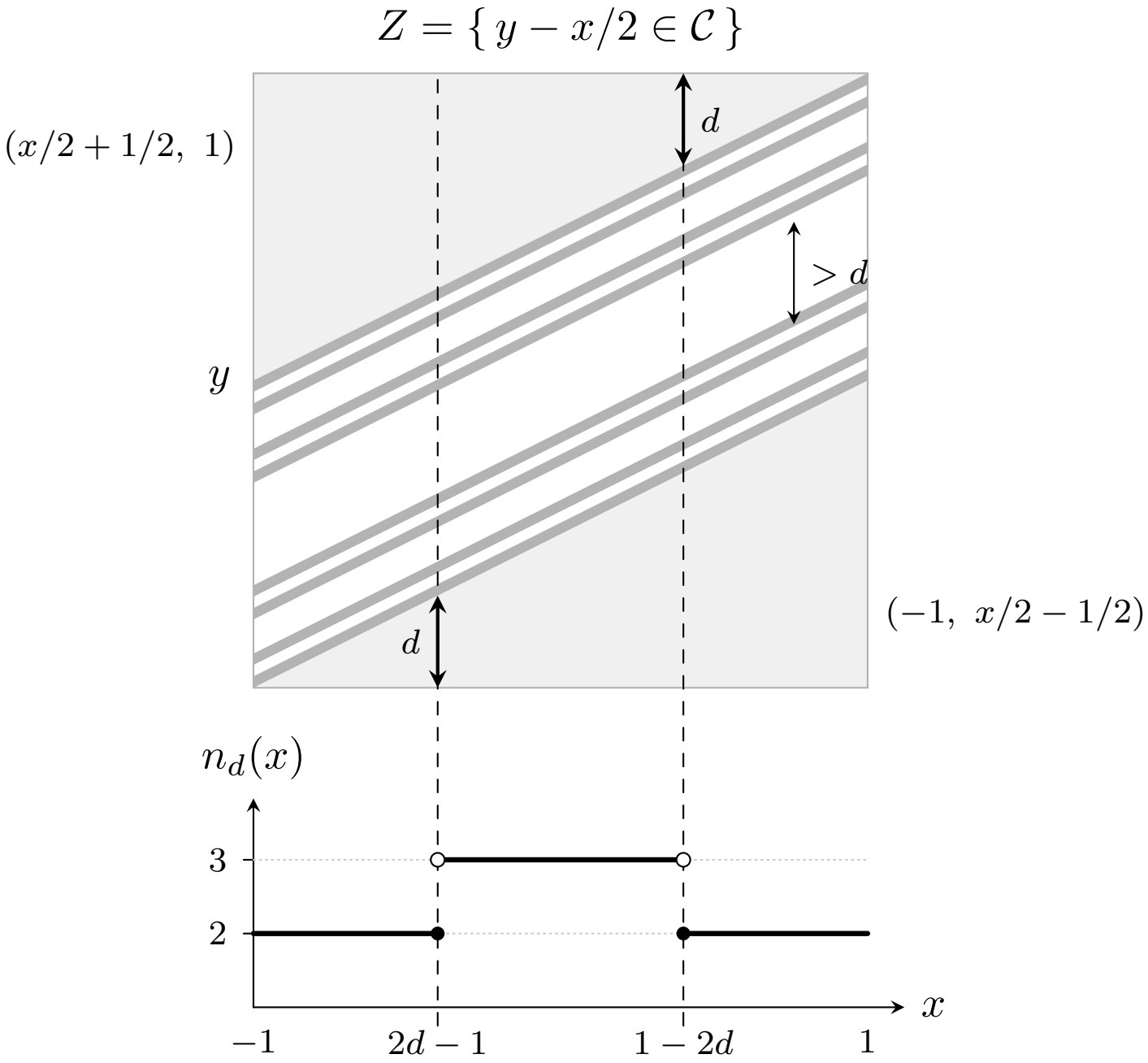

\emph{Running example.} Recall from the introduction the set $Z = \{(x, y) \in \mathbb{B}^{2} : y - x/2 \in \mathcal{C}\}$, where $\mathcal{C} \subseteq [-1/2, 1/2]$ is a Cantor set with $\pm1/2 \in \mathcal{C}$ such that the expansion of the real field by $\mathcal{C}$ does not define $\mathbb{Z}$. For this set both $B_{0}$ and $\Lambda(Z)$ are empty, since $Z$ is the image of $\mathbb{B} \times \mathcal{C}$ under the homeomorphism $(x, t) \mapsto (x, x/2 + t)$ over $\mathbb{B}$. Hence the good base of $Z$ is all of $\mathbb{B}$. The gaps of $Z_{x}$ of width greater than $d$ are the translates of the inner gaps of $\mathcal{C}$ of width greater than $d$, together with those of the two outer gaps $(-1, x/2 - 1/2)$ and $(x/2 + 1/2, 1)$ whose widths $x/2 + 1/2$ and $1/2 - x/2$ are greater than $d$. The number $n_{d}(x)$ therefore jumps exactly at the points $x$ with $x/2 + 1/2 = d$ or $1/2 - x/2 = d$, so that $J_{d} = \{2d - 1, 1 - 2d\} \cap \mathbb{B}$. Consequently
\[
E_{\mathrm{lam}}(Z) = \operatorname{cl}\Bigl(\bigcup_{d \in D} J_d\Bigr) = \{\pm(1 - 2d) : d \in D\} \cap \mathbb{B},
\]
a closed discrete subset of $\mathbb{B}$, consisting of the points over which an outer gap of $Z_{x}$ has width exactly an element of $D$. An inner gap whose width happens to be some $d \in D$ does not contribute to $J_{d}$, since it is not a limit of gaps of width greater than $d$. Figure \ref{fig-jumps} shows the set $Z$ and the jumps of $n_{d}$.

\section{Lamination of closed definable sets}\label{sec:4} 
In this section we show that closed definable sets with empty interior and one fiber coordinate are laminated off a nowhere dense subset of the base (Theorem~\ref{thm:4.7}), and we describe how laminated sets combine by fiber products (Section~\ref{sec:4.2}).

\subsection{Laminations and the lamination theorem}\label{sec:4.1} 
We first define laminations and their leaves, and then prove the lamination theorem.

\begin{definition}[{laminations}]\label{def:4.1} Let $W \subseteq \mathbb{B}^{m}$ be connected and let $X \subseteq \mathbb{B}^{m} \times \mathbb{B}^{j}$. A \emph{lamination of $X$ over $W$} is a homeomorphism $\Psi : W \times T \to X \cap (W \times \mathbb{B}^{j})$ with $\pi \circ \Psi = \operatorname{pr}_{W}$, that is, with $\pi(\Psi(x, t)) = x$ for every $(x, t) \in W \times T$, where $T$, the \emph{transversal}, is a zero-dimensional Hausdorff space (that is, having a basis of clopen sets). We write $\Psi_{x}(t)$ for the point $y \in \mathbb{B}^{j}$ such that $\Psi(x, t) = (x, y)$. For $t \in T$ the set $\Psi(W \times \{t\})$ is a \emph{leaf} of $\Psi$. Let $U \subseteq \mathbb{B}^{m}$ be open. A set $Y \subseteq \mathbb{B}^{m} \times \mathbb{B}^{j}$ is \emph{laminated over $U$} if for every connected component $W$ of $U$ there is a lamination of $\operatorname{cl}(Y)$ over $W$ such that $Y \cap (W \times \mathbb{B}^{j})$ is a union of its leaves. The leaves of this lamination contained in $Y$ are the \emph{leaves} of $Y$ over $W$. If $X$ is closed and laminated over $U$, a set $A \subseteq X$ is a \emph{sublamination} of $X$ over a connected component $W$ of $U$ if $A \cap (W \times \mathbb{B}^{j})$ is a union of leaves of $X$ over $W$. For an arbitrary set $A$, we apply this terminology to $A \cap X$.
\end{definition}

Laminated sets are closely related to the special submanifolds of Miller \cite{M05}. Recall that a $d$-dimensional submanifold $M$ of $\mathbb{R}^{n}$ is \emph{special} if there is a coordinate projection $\mu : \mathbb{R}^{n} \to \mathbb{R}^{d}$ such that every $y \in \mu(M)$ has an open box $B$ around it for which $\mu$ maps each connected component of $M \cap \mu^{-1}(B)$ homeomorphically onto $B$. By \cite[Theorem 4]{M05}, every set definable in a strongly d-minimal expansion of the real field is a finite union of special submanifolds. A gap in the proof was later closed by Thamrongthanyalak \cite[Theorem B]{T19}. Thus, up to a permutation of coordinates, a special submanifold is locally a union of graphs of continuous maps indexed by a discrete set. A laminated set is a union of such graphs indexed by an arbitrary zero-dimensional space, for example a Cantor set, and in general it is not a manifold.

We allow $m = 0$ and $j = 0$, with $\mathbb{B}^{0}$ a point. For $m = 0$, a closed zero-dimensional set $X \subseteq \mathbb{B}^{j}$ is laminated over the point by the identity, and every subset of $X$ is a sublamination. For $j = 0$, the set $\mathbb{B}^{m} = \mathbb{B}^{m} \times \mathbb{B}^{0}$ is laminated over every open $U \subseteq \mathbb{B}^{m}$, and its only leaf over a connected component $W$ of $U$ is $W$. If $X \cap (W \times \mathbb{B}^{j})$ is closed in $W \times \mathbb{B}^{j}$, then the transversal of a lamination of $X$ over $W$ is homeomorphic to a fiber $X_{x}$, a closed subset of $\mathbb{B}^{j}$, and hence locally compact.

\begin{lemma}\label{lem:4.2} Let $X \subseteq \mathbb{B}^{m} \times \mathbb{B}^{j}$ be closed.

\begin{enumerate}
\item Let $W \subseteq \mathbb{B}^{m}$ be open and connected, and let $\Psi : W \times T \to X \cap (W \times \mathbb{B}^{j})$ be a lamination. Then the leaves of $\Psi$ are the connected components of $X \cap (W \times \mathbb{B}^{j})$.
\item Let $V \subseteq U \subseteq \mathbb{B}^{m}$ be open, and let $Y \subseteq \mathbb{B}^{m} \times \mathbb{B}^{j}$ be laminated over $U$. Then $Y$ is laminated over $V$. Moreover, if $Y = X$, then every sublamination of $X$ over a connected component of $U$ is a sublamination of $X$ over every connected component of $V$ contained in it.
\end{enumerate}
\end{lemma}

\begin{proof} (1) Every leaf $\Psi(W \times \{t\})$ is homeomorphic to $W$, hence connected. Since $\Psi$ is a bijection, the leaves partition $X \cap (W \times \mathbb{B}^{j})$. The map $\operatorname{pr}_{T} \circ \Psi^{-1}$ is continuous, so it sends every nonempty connected subset of $X \cap (W \times \mathbb{B}^{j})$ to a nonempty connected subset of $T$. Since $T$ is zero-dimensional, such a subset is a single point. Thus every connected subset of $X \cap (W \times \mathbb{B}^{j})$ lies in a single leaf. As the leaves are connected, they are the connected components of $X \cap (W \times \mathbb{B}^{j})$.

(2) Let $W_{0}$ be a connected component of $V$, and let $W$ be the connected component of $U$ containing $W_{0}$. The restriction of a lamination $\Psi : W \times T \to \operatorname{cl}(Y) \cap (W \times \mathbb{B}^{j})$ to $W_{0} \times T$ is a lamination of $\operatorname{cl}(Y)$ over $W_{0}$, whose leaves are the intersections of the leaves of $\Psi$ with $W_{0} \times \mathbb{B}^{j}$. Hence $Y \cap (W_{0} \times \mathbb{B}^{j})$ is a union of its leaves, and the same argument applies to sublaminations.
\end{proof}

\begin{definition}[{bands}]\label{def:4.3} Let $W \subseteq \mathbb{B}^{m}$ be connected. A \emph{band} over $W$ is a set
\[
(\ell, r) := \{(x, y) : x \in W,\ \ell(x) < y < r(x)\},
\]
where $\ell < r$ are continuous functions from $W$ to $[-1, 1]$. Let $Z \subseteq \mathbb{B}^{m} \times \mathbb{B}$ be such that $Z_{x}$ is closed in $\mathbb{B}$ for every $x \in W$. A \emph{complementary band} of $Z$ over $W$ is a band $(\ell, r)$ over $W$ such that $(\ell(x), r(x))$ is a gap of $Z_{x}$ for every $x \in W$. For $U \subseteq \mathbb{B}^{m}$, a band, or a complementary band of $Z$, \emph{over $U$} is one over a connected component of $U$.
\end{definition}

\begin{lemma}\label{lem:4.4} Let $U \subseteq \mathbb{B}^{m}$ be open, and let $Z \subseteq \mathbb{B}^{m} \times \mathbb{B}$ be such that $Z_{x}$ is closed in $\mathbb{B}$ for every $x \in U$. Then every complementary band of $Z$ over $U$ is a connected component of $(U \times \mathbb{B}) \setminus Z$.
\end{lemma}

\begin{proof} Let $\mathbf{B}$ be a complementary band of $Z$ over $U$. By Definition~\ref{def:4.3}, there are a connected component $W$ of $U$ and continuous functions $\ell < r$ from $W$ to $[-1, 1]$ such that $\mathbf{B} = (\ell, r)$ and $(\ell(x), r(x))$ is a gap of $Z_{x}$ for every $x \in W$. Since $W$ is open and $\ell$ and $r$ are continuous, the set $\mathbf{B}$ is open. It is connected, since $(x, t) \mapsto (x, (1 - t)\ell(x) + t r(x))$ is a homeomorphism from $W \times (0, 1)$ onto $\mathbf{B}$. The boundary of $\mathbf{B}$ in $W \times \mathbb{B}$ consists of the points $(x, \ell(x))$ and $(x, r(x))$ with $x \in W$ that lie in $W \times \mathbb{B}$. These points lie in $Z$, since an endpoint of a gap of $Z_{x}$ that lies in $\mathbb{B}$ belongs to $Z_{x}$. Thus $\mathbf{B}$ is closed in $(W \times \mathbb{B}) \setminus Z$. As $\mathbf{B}$ is also open and connected, it is a connected component of $(W \times \mathbb{B}) \setminus Z$. Since $W$ is a connected component of $U$, the set $(W \times \mathbb{B}) \setminus Z$ is open and closed in $(U \times \mathbb{B}) \setminus Z$. Hence $\mathbf{B}$ is also a connected component of $(U \times \mathbb{B}) \setminus Z$.
\end{proof}

Not every connected component of $(U \times \mathbb{B}) \setminus Z$ need be a complementary band. For $m = 0$, the complementary bands of a closed nowhere dense set $Z \subseteq \mathbb{B}$ over $\mathbb{B}^{0}$ are its gaps (Definition~\ref{def:3.3}).

\begin{lemma}[{laminations with one fiber coordinate}]\label{lem:4.5} Let $W \subseteq \mathbb{B}^{m}$ be open and connected, let $Z \subseteq \mathbb{B}^{m} \times \mathbb{B}$ be closed, and let $\Psi : W \times T \to Z \cap (W \times \mathbb{B})$ be a lamination.

\begin{enumerate}
\item For every $t \in T$ the leaf $\Psi(W \times \{t\})$ is the graph of the continuous function $x \mapsto \Psi_{x}(t)$ on $W$, and there is a linear order on $T$ such that $\Psi_{x} : T \to Z_{x}$ is an order isomorphism for every $x \in W$.
\item Every connected component of $(W \times \mathbb{B}) \setminus Z$ is a complementary band $\{(x, y) : x \in W, \ell(x) < y < r(x)\}$ of $Z$ over $W$, where each of $\ell$ and $r$ is either a function $x \mapsto \Psi_{x}(t)$ with $t \in T$ or one of the constants $-1$ and 1.
\end{enumerate}
\end{lemma}

\begin{proof} (1) For $t \in T$ let $\varphi_{t} : W \to \mathbb{B}$ be given by $\varphi_{t}(x) := \Psi_{x}(t)$. Since $\Psi(x, t) = (x, \varphi_{t}(x))$ for every $x \in W$, the leaf $\Psi(W \times \{t\})$ is the graph of $\varphi_{t}$. The function $\varphi_{t}$ is continuous, since it is the composition of the continuous map $x \mapsto \Psi(x, t)$ with the projection to $\mathbb{B}$. Since $\Psi$ is injective, we have $\varphi_{t}(x) \ne \varphi_{u}(x)$ for all distinct $t, u \in T$ and every $x \in W$. So $\varphi_{t} - \varphi_{u}$ is a continuous function on $W$ without zeros. As $W$ is connected, either $\varphi_{t} < \varphi_{u}$ on all of $W$ or $\varphi_{t} > \varphi_{u}$ on all of $W$. For $t, u \in T$ let $t < u$ if $\varphi_{t} < \varphi_{u}$ on $W$. This relation is irreflexive and transitive, and by the previous sentence every two distinct elements of $T$ are comparable. Thus it is a linear order on $T$. Let $x \in W$. Since $\Psi$ is a bijection onto $Z \cap (W \times \mathbb{B})$ with $\pi(\Psi(x, t)) = x$, the map $\Psi_{x} : T \to Z_{x}$ is a bijection. As $\Psi_{x}(t) = \varphi_{t}(x) < \varphi_{u}(x) = \Psi_{x}(u)$ whenever $t < u$, it is an order isomorphism.

(2) Let $(x_{0}, y_{0}) \in (W \times \mathbb{B}) \setminus Z$, and let $T^{-}$ and $T^{+}$ be the sets of $t \in T$ with $\varphi_{t}(x_{0}) < y_{0}$ and with $\varphi_{t}(x_{0}) > y_{0}$, respectively. Since $y_{0} \notin Z_{x_{0}}$, no $t \in T$ satisfies $\varphi_{t}(x_{0}) = y_{0}$. Thus the sets $T^{-}$ and $T^{+}$ partition $T$. By (1), every element of $T^{-}$ precedes every element of $T^{+}$. Since $Z_{x_{0}}$ is closed in $\mathbb{B}$ and $y_{0} \notin Z_{x_{0}}$, the set $Z_{x_{0}} \cap (-1, y_{0})$ is empty or has a largest element, and $Z_{x_{0}} \cap (y_{0}, 1)$ is empty or has a least element. As $\Psi_{x_{0}}$ is an order isomorphism, the set $T^{-}$ is empty or has a largest element $s$, and $T^{+}$ is empty or has a least element $v$. Set $\ell := \varphi_{s}$ if $T^{-} \ne \emptyset$ and $\ell := -1$ otherwise, and set $r := \varphi_{v}$ if $T^{+} \ne \emptyset$ and $r := 1$ otherwise. By (1), for every $x \in W$ the points of $Z_{x}$ are the values $\varphi_{t}(x)$ with $t \in T$. Since $\Psi_{x}$ is an order isomorphism, those with $t \in T^{-}$ are at most $\ell(x)$, and those with $t \in T^{+}$ are at least $r(x)$. Since $T$ is the union of $T^{-}$ and $T^{+}$, no point of $Z_{x}$ lies strictly between $\ell(x)$ and $r(x)$. Moreover $\ell < r$ on $W$, since every $\varphi_{t}$ takes values in $\mathbb{B}$ and $s < v$ if both exist. Hence $(\ell(x), r(x))$ is a gap of $Z_{x}$ for every $x \in W$. As $\ell$ and $r$ are continuous by (1), the set $\{(x, y) : x \in W, \ell(x) < y < r(x)\}$ is a complementary band of $Z$ over $W$. It contains $(x_{0}, y_{0})$, since $\ell(x_{0}) < y_{0} < r(x_{0})$. By Lemma~\ref{lem:4.4}, it is the connected component of $(W \times \mathbb{B}) \setminus Z$ containing $(x_{0}, y_{0})$.
\end{proof}

\begin{lemma}[{a criterion for lamination}]\label{lem:4.6} Let $W \subseteq \mathbb{B}^{m}$ be open and connected, and let $Z \subseteq \mathbb{B}^{m} \times \mathbb{B}$ be closed such that $Z_{x}$ is nowhere dense for every $x \in W$ and every connected component of $(W \times \mathbb{B}) \setminus Z$ is a complementary band of $Z$ over $W$. Then $Z$ is laminated over $W$.
\end{lemma}

\begin{figure}[htbp]\centering
\begin{tikzpicture}[x=1cm,y=1cm,line cap=round]
  \draw[gray!60] (0,0) rectangle (7,3.6);
  \node[anchor=north] at (3.5,-0.05) {\small $W$};
  \node[anchor=east] at (-0.05,1.8) {\small $\mathbb{B}$};
  \fill[gray!18] plot[domain=0:7,samples=60] (\x,{1.60+0.12*sin(\x*55)}) -- plot[domain=7:0,samples=60] (\x,{2.35+0.12*cos(\x*50)}) -- cycle;
  \draw[thick] plot[domain=0:7,samples=60] (\x,{1.60+0.12*sin(\x*55)});
  \draw[thick] plot[domain=0:7,samples=60] (\x,{2.35+0.12*cos(\x*50)});
  \node at (2.0,1.95) {\small $\mathbf{B}$};
  \fill[gray!18] plot[domain=0:7,samples=60] (\x,{0.62+0.08*sin(\x*70+20)}) -- plot[domain=7:0,samples=60] (\x,{0.84+0.07*sin(\x*70+20)}) -- cycle;
  \draw[thick] plot[domain=0:7,samples=60] (\x,{0.62+0.08*sin(\x*70+20)});
  \draw[thick] plot[domain=0:7,samples=60] (\x,{0.84+0.07*sin(\x*70+20)});
  \fill[gray!18] plot[domain=0:7,samples=60] (\x,{2.85+0.06*cos(\x*65)}) -- plot[domain=7:0,samples=60] (\x,{3.02+0.06*cos(\x*65)}) -- cycle;
  \draw[thick] plot[domain=0:7,samples=60] (\x,{2.85+0.06*cos(\x*65)});
  \draw[thick] plot[domain=0:7,samples=60] (\x,{3.02+0.06*cos(\x*65)});
  \foreach \c/\a/\p in {0.15/0.04/10, 0.30/0.05/40, 0.44/0.04/80, 1.02/0.05/30, 1.15/0.04/60, 1.28/0.04/90, 1.38/0.04/20, 2.57/0.04/15, 2.68/0.04/45, 3.20/0.05/70, 3.32/0.04/100, 3.44/0.04/35}
    \draw[thin] plot[domain=0:7,samples=60] (\x,{\c+\a*sin(\x*60+\p)});
  \draw[<->,>=stealth] (5.3,{1.60+0.12*sin(5.3*55)}) -- (5.3,{2.35+0.12*cos(5.3*50)}) node[midway,right] {\scriptsize $> d$};
  \draw[<->,>=stealth] (5.3,{0.62+0.08*sin(5.3*70+20)}) -- (5.3,{0.84+0.07*sin(5.3*70+20)}) node[midway,right] {\scriptsize $> e$};
  \node[anchor=west] at (7.15,0.3) {\small $Z$};
\end{tikzpicture}
\caption{A closed set $Z \subseteq W \times \mathbb{B}$ with nowhere dense fibers over a connected base $W$. For $d \in D$, the gaps of the fibers of width greater than $d$ form complementary bands $\mathbf{B}$ of $Z$ over $W$. For a smaller $e \in D$ more bands are counted. The bands for all elements of $D$, ordered from bottom to top, give the lamination of Theorem~4.7.}\label{fig-bands}
\end{figure}
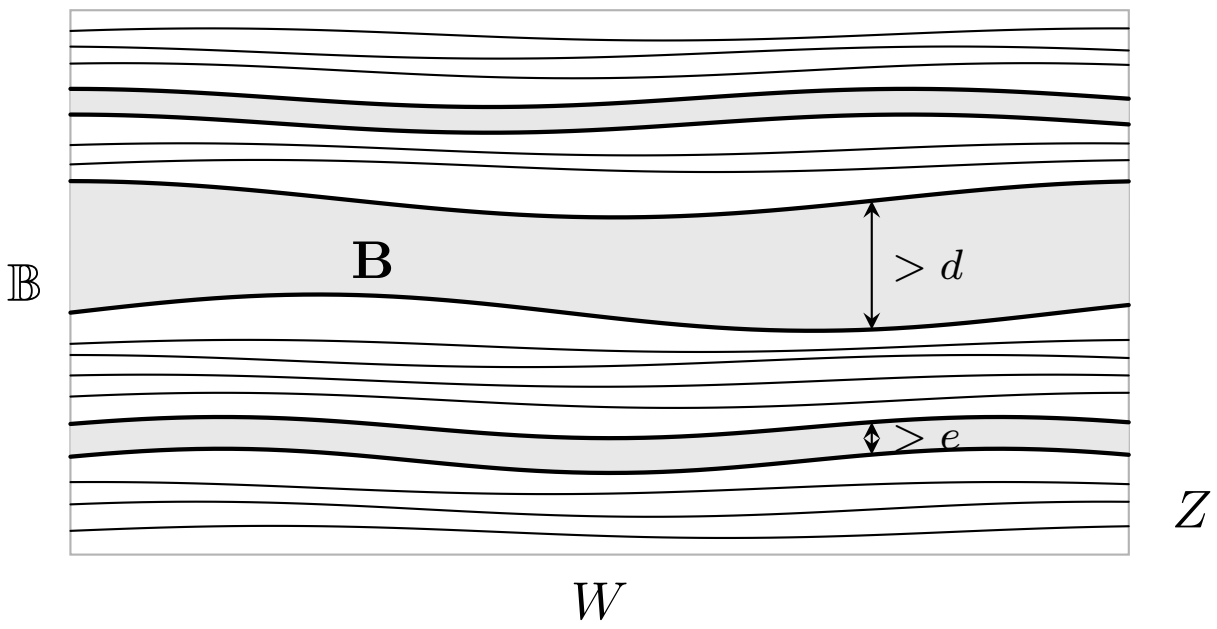

\begin{proof} Let $\mathcal{B}$ be the set of complementary bands of $Z$ over $W$. For $\mathbf{B} \in \mathcal{B}$ let $\ell_{\mathbf{B}} < r_{\mathbf{B}}$ be the continuous functions on $W$ such that $\mathbf{B} = \{(x, y) : x \in W, \ell_{\mathbf{B}}(x) < y < r_{\mathbf{B}}(x)\}$. By hypothesis and Lemma~\ref{lem:4.4}, the elements of $\mathcal{B}$ are exactly the connected components of $(W \times \mathbb{B}) \setminus Z$. Thus for every $x \in W$ each gap of $Z_{x}$ is the fiber $\mathbf{B}_{x}$ of exactly one $\mathbf{B} \in \mathcal{B}$. Figure \ref{fig-bands} illustrates this situation.

First, the relative position of two complementary bands does not depend on the base point. Let $\mathbf{B}, \mathbf{C} \in \mathcal{B}$ be distinct. The sets $\{x \in W : r_{\mathbf{B}}(x) \le \ell_{\mathbf{C}}(x)\}$ and $\{x \in W : r_{\mathbf{C}}(x) \le \ell_{\mathbf{B}}(x)\}$ are closed in $W$. They are disjoint, since $\mathbf{B}_{x}$ and $\mathbf{C}_{x}$ are nonempty, and they cover $W$, since $\mathbf{B}_{x}$ and $\mathbf{C}_{x}$ are disjoint intervals. As $W$ is connected, one of them is $W$. So either $r_{\mathbf{B}} \le \ell_{\mathbf{C}}$ on all of $W$ or $r_{\mathbf{C}} \le \ell_{\mathbf{B}}$ on all of $W$.

For $x \in W$ and $y \in Z_{x}$ let $\mathcal{B}(x, y) := \{\mathbf{B} \in \mathcal{B} : r_{\mathbf{B}}(x) \le y\}$ be the set of complementary bands lying below $y$ over $x$. With $\sup \emptyset := -1$ and $\inf \emptyset := 1$ we have
\[
y = \sup\{r_{\mathbf{B}}(x) : \mathbf{B} \in \mathcal{B}(x, y)\} = \inf\{\ell_{\mathbf{C}}(x) : \mathbf{C} \in \mathcal{B} \setminus \mathcal{B}(x, y)\}. \qquad (\ast)
\]
Indeed, let $s$ be the supremum. Then $s \le y$. Towards a contradiction, suppose that $s < y$. We claim that no gap of $Z_{x}$ intersects $(s, y)$. Such a gap does not contain $y$, so it lies below $y$, and the complementary band $\mathbf{B}$ with $\mathbf{B}_{x}$ equal to this gap belongs to $\mathcal{B}(x, y)$. Then $r_{\mathbf{B}}(x) \le s$, although the gap intersects $(s, y)$. This proves the claim. Thus $(s, y) \subseteq Z_{x}$, contradicting nowhere density. The infimum is treated in the same way.

Now let $x_{0} \in W$, and set $Z_{0} := Z_{x_{0}}$. For $x \in W$ and $t \in Z_{0}$ set
\[
\Psi_x(t) := \sup\{r_{\mathbf{B}}(x) : \mathbf{B} \in \mathcal{B}(x_0, t)\} \quad \text{and} \quad \Psi(x, t) := (x, \Psi_x(t)).
\]
Let $x \in W$ and $t \in Z_{0}$. We show that
\[
\Psi_x(t) = \inf\{\ell_{\mathbf{C}}(x) : \mathbf{C} \in \mathcal{B} \setminus \mathcal{B}(x_0, t)\}, \qquad (\ast\ast)
\]
and that $\Psi_{x}(t) \in Z_{x}$ and $\mathcal{B}(x, \Psi_{x}(t)) = \mathcal{B}(x_{0}, t)$. If $\mathbf{B} \in \mathcal{B}(x_{0}, t)$ and $\mathbf{C} \in \mathcal{B} \setminus \mathcal{B}(x_{0}, t)$, then $r_{\mathbf{B}}(x_{0}) \le t \le \ell_{\mathbf{C}}(x_{0})$, since $t$ lies in no gap of $Z_{0}$. By the first step, $r_{\mathbf{B}} \le \ell_{\mathbf{C}}$ on all of $W$. Since $Z_{0}$ is nowhere dense, there are gaps of $Z_{0}$ below and above $t$, so $\mathcal{B}(x_{0}, t)$ and $\mathcal{B} \setminus \mathcal{B}(x_{0}, t)$ are nonempty. Let $a := \Psi_{x}(t)$, and let $b$ be the infimum of $\ell_{\mathbf{C}}(x)$ over $\mathbf{C} \in \mathcal{B} \setminus \mathcal{B}(x_{0}, t)$. Then $-1 < a \le b < 1$. Every gap of $Z_{x}$ is $\mathbf{B}_{x}$ for some $\mathbf{B} \in \mathcal{B}$, and it lies below a if $\mathbf{B} \in \mathcal{B}(x_{0}, t)$ and above $b$ otherwise. If $a < b$, then $(a, b) \subseteq Z_{x}$, contradicting nowhere density. Hence $a = b$. This is ($\ast\ast$). Moreover, the value $\Psi_{x}(t)$ lies in $\mathbb{B}$ and in no gap of $Z_{x}$, so $\Psi_{x}(t) \in Z_{x}$. Since $r_{\mathbf{B}}(x) \le$ a for every $\mathbf{B} \in \mathcal{B}(x_{0}, t)$ and $\ell_{\mathbf{C}}(x) \ge b =$ a for every $\mathbf{C} \in \mathcal{B} \setminus \mathcal{B}(x_{0}, t)$, we also have $\mathcal{B}(x, \Psi_{x}(t)) = \mathcal{B}(x_{0}, t)$.

Exchanging the roles of $x_{0}$ and $x$, for $y \in Z_{x}$ we set
\[
\Phi_x(y) := \sup\{r_{\mathbf{B}}(x_0) : \mathbf{B} \in \mathcal{B}(x, y)\}.
\]
This defines a map $\Phi_{x} : Z_{x} \to Z_{0}$ with $\mathcal{B}(x_{0}, \Phi_{x}(y)) = \mathcal{B}(x, y)$, and the analogue of ($\ast\ast$) holds for it. By ($\ast$), we have $\Phi_{x}(\Psi_{x}(t)) = t$ and $\Psi_{x}(\Phi_{x}(y)) = y$ for all $t \in Z_{0}$ and $y \in Z_{x}$. Since $\mathcal{B}(x_{0}, t)$ increases with $t$, the bijection $\Psi_{x} : Z_{0} \to Z_{x}$ is an order isomorphism. Thus $\Psi$ is a bijection from $W \times Z_{0}$ onto $Z \cap (W \times \mathbb{B})$ over $W$, and $\Psi^{-1}(x, y) = (x, \Phi_{x}(y))$.

\emph{Continuity of $\Psi$.} Since $\Psi(x, t) = (x, \Psi_{x}(t))$, it suffices to show that the function $(x, t) \mapsto \Psi_{x}(t)$ on $W \times Z_{0}$ is both lower semicontinuous and upper semicontinuous.

\emph{Lower semicontinuity.} Let $\mathbf{B} \in \mathcal{B}$. For $t \in Z_{0}$ we have $\mathbf{B} \in \mathcal{B}(x_{0}, t)$ if and only if $t > \ell_{\mathbf{B}}(x_{0})$, since $Z_{0}$ has no points in $\mathbf{B}_{x_{0}}$. Let $f_{\mathbf{B}} : W \times Z_{0} \to \mathbb{R}$ be given by
\[
f_{\mathbf{B}}(x, t) := \begin{cases} r_{\mathbf{B}}(x) & \text{if } t > \ell_{\mathbf{B}}(x_0), \\ -1 & \text{otherwise.} \end{cases}
\]
The points $(x, t)$ with $t > \ell_{\mathbf{B}}(x_{0})$ form an open subset of $W \times Z_{0}$, and $r_{\mathbf{B}}$ is continuous with values greater than $-1$. Hence the function $f_{\mathbf{B}}$ is lower semicontinuous. By the definition of $\Psi$, the function $(x, t) \mapsto \Psi_{x}(t)$ is the supremum of the functions $f_{\mathbf{B}}$ over $\mathbf{B} \in \mathcal{B}$. So it is lower semicontinuous, as a supremum of lower semicontinuous functions.

\emph{Upper semicontinuity.} Let $\mathbf{C} \in \mathcal{B}$. For $t \in Z_{0}$ we have $\mathbf{C} \notin \mathcal{B}(x_{0}, t)$ if and only if $t < r_{\mathbf{C}}(x_{0})$. Let $g_{\mathbf{C}} : W \times Z_{0} \to \mathbb{R}$ be given by
\[
g_{\mathbf{C}}(x, t) := \begin{cases} \ell_{\mathbf{C}}(x) & \text{if } t < r_{\mathbf{C}}(x_0), \\ 1 & \text{otherwise.} \end{cases}
\]
As before, the function $g_{\mathbf{C}}$ is upper semicontinuous. By ($\ast\ast$), the function $(x, t) \mapsto \Psi_{x}(t)$ is the infimum of the functions $g_{\mathbf{C}}$ over $\mathbf{C} \in \mathcal{B}$. Hence it is upper semicontinuous, as an infimum of upper semicontinuous functions.

\emph{Continuity of $\Psi^{-1}$.} Recall that $\Psi^{-1}(x, y) = (x, \Phi_{x}(y))$. For $(x, y) \in Z \cap (W \times \mathbb{B})$ and $\mathbf{B}, \mathbf{C} \in \mathcal{B}$ we have $\mathbf{B} \in \mathcal{B}(x, y)$ if and only if $y > \ell_{\mathbf{B}}(x)$, and $\mathbf{C} \notin \mathcal{B}(x, y)$ if and only if $y < r_{\mathbf{C}}(x)$. Since $\ell_{\mathbf{B}}$ and $r_{\mathbf{C}}$ are continuous, both conditions define relatively open subsets of $Z \cap (W \times \mathbb{B})$. The two arguments above, with the constants $r_{\mathbf{B}}(x_{0})$ and $\ell_{\mathbf{C}}(x_{0})$ in place of the functions $r_{\mathbf{B}}$ and $\ell_{\mathbf{C}}$, therefore show that the function $(x, y) \mapsto \Phi_{x}(y)$ on $Z \cap (W \times \mathbb{B})$ is lower and upper semicontinuous. Thus $\Psi^{-1}$ is continuous.

Finally, the set $Z_{0}$ is closed and nowhere dense in $\mathbb{B}$, hence zero-dimensional and locally compact. So $\Psi$ is a lamination of $Z$ over $W$.
\end{proof}

\begin{theorem}[{lamination}]\label{thm:4.7} Let $Z \subseteq \mathbb{B}^{m} \times \mathbb{B}$ be closed and definable with empty interior, and let $V := \mathbb{B}^{m} \setminus E_{\mathrm{lam}}(Z)$. Then:

\begin{enumerate}
\item The connected components of $(V \times \mathbb{B}) \setminus Z$ are exactly the complementary bands of $Z$ over $V$.
\item The set $Z$ is laminated over $V$.
\end{enumerate}
\end{theorem}

\begin{proof} By Lemma~\ref{lem:3.6}(3), the set $E_{\mathrm{lam}}(Z)$ is closed, so $V$ is open. The set $(V \times \mathbb{B}) \setminus Z$ is the disjoint union of the sets $(W \times \mathbb{B}) \setminus Z$ with $W$ a connected component of $V$, each of which is open in $(V \times \mathbb{B}) \setminus Z$. Hence its connected components are those of the sets $(W \times \mathbb{B}) \setminus Z$. By Definitions~\ref{def:4.1} and \ref{def:4.3}, it therefore suffices to show (1) and (2) with $V$ replaced by a connected component $W$ of $V$.

Let $W$ be such a connected component. By Lemma~\ref{lem:3.6}(3), for every $d \in D$ the number $n_{d}(x)$ does not depend on $x \in W$, and we denote it by $N_{d}$. For $d \in D$ and $i \in \{1, \dots, N_{d}\}$ let $\mathbf{B}_{i}^{d}$ be the set of points $(x, y)$ with $x \in W$ such that $y$ lies in the $i$-th gap of $Z_{x}$, counted from below, among the gaps of width greater than $d$.

(1) We first show that every set $\mathbf{B}_{i}^{d}$ is a complementary band of $Z$ over $W$. Let $d \in D$, set $n := N_{d}$, and let $a \in W$. Let $g_{1}, \dots, g_{n}$ be the gaps of $Z_{a}$ of width greater than $d$, with $g_{1} < \cdots < g_{n}$, and for every $i \in \{1, \dots, n\}$ let $y_{i} \in g_{i}$. Let $V_{a} \subseteq W$ be a neighborhood of a as in Lemma~\ref{lem:3.5}(2). The endpoints of the gaps $g_{Z}(b, y_{1}), \dots, g_{Z}(b, y_{n})$ depend continuously on $b \in V_{a}$, and for $b =$ a these gaps are $g_{1}, \dots, g_{n}$, whose widths exceed $d$. Shrinking $V_{a}$, we may therefore assume that for every $b \in V_{a}$ each of them has width greater than $d$. For every $b \in V_{a}$ these are then $n$ distinct gaps of $Z_{b}$ of width greater than $d$, in this order. Since $Z_{b}$ has exactly $n$ such gaps, these are all of them, and $(\mathbf{B}_{i}^{d})_{b} = g_{Z}(b, y_{i})$. So for every $i \in \{1, \dots, n\}$ the endpoints of $(\mathbf{B}_{i}^{d})_{b}$ depend continuously on $b \in V_{a}$. Since $a \in W$ was arbitrary, they depend continuously on $b \in W$, and $\mathbf{B}_{i}^{d}$ is a complementary band of $Z$ over $W$.

Now let $(x, y) \in (W \times \mathbb{B}) \setminus Z$. The gap of $Z_{x}$ containing $y$ has positive width. Since $D$ accumulates at 0, this width is greater than $d$ for some $d \in D$. Then $(x, y)$ lies in $\mathbf{B}_{i}^{d}$ for some $i \in \{1, \dots, N_{d}\}$. By Lemma~\ref{lem:4.4}, this complementary band is the connected component of $(W \times \mathbb{B}) \setminus Z$ containing $(x, y)$. Hence every connected component of $(W \times \mathbb{B}) \setminus Z$ is a complementary band of $Z$ over $W$. Conversely, every complementary band of $Z$ over $W$ is a connected component of $(W \times \mathbb{B}) \setminus Z$, again by Lemma~\ref{lem:4.4}.

(2) By Definition~\ref{def:3.4}, the set $V$ is contained in the good base $O_{Z}$ of $Z$. For $x \in O_{Z}$ the closed set $Z_{x}$ has empty interior, again by Definition~\ref{def:3.4}, and hence is nowhere dense. By (1), every connected component of $(W \times \mathbb{B}) \setminus Z$ is a complementary band of $Z$ over $W$. So $Z$ is laminated over $W$ by Lemma~\ref{lem:4.6}.
\end{proof}

\emph{Running example.} Recall the set $Z = \{(x, y) \in \mathbb{B}^{2} : y - x/2 \in \mathcal{C}\}$ from the introduction, where $\mathcal{C} \subseteq [-1/2, 1/2]$ is a Cantor set with $\pm1/2 \in \mathcal{C}$. Let $W$ be a connected component of $\mathbb{B} \setminus E_{\mathrm{lam}}(Z)$, an open interval. For $d \in D$ and $x \in W$ the gaps of $Z_{x}$ of width greater than $d$ are the translates of the inner gaps of $\mathcal{C}$ of width greater than $d$, together with those outer gaps of $Z_{x}$ whose width is greater than $d$. Which gaps these are does not change on $W$, since an outer gap has width exactly $d$ only over points of $E_{\mathrm{lam}}(Z)$. The complementary bands of $Z$ over $W$ are the sets $\{(x, y) \in W \times \mathbb{B} : x/2 + \ell < y < x/2 + r\}$ for the inner gaps $(\ell, r)$ of $\mathcal{C}$, together with the two sets $\{(x, y) \in W \times \mathbb{B} : y < x/2 - 1/2\}$ and $\{(x, y) \in W \times \mathbb{B} : y > x/2 + 1/2\}$. For $x_{0} \in W$, the map $\Psi(x, t) := (x, t + (x - x_{0})/2)$ on $W \times Z_{x_{0}}$ is a lamination of $Z$ over $W$. Its leaves are the segments of the lines $y = x/2 + c$ with $c \in \mathcal{C}$, over $W$. In fact $Z$ is laminated over all of $\mathbb{B}$ by the same formula. The points of $E_{\mathrm{lam}}(Z)$ are artifacts of the method. Over them the number $n_{d}(x)$ changes for some $d \in D$, although nothing happens to $Z$.

\begin{figure}[htbp]\centering
\begin{tikzpicture}[x=1cm,y=1cm,line cap=round]
  \def\cantorints{-0.5/-0.4630, -0.4259/-0.3889, -0.2778/-0.2407, -0.2037/-0.1667, 0.1667/0.2037, 0.2407/0.2778, 0.3889/0.4259, 0.4630/0.5}
  \begin{scope}[shift={(0,0)}]
    \fill[gray!12] (0,0) rectangle (5,5);
    \foreach \a/\b in \cantorints {
      \fill[gray!60] (2.5,2.5) -- (5,{2.5*(\a+1)}) -- (5,{2.5*(\b+1)}) -- cycle;
      \fill[gray!60] (2.5,2.5) -- (0,{2.5*(-\a+1)}) -- (0,{2.5*(-\b+1)}) -- cycle;
    }
    \draw[gray!60] (0,0) rectangle (5,5);
    \fill (2.5,2.5) circle (1.6pt);
    \draw[->,>=stealth] (2.5,1.25) -- (2.5,2.38);
    \node[anchor=north,inner sep=1pt] at (2.5,1.22) {\scriptsize pinch point};
    \node[anchor=east] at (-0.05,2.5) {\small $y$};
    \node[anchor=south] at (2.5,5.05) {\small $Y = \{\,(x, xs) : s \in \mathcal{C}\,\}$};
    \foreach \X in {1.375, 2.125, 2.875, 3.625}
      \draw[dashed] (\X,-2.55) -- (\X,5);
  \end{scope}
  \begin{scope}[shift={(0,-2.55)}]
    \draw[->,>=stealth] (0,0) -- (5.3,0) node[right] {\small $x$};
    \draw[->,>=stealth] (0,0) -- (0,2.05);
    \node[anchor=south] at (0,2.07) {\small $n_d(x)$};
    \foreach \v/\h in {2/0.7, 3/1.05, 5/1.75} {
      \draw (0,\h) -- (-0.08,\h) node[left] {\scriptsize $\v$};
      \draw[gray!40,densely dotted] (0,\h) -- (5,\h);
    }
    \draw[very thick] (0,1.75) -- (1.375,1.75);
    \draw[very thick] (1.375,1.05) -- (2.125,1.05);
    \draw[very thick] (2.125,0.7) -- (2.875,0.7);
    \draw[very thick] (2.875,1.05) -- (3.625,1.05);
    \draw[very thick] (3.625,1.75) -- (5,1.75);
    \foreach \X/\lo/\hi in {1.375/1.05/1.75, 2.125/0.7/1.05, 2.875/0.7/1.05, 3.625/1.05/1.75} {
      \fill (\X,\lo) circle (1.6pt);
      \draw[fill=white] (\X,\hi) circle (1.6pt);
    }
    \node[anchor=north] at (0,-0.05) {\scriptsize $-1$};
    \node[anchor=north] at (2.5,-0.05) {\scriptsize $0$};
    \node[anchor=north] at (5,-0.05) {\scriptsize $1$};
  \end{scope}
  \begin{scope}[shift={(0,-3.45)}]
    \draw (0,0) -- (5,0);
    \node[anchor=east] at (-0.1,0) {\small $\bigcup_{e} J_e$};
    \foreach \e in {0.05, 0.025, 0.0125, 0.00625, 0.003125, 0.0015625} {
      \foreach \m in {3, 9, 27} {
        \pgfmathsetmacro{\p}{\m*\e}
        \pgfmathparse{\p < 1 ? 1 : 0}
        \ifnum\pgfmathresult=1
          \draw ({2.5*(1+\p)},-0.12) -- ({2.5*(1+\p)},0.12);
          \draw ({2.5*(1-\p)},-0.12) -- ({2.5*(1-\p)},0.12);
        \fi
      }
    }
    \fill (2.5,0) circle (1.6pt);
    \node[anchor=north] at (2.5,-0.15) {\scriptsize $0 \in E_{\mathrm{lam}}(Y)$};
  \end{scope}
\end{tikzpicture}
\caption{The second example of Section~4.1: the set $Y$ with its pinch point, the number $n_d(x)$ for one $d \in D$, and the points of the sets $J_e$ with $e \in D$, which accumulate at $0$.}\label{fig-pinch}
\end{figure}
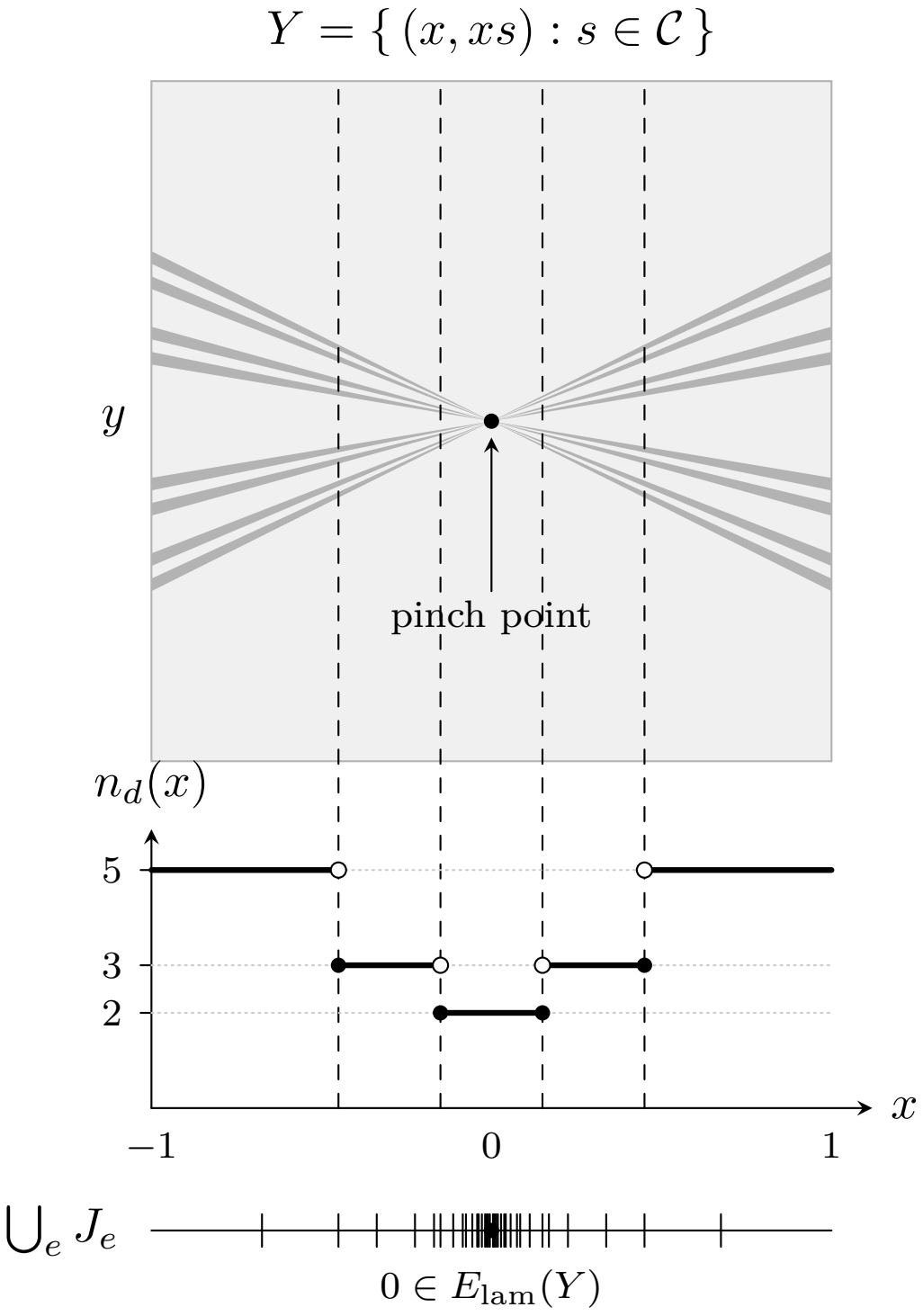

\emph{A second example.} In the running example the leaves are parallel, and the points of $E_{\mathrm{lam}}(Z)$ are artifacts. Consider the set
\[
Y := \{(x, xs) : x \in \mathbb{B},\ s \in \mathcal{C}\} \subseteq \mathbb{B}^2,
\]
the union of the segments of the lines $y =$ sx with $s \in \mathcal{C}$ through the origin. In $Y$ the leaves come together at a pinch point. The set $Y$ is closed and definable with empty interior, its fiber map is lower semicontinuous everywhere, and its fibers are the sets $Y_{x} = x\mathcal{C}$. For $x \ne 0$ the gaps of $Y_{x}$ are the images of the inner gaps $(\ell, r)$ of $\mathcal{C}$ under multiplication by $x$, of width $|x|(r - \ell)$, and the two outer gaps $(-1, -|x|/2)$ and $(|x|/2, 1)$, of width $1 - |x|/2$. The fiber of $Y$ over 0 is \{0\}. The number $n_{d}(x)$ jumps exactly where an inner gap of $Y_{x}$ has width exactly $d$, that is, at the points $\pm d/(r - \ell)$ for the inner gaps $(\ell, r)$ of $\mathcal{C}$ with $r - \ell > d$, and where an outer gap has width exactly $d$, that is, at the points $\pm2(1 - d)$ if $1/2 < d < 1$. Thus $J_{d}$ is finite. For every inner gap $(\ell, r)$ of $\mathcal{C}$, the points $\pm d/(r - \ell)$ with $d \in D$ and $d < r - \ell$ lie in $\bigcup_{e\in D} J_{e}$. They converge to 0 as $d \to 0$. Hence the closed nowhere dense set $E_{\mathrm{lam}}(Y)$ contains 0. Every connected component $W$ of $\mathbb{B} \setminus E_{\mathrm{lam}}(Y)$ lies in $(-1, 0)$ or in $(0, 1)$. For $x_{0} \in W$, the map $\Psi(x, t) := (x, xt/x_{0})$ on $W \times Y_{x_{0}}$ is a lamination of $Y$ over $W$. The leaves are the segments of the lines $y =$ sx with $s \in \mathcal{C}$, over $W$. Unlike the other points of $E_{\mathrm{lam}}(Y)$, the point 0 cannot be avoided. Indeed, the set $Y$ is laminated over $(-1, 0)$ and over $(0, 1)$ by the same formula. It is laminated over no interval containing 0, since the fiber over 0 is a single point while all other fibers are uncountable. As $x$ decreases to 0, the widths of the inner gaps of $Y_{x}$ drop to $d$ one after the other, at the points $d/(r - \ell)$. This is the hole closing up at the pinch point. Figure \ref{fig-pinch} shows $Y$, the number $n_{d}(x)$ and the sets $J_{e}$.

\subsection{Fiber products}\label{sec:4.2} 
This subsection describes how a closed set $\Gamma \subseteq \mathbb{B}^{m} \times \mathbb{B}$ laminated over an open set $U \subseteq \mathbb{B}^{m}$ combines with other sets over $U$ by fiber products, both with a connected set (Lemma~\ref{lem:4.10}) and with a laminated set $K$ (Lemma~\ref{lem:4.11}). These are the steps from which the cylindrical grid decompositions of Section~\ref{sec:6} are built.

Until now the base of a set $X \subseteq \mathbb{B}^{m} \times \mathbb{B}^{j}$ has always been $\mathbb{B}^{m}$, the space of the first $m$ coordinates. From here on the base may change, and it is determined by the set over which we laminate. For $u \in \{0,1\}^{n}$ let $\mathbb{B}^{u}$ be the coordinate subspace of $\mathbb{B}^{n}$ of the coordinates $j$ with $u_{j} = 1$, so that $\pi_{u}$ maps $\mathbb{B}^{n}$ onto $\mathbb{B}^{u}$. For $X \subseteq \mathbb{B}^{n}$ and $x \in \mathbb{B}^{u}$, the fiber $X_{x}$ is the set of points of $X$ that $\pi_{u}$ maps to $x$, regarded as a subset of the remaining coordinates. If $U \subseteq \mathbb{B}^{u}$, then laminations of $X$ over $U$, their leaves, sublaminations and complementary bands are taken with respect to $\pi_{u}$. In particular, for $X \subseteq \mathbb{B}^{m} \times \mathbb{B}^{j}$ and $U \subseteq \mathbb{B}^{m}$ the set
\[
X \times \mathbb{B} = \{(x, y, z) : (x, y) \in X,\ z \in \mathbb{B}\}
\]
is regarded over $U \times \mathbb{B}$ with respect to the projection $(x, y, z) \mapsto (x, z)$, the new coordinate $z$ being adjoined to the base. Its fiber over $(x, z)$ is $X_{x}$. Permutations of coordinates preserve $D_{\Sigma}$ sets by Fact~\ref{fact:2.2}(1), and hence Boolean combinations of them. Since the proofs of Sections~\ref{sec:3}--\ref{sec:5} use only the product structure of base and fiber, not the order of the coordinates, their results hold over every coordinate subspace $\mathbb{B}^{u}$ as base.

\begin{definition}[{fiber products}]\label{def:4.8} For $X_{1} \subseteq \mathbb{B}^{m} \times \mathbb{B}^{j1}$ and $X_{2} \subseteq \mathbb{B}^{m} \times \mathbb{B}^{j2}$ the \emph{fiber product} of $X_{1}$ and $X_{2}$ over $\mathbb{B}^{m}$ is
\[
X_1 \diamond X_2 := \{(x, y_1, y_2) : (x, y_1) \in X_1,\ (x, y_2) \in X_2\} \subseteq \mathbb{B}^m \times \mathbb{B}^{j_1 + j_2}.
\]
\end{definition}

Let $W \subseteq \mathbb{B}^{m}$ be open and connected, and let $\Psi_{1} : W \times T_{1} \to X_{1} \cap (W \times \mathbb{B}^{j_{1}})$ and $\Psi_{2} : W \times T_{2} \to X_{2} \cap (W \times \mathbb{B}^{j_{2}})$ be laminations. We write $\Psi_{1} \diamond \Psi_{2}$ for the map
\[
\begin{aligned}
\Psi_1 \diamond \Psi_2 : W \times (T_1 \times T_2) &\to (X_1 \diamond X_2) \cap (W \times \mathbb{B}^{j_1 + j_2}), \\
(x, (t_1, t_2)) &\mapsto \bigl(x,\ (\Psi_1)_x(t_1),\ (\Psi_2)_x(t_2)\bigr).
\end{aligned}
\]
The notation $\diamond$ is that of \cite{FM01}. The base $\mathbb{B}^{m}$ will always be clear from the context.

\begin{lemma}[{fiber products of laminated sets}]\label{lem:4.9} Let $U_{1}, U_{2} \subseteq \mathbb{B}^{m}$ be open, let $X_{1} \subseteq \mathbb{B}^{m} \times \mathbb{B}^{j1}$ be closed and laminated over $U_{1}$, and let $X_{2} \subseteq \mathbb{B}^{m} \times \mathbb{B}^{j2}$ be closed and laminated over $U_{2}$. Then:

\begin{enumerate}
\item The set $X_{1} \diamond X_{2}$ is laminated over $U_{1} \cap U_{2}$.
\item The set $X_{1} \times \mathbb{B}$ is laminated over $U_{1} \times \mathbb{B}$.
\end{enumerate}
\end{lemma}

\begin{proof} (1) The set $X_{1} \diamond X_{2}$ is closed, since $X_{1}$ and $X_{2}$ are. Let $W$ be a connected component of $U_{1} \cap U_{2}$. By Lemma~\ref{lem:4.2}(2), the sets $X_{1}$ and $X_{2}$ are laminated over $W$. Let $\Psi_{1} : W \times T_{1} \to X_{1} \cap (W \times \mathbb{B}^{j_{1}})$ and $\Psi_{2} : W \times T_{2} \to X_{2} \cap (W \times \mathbb{B}^{j_{2}})$ be laminations of $X_{1}$ and $X_{2}$ over $W$. For every $x \in W$ the maps $(\Psi_{1})_{x}$ and $(\Psi_{2})_{x}$ are bijections onto $(X_{1})_{x}$ and $(X_{2})_{x}$. Hence $\Psi_{1} \diamond \Psi_{2}$ is a bijection over $W$ onto $(X_{1} \diamond X_{2}) \cap (W \times \mathbb{B}^{j_{1}+j_{2}})$. It is continuous, since $\Psi_{1}$ and $\Psi_{2}$ are, and it has the continuous inverse
\[
(x, y_1, y_2) \mapsto \bigl(x,\ (\mathrm{pr}_{T_1} \Psi_1^{-1}(x, y_1),\ \mathrm{pr}_{T_2} \Psi_2^{-1}(x, y_2))\bigr).
\]
The transversal $T_{1} \times T_{2}$ is again a zero-dimensional Hausdorff space. So $\Psi_{1} \diamond \Psi_{2}$ is a lamination of $X_{1} \diamond X_{2}$ over $W$.

(2) The set $X_{1} \times \mathbb{B}$ is closed. The connected components of $U_{1} \times \mathbb{B}$ are the sets $W \times \mathbb{B}$ with $W$ a connected component of $U_{1}$. Let $W$ be such a connected component, let $\Psi : W \times T \to X_{1} \cap (W \times \mathbb{B}^{j_{1}})$ be a lamination of $X_{1}$ over $W$, and let $\Phi$ be the map
\[
\begin{aligned}
\Phi : (W \times \mathbb{B}) \times T &\to (X_1 \times \mathbb{B}) \cap (W \times \mathbb{B}^{j_1} \times \mathbb{B}), \\
((x, z), t) &\mapsto (x, \Psi_x(t), z).
\end{aligned}
\]
Since $\Psi$ is a homeomorphism, so is $\Phi$. It commutes with the projections $(x, y, z) \mapsto (x, z)$ and $((x, z), t) \mapsto (x, z)$ to $W \times \mathbb{B}$. Thus $\Phi$ is a lamination of $X_{1} \times \mathbb{B}$ over $W \times \mathbb{B}$.
\end{proof}

\begin{lemma}[{fiber product with a connected set}]\label{lem:4.10} Let $W \subseteq \mathbb{B}^{m}$ be open and connected, let $\Gamma \subseteq \mathbb{B}^{m} \times \mathbb{B}$ be closed, let $\Phi : W \times T \to \Gamma \cap (W \times \mathbb{B})$ be a lamination of $\Gamma$ over $W$, let $Y \subseteq W \times \mathbb{B}^{j}$ be connected, and let $\Psi$ be the map
\[
\begin{aligned}
\Psi : Y \times T &\to Y \diamond \Gamma, \\
((x, y), u) &\mapsto (x, y, \Phi_x(u)).
\end{aligned}
\]
Then:

\begin{enumerate}
\item The map $\Psi$ is a lamination of $Y \diamond \Gamma$ over $Y$. Its leaves are the sets $Y \diamond L$ with $L$ a leaf of $\Gamma$ over $W$.
\item The set $Y \diamond \Gamma$ is closed and nowhere dense in $Y \times \mathbb{B}$.
\item The connected components of $(Y \times \mathbb{B}) \setminus (Y \diamond \Gamma)$ are the sets $Y \diamond V$ with $V$ a complementary band of $\Gamma$ over $W$.
\end{enumerate}
\end{lemma}

\begin{proof} (1) Since $\Phi_{x} : T \to \Gamma_{x}$ is a bijection for every $x \in W$, the map $\Psi$ is a bijection over $Y$. It is continuous, since $\Phi$ is, and it has the continuous inverse
\[
(x, y, z) \mapsto \bigl((x, y),\ \mathrm{pr}_T \Phi^{-1}(x, z)\bigr).
\]
Hence $\Psi$ is a lamination of $Y \diamond \Gamma$ over $Y$. It maps $Y \times \{u\}$ onto $Y \diamond \Phi(W \times \{u\})$.

(2) The set $Y \diamond \Gamma$ is the preimage of $\Gamma$ under the continuous map $(x, y, z) \mapsto (x, z)$, hence closed in $Y \times \mathbb{B}$. Its fiber over $(x, y) \in Y$ is $\Gamma_{x}$, which is homeomorphic to $T$ via $\Phi_{x}$ and therefore contains no open interval. Let $O \subseteq Y \times \mathbb{B}$ be nonempty and open. Then $O$ contains a set $\{(x, y)\} \times J$ with $(x, y) \in Y$ and $J$ an open interval. Since $\Gamma_{x}$ contains no open interval, the set $\{(x, y)\} \times J$ is not contained in $Y \diamond \Gamma$, and hence neither is $O$. Thus $Y \diamond \Gamma$ has empty interior. Being closed, it is nowhere dense in $Y \times \mathbb{B}$.

(3) By Lemma~\ref{lem:4.5}(2) the connected components of $(W \times \mathbb{B}) \setminus \Gamma$ are the complementary bands of $\Gamma$ over $W$. Let $V$ be one of them, and let $\ell < r$ be the functions on $W$ such that
\[
V = \{(x, z) : x \in W,\ \ell(x) < z < r(x)\}.
\]
Then
\[
Y \diamond V = \{(x, y, z) : (x, y) \in Y,\ \ell(x) < z < r(x)\}
\]
is open in $Y \times \mathbb{B}$. It is connected, since $(x, y, t) \mapsto (x, y, (1 - t)\ell(x) + t r(x))$ is a homeomorphism from $Y \times (0, 1)$ onto $Y \diamond V$, and $Y \times (0, 1)$ is connected. These sets are pairwise disjoint and their union is $(Y \times \mathbb{B}) \setminus (Y \diamond \Gamma)$. Thus they are its connected components.
\end{proof}

\begin{lemma}[{the fiber products $K \diamond \Gamma$ and $K \times \mathbb{B}$}]\label{lem:4.11} Let $U \subseteq \mathbb{B}^{m}$ be open, let $K \subseteq \mathbb{B}^{m} \times \mathbb{B}^{j}$ and $\Gamma \subseteq \mathbb{B}^{m} \times \mathbb{B}$ be closed and laminated over $U$, and let $W$ be a connected component of $U$. Then:

\begin{enumerate}
\item The set $K \diamond \Gamma$ is laminated over $U$. Its leaves over $W$ are the sets $C \diamond L$ with $C$ a leaf of $K$ over $W$ and $L$ a leaf of $\Gamma$ over $W$.
\item The set $K \times \mathbb{B}$ is laminated over $(U \times \mathbb{B}) \setminus \Gamma$. Its leaves over a complementary band $V$ of $\Gamma$ over $W$ are the sets $C \diamond V$ with $C$ a leaf of $K$ over $W$.
\end{enumerate}
\end{lemma}

\begin{proof} Let $\Psi : W \times T \to K \cap (W \times \mathbb{B}^{j})$ and $\Phi : W \times S \to \Gamma \cap (W \times \mathbb{B})$ be laminations of $K$ and $\Gamma$ over $W$.

(1) By Lemma~\ref{lem:4.9}(1) with $U_{1} = U_{2} = U$, the set $K \diamond \Gamma$ is laminated over $U$, and over $W$ it has the lamination $\Psi \diamond \Phi$. Its leaves are the sets $\{(x, \Psi_{x}(t), \Phi_{x}(u)) : x \in W\}$ with $t \in T$ and $u \in S$, that is, the sets $C \diamond L$ with $C = \Psi(W \times \{t\})$ and $L = \Phi(W \times \{u\})$.

(2) By Lemma~\ref{lem:4.9}(2), the set $K \times \mathbb{B}$ is laminated over $U \times \mathbb{B}$, and hence over its open subset $(U \times \mathbb{B}) \setminus \Gamma$ by Lemma~\ref{lem:4.2}(2). By Lemmas~\ref{lem:4.4} and \ref{lem:4.5}(2), the connected components of $(W \times \mathbb{B}) \setminus \Gamma$ are the complementary bands of $\Gamma$ over $W$. Let $V$ be one of them. As in the proof of Lemma~\ref{lem:4.9}(2), the map $((x, z), t) \mapsto (x, \Psi_{x}(t), z)$ on $V \times T$ is a lamination of $K \times \mathbb{B}$ over $V$. Its leaves are the sets $\{(x, \Psi_{x}(t), z) : (x, z) \in V\}$ with $t \in T$, that is, the sets $C \diamond V$ with $C = \Psi(W \times \{t\})$.
\end{proof}

\begin{figure}[htbp]\centering
\begin{tikzpicture}[x={(2.2cm,0cm)}, y={(1.15cm,1.3cm)}, z={(0cm,2.1cm)}, line cap=round, line join=round]
  \def\cantorpts{-0.5000, -0.4753, -0.4259, -0.4012, -0.2778, -0.2531, -0.2037, -0.1790, 0.1667, 0.1914, 0.2407, 0.2654, 0.3889, 0.4136, 0.4630, 0.4877}
  \def\cantorptsfloor{-0.5000, -0.4259, -0.2778, -0.2037, 0.1667, 0.2407, 0.3889, 0.4630}
  \def\t{0.1667}
  \fill[gray!8] (-1,1,-1) -- (1,1,-1) -- (1,1,1) -- (-1,1,1) -- cycle;
  \foreach \u in \cantorpts {
    \draw[black!65, line width=0.35pt] (-1,1,\u) -- (1,1,\u);
  }
  \fill[gray!8] (-1,-1,-1) -- (1,-1,-1) -- (1,1,-1) -- (-1,1,-1) -- cycle;
  \foreach \c in \cantorptsfloor {
    \draw[black!65, line width=0.5pt] (-1,{-0.5+\c},-1) -- (1,{0.5+\c},-1);
  }
  \draw[gray!60] (-1,1,-1) -- (1,1,-1) -- (1,1,1) -- (-1,1,1) -- cycle;
  \draw[gray!60] (-1,-1,-1) -- (-1,1,-1);
  \draw[gray!60] (1,-1,-1) -- (1,1,-1);
  \draw[gray!60] (-1,-1,-1) -- (1,-1,-1);
  \fill[blue!15, fill opacity=0.75] (-1,{-0.5+\t},-1) -- (1,{0.5+\t},-1) -- (1,{0.5+\t},1) -- (-1,{-0.5+\t},1) -- cycle;
  \foreach \u in \cantorpts {
    \draw[black, line width=0.4pt] (-1,{-0.5+\t},\u) -- (1,{0.5+\t},\u);
  }
  \draw[black!80] (-1,{-0.5+\t},-1) -- (1,{0.5+\t},-1) -- (1,{0.5+\t},1) -- (-1,{-0.5+\t},1) -- cycle;
  \draw[very thick] (-1,{-0.5+\t},-1) -- (1,{0.5+\t},-1);
  \draw[gray!60] (-1,-1,1) -- (1,-1,1) -- (1,1,1);
  \draw[gray!60] (-1,-1,1) -- (-1,1,1);
  \draw[gray!60] (-1,-1,-1) -- (-1,-1,1);
  \draw[gray!60] (1,-1,-1) -- (1,-1,1);
  \draw[->,>=stealth,gray] (-1,-1.25,-1) -- (-0.55,-1.25,-1) node[right,black] {\scriptsize $x$};
  \draw[->,>=stealth,gray] (-1.15,-1,-1) -- (-1.15,-0.45,-1) node[above left,black] {\scriptsize $y$};
  \draw[->,>=stealth,gray] (-1.15,-1,-1) -- (-1.15,-1,-0.55) node[left,black] {\scriptsize $z$};
  \node[anchor=west] at (1.03,-0.75,-1) {\small $Z$};
  \node[anchor=south] at (0,1,1.02) {\small $\Gamma = \mathbb{B} \times \mathcal{C}$};
  \node[anchor=north west] at (0.55,{0.275+\t},-1.02) {\small $C$};
  \draw[<-,>=stealth] (1,{0.5+\t},0.3889) -- (1.35,{0.5+\t},0.55) node[right] {\scriptsize $C \times \{u\}$};
  \draw[<-,>=stealth] (1,{0.5+\t},0) -- (1.35,{0.5+\t},0) node[right] {\scriptsize $C \times g$};
\end{tikzpicture}
\caption{The running example of the introduction: the set $Z$ in the $(x, y)$-plane, the set $\Gamma = \mathbb{B} \times \mathcal{C}$ in the $(x, z)$-plane, and over a leaf $C$ of $Z$ the leaves $C \times \{u\}$ and the complementary bands $C \times g$ of the fiber product $C \diamond \Gamma = C \times \mathcal{C}$.}\label{fig-fiber}
\end{figure}
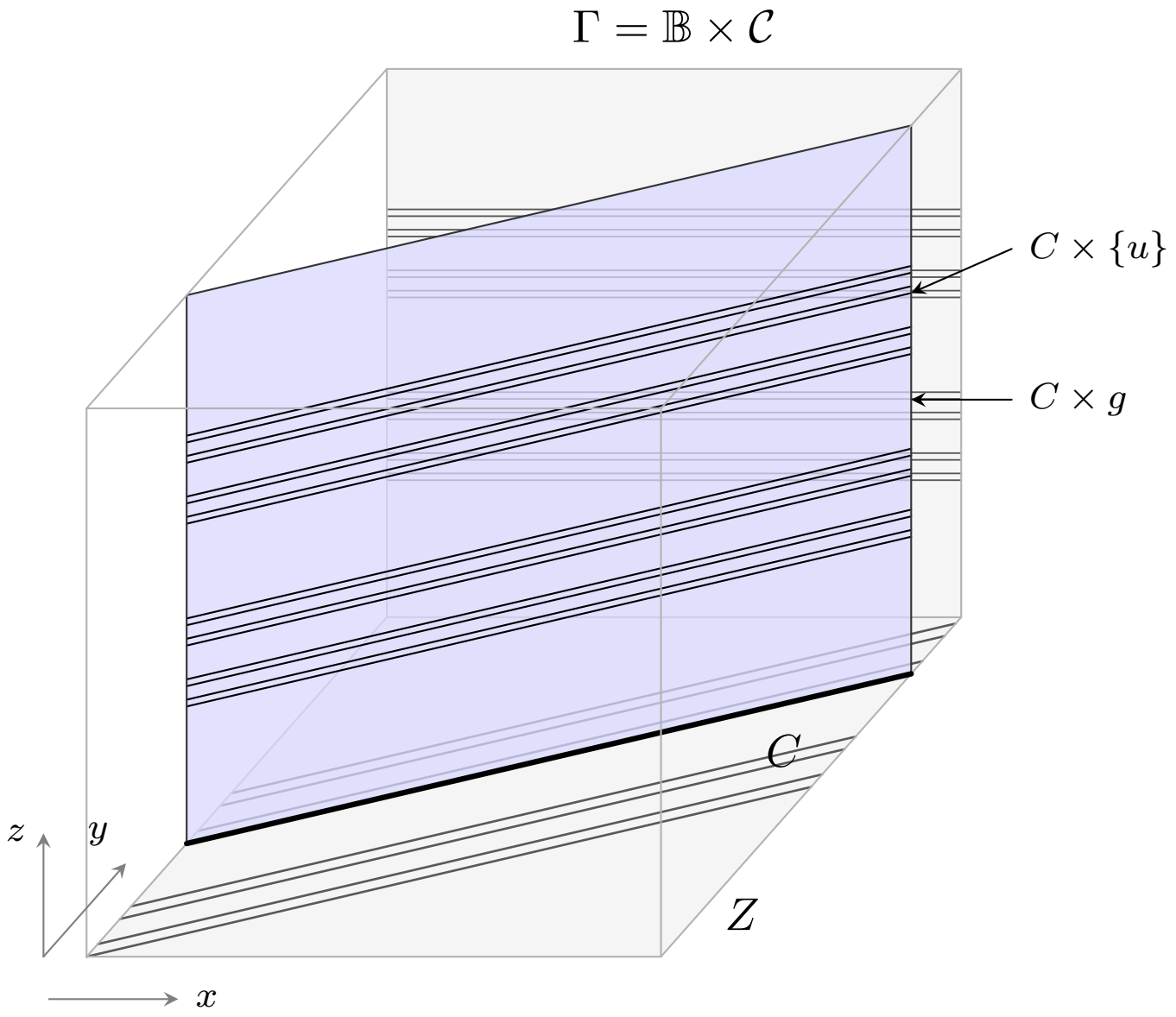

\emph{Running example.} Recall the set $Z = \{(x, y) \in \mathbb{B}^{2} : y - x/2 \in \mathcal{C}\}$ from the introduction. The set $\Gamma := \mathbb{B} \times \mathcal{C}$ is closed, definable and laminated over $\mathbb{B}$ by $(x, u) \mapsto (x, u)$. Its leaves are the horizontal segments $\mathbb{B} \times \{u\}$ with $u \in \mathcal{C}$, and its complementary bands are the sets $\mathbb{B} \times g$ for the gaps $g$ of $\mathcal{C}$. By the running example in Section~\ref{sec:4.1}, the set $Z$ is laminated over all of $\mathbb{B}$, so Lemma~\ref{lem:4.11} applies with $U := \mathbb{B}$ and $K := Z$. The leaves of the fiber product $Z \diamond \Gamma$ are the segments $L_{t,u} = \{(x, x/2 + t, u) : x \in \mathbb{B}\}$ of the introduction, with $(t, u) \in \mathcal{C} \times \mathcal{C}$. The leaves of $Z \times \mathbb{B}$ over a complementary band $\mathbb{B} \times g$ of $\Gamma$ are the slabs
\[
\{(x,\ x/2 + t,\ z) : x \in \mathbb{B},\ z \in g\} \qquad \text{with } t \in \mathcal{C}.
\]
Let $C$ be a leaf of $Z$, the graph of $x \mapsto x/2 + t$ over $\mathbb{B}$ for some $t \in \mathcal{C}$. Then the fiber product $C \diamond \Gamma$ is $C \times \mathcal{C}$, with leaves $C \times \{u\}$ and complementary bands $C \times g$, as in Lemma~\ref{lem:4.10}. Figure \ref{fig-fiber} shows these sets.

\section{The strong Baire category theorem for laminations}\label{sec:5} 
Lemma~\ref{lem:2.6} is the connected component form of the strong Baire category theorem. It states that a Boolean combination of $D_{\Sigma}$ subsets of an open set $U$ is, off a definable closed nowhere dense set $E$, a union of connected components of $U \setminus E$. In this section we prove a leaf form of the strong Baire category theorem, in which the connected components are replaced by the leaves of a laminated set $X$. Off a definable closed nowhere dense subset of the base, every Boolean combination of $D_{\Sigma}$ sets intersects $X$ in a union of leaves (Theorem~\ref{thm:5.2}). For $X = \mathbb{B}^{m}$, whose leaves are the connected components of the base, this is Lemma~\ref{lem:2.6} for $U = \mathbb{B}^{m}$. Corollary~\ref{cor:5.3} extends Theorem~\ref{thm:5.2} to fiber products of $X$ with a closed laminated set in one more coordinate.

\begin{lemma}[{whole-leaf lemma}]\label{lem:5.1} Let $W \subseteq \mathbb{B}^{m}$ be open and connected, let $X \subseteq \mathbb{B}^{m} \times \mathbb{B}^{j}$ be closed and laminated over $W$ by $\Psi : W \times T \to X \cap (W \times \mathbb{B}^{j})$, and let $Y \subseteq X$ be closed in $\mathbb{B}^{m} \times \mathbb{B}^{j}$ such that the fiber map of $Y$ is lower semicontinuous over every $x \in W$. Then $Y$ is a sublamination of $X$ over $W$.
\end{lemma}

\begin{proof} Let $t_{0} \in T$ be such that the leaf $L := \Psi(W \times \{t_{0}\})$ of $X$ over $W$ intersects $Y$. We show that $L \subseteq Y$. Set
\[
G := \Psi^{-1}\bigl(Y \cap (W \times \mathbb{B}^j)\bigr) \subseteq W \times T.
\]
Since $Y \cap (W \times \mathbb{B}^{j})$ is closed in $X \cap (W \times \mathbb{B}^{j})$ and $\Psi$ is a homeomorphism, the set $G$ is closed in $W \times T$. Since $\Psi(x, t) = (x, \Psi_{x}(t))$ for all $(x, t) \in W \times T$, we have $G_{x} = \Psi_{x}^{-1}(Y_{x})$ for every $x \in W$. Moreover, the lamination $\Psi$ maps $G$ homeomorphically onto $Y \cap (W \times \mathbb{B}^{j})$ over $W$, so the fiber map of $G$ is lower semicontinuous over $W$. Since $L$ intersects $Y$, there is $x_{0} \in W$ with $(x_{0}, t_{0}) \in G$.

Since $X$ is closed, the transversal $T$ is homeomorphic to a closed subset of $\mathbb{B}^{j}$, as noted after Definition~\ref{def:4.1}, and hence locally compact. As $T$ is also zero-dimensional and Hausdorff, its compact open subsets form a basis. For a compact open set $O \subseteq T$ set
\[
P_O := \mathrm{pr}_W\bigl(G \cap (W \times O)\bigr).
\]
Since $O$ is compact, the projection $W \times O \to W$ is closed. As $G \cap (W \times O)$ is closed in $W \times O$, the set $P_{O}$ is closed in $W$. Lower semicontinuity of the fiber map of $G$ means that the projection $G \to W$ is open. As $G \cap (W \times O)$ is open in $G$, the set $P_{O}$ is also open in $W$. Since $W$ is connected, $P_{O}$ is empty or equal to $W$.

For every compact open set $O \ni t_{0}$ we have $x_{0} \in P_{O}$, so $P_{O} = W$. Hence, for every $u \in W$, the closed set $G_{u}$ intersects every compact open neighborhood of $t_{0}$, and therefore contains $t_{0}$. Thus $\Psi(u, t_{0}) \in Y$ for every $u \in W$, that is, the leaf $L$ is contained in $Y$. Consequently, every leaf of $X$ over $W$ is contained in $Y$ or disjoint from $Y$, and $Y$ is a sublamination of $X$ over $W$.
\end{proof}

In particular, the projection $\pi(Y \cap (W \times \mathbb{B}^{j}))$ is either empty or all of $W$.

\begin{theorem}[{strong Baire category theorem for laminations}]\label{thm:5.2} Let $E_{0} \subseteq \mathbb{B}^{m}$ be definable, closed and nowhere dense, let $X \subseteq \mathbb{B}^{m} \times \mathbb{B}^{j}$ be closed, definable and laminated over $\mathbb{B}^{m} \setminus E_{0}$, and let $A_{1}, \dots, A_{p} \subseteq \mathbb{B}^{m} \times \mathbb{B}^{j}$ be Boolean combinations of $D_{\Sigma}$ sets. Then there is a definable closed nowhere dense $E \subseteq \mathbb{B}^{m}$ with $E \supseteq E_{0}$ such that for every $i \in \{1, \dots, p\}$ the set $A_{i} \cap X$ is a sublamination of $X$ over every connected component $W$ of $\mathbb{B}^{m} \setminus E$, that is, $A_{i} \cap X \cap (W \times \mathbb{B}^{j})$ is a union of leaves of $X$ over $W$.
\end{theorem}

For $m = 0$ the statement is trivial, with $E := \emptyset$. For $j = 0$, where $X = \mathbb{B}^{m}$ and the leaves over $W$ are the connected components $W$ themselves, it follows from Lemma~\ref{lem:2.6}, after replacing the set $E$ given there by $E \cup E_{0}$.

\begin{proof} We first reduce to the case of a single $D_{\Sigma}$ set. There are $D_{\Sigma}$ sets $B_{1}, \dots, B_{k}$ such that every $A_{i}$ is a Boolean combination of them. Suppose that the theorem holds for a single $D_{\Sigma}$ set, and for every $q \in \{1, \dots, k\}$ let $E_{q}$ be as in the theorem for $B_{q}$. Set $E := E_{1} \cup \cdots \cup E_{k}$, a definable closed nowhere dense set containing $E_{0}$. By Lemma~\ref{lem:4.2}(2), every $B_{q} \cap X$ is a sublamination of $X$ over every connected component $W$ of $\mathbb{B}^{m} \setminus E$. Since the leaves of $X$ over $W$ partition $X \cap (W \times \mathbb{B}^{j})$, unions of such leaves are closed under Boolean combinations relative to $X \cap (W \times \mathbb{B}^{j})$. Thus every $A_{i} \cap X$, which is a Boolean combination of the sets $B_{q} \cap X$ relative to $X$, is a sublamination of $X$ over $W$ as well.

Now let $A$ be a $D_{\Sigma}$ set, and let $(Y_{r})_{r>0}$ be an increasing definable family of compact sets with $A = \bigcup_{r>0} Y_{r}$. For $d \in D$ set $F_{d} := Y_{1/d} \cap X$. Each $F_{d}$ is compact, being a closed subset of $Y_{1/d}$. The family $(F_{d})_{d\in D}$ is definable and increasing as $d$ decreases, and $\bigcup_{d\in D} F_{d} = A \cap X$, since $D$ accumulates at 0. By Theorem~\ref{thm:3.1} and Remark~\ref{rem:3.2}, the family $(E_{\mathrm{lsc}}(F_{d}))_{d\in D}$ is definable and consists of closed nowhere dense sets. By Lemma~\ref{lem:2.13}, the set
\[
E_D := \bigcup_{d \in D} E_{\mathrm{lsc}}(F_d)
\]
is nowhere dense. Set $E := E_{0} \cup \operatorname{cl}(E_{D})$, a definable closed nowhere dense set containing $E_{0}$.

Let $W$ be a connected component of $\mathbb{B}^{m} \setminus E$, and let $\Psi : W \times T \to X \cap (W \times \mathbb{B}^{j})$ be the restriction of a lamination of $X$ over the connected component of $\mathbb{B}^{m} \setminus E_{0}$ containing $W$. For every $d \in D$ the set $W$ is disjoint from $E_{\mathrm{lsc}}(F_{d})$, so the fiber map of $F_{d}$ is lower semicontinuous over $W$. By Lemma~\ref{lem:5.1}, there is $T_{d} \subseteq T$ with $F_{d} \cap (W \times \mathbb{B}^{j}) = \Psi(W \times T_{d})$. Hence
\[
A \cap X \cap (W \times \mathbb{B}^j) = \Psi\Bigl(W \times \bigcup_{d \in D} T_d\Bigr),
\]
a union of leaves of $X$ over $W$.
\end{proof}

\begin{corollary}[{fiber products}]\label{cor:5.3} Let $E_{0} \subseteq \mathbb{B}^{m}$ be definable, closed and nowhere dense, let $K \subseteq \mathbb{B}^{m} \times \mathbb{B}^{j}$ be closed, definable and laminated over $\mathbb{B}^{m} \setminus E_{0}$, and let $A_{1}, \dots, A_{r} \subseteq \mathbb{B}^{m} \times \mathbb{B}^{j} \times \mathbb{B}$ be Boolean combinations of $D_{\Sigma}$ sets. Then there are a definable closed nowhere dense $E \subseteq \mathbb{B}^{m}$ with $E \supseteq E_{0}$ and a closed definable set $\Gamma \subseteq \mathbb{B}^{m} \times \mathbb{B}$ laminated over $\mathbb{B}^{m} \setminus E$ such that for every $i \in \{1, \dots, r\}$ and every connected subset $Y$ of a leaf of $K$ over a connected component of $\mathbb{B}^{m} \setminus E$, the set $A_{i} \cap (Y \times \mathbb{B})$ is a union of leaves and complementary bands of the fiber product $Y \diamond \Gamma$ over $\mathbb{B}^{m}$.
\end{corollary}

\begin{proof} We first construct $\Gamma$ by applying Theorem~\ref{thm:5.2} over $\mathbb{B}^{m} \times \mathbb{B}$, that is, with the coordinates $(x, z)$ as base and $y$ as fiber coordinates. The set $K \times \mathbb{B}$ is laminated over $(\mathbb{B}^{m} \setminus E_{0}) \times \mathbb{B} = (\mathbb{B}^{m} \times \mathbb{B}) \setminus (E_{0} \times \mathbb{B})$ by Lemma~\ref{lem:4.9}(2). By Theorem~\ref{thm:5.2}, applied over this base, there is a definable closed nowhere dense $\Gamma \subseteq \mathbb{B}^{m} \times \mathbb{B}$ with $\Gamma \supseteq E_{0} \times \mathbb{B}$ such that every $A_{i} \cap (K \times \mathbb{B})$ is a sublamination of $K \times \mathbb{B}$ over every connected component of $(\mathbb{B}^{m} \times \mathbb{B}) \setminus \Gamma$.

Next we construct $E$ by applying Theorem~\ref{thm:5.2} over $\mathbb{B}^{m}$. The set $\Gamma$ is closed, definable and nowhere dense, so it is laminated over $\mathbb{B}^{m} \setminus E_{\mathrm{lam}}(\Gamma)$ by Theorem~\ref{thm:4.7}. By Lemma~\ref{lem:4.9}(1), the set $K \diamond \Gamma$ is laminated over $\mathbb{B}^{m} \setminus (E_{0} \cup E_{\mathrm{lam}}(\Gamma))$. By Theorem~\ref{thm:5.2}, applied over $\mathbb{B}^{m}$, there is a definable closed nowhere dense $E \subseteq \mathbb{B}^{m}$ with $E \supseteq E_{0} \cup E_{\mathrm{lam}}(\Gamma)$ such that every $A_{i} \cap (K \diamond \Gamma)$ is a sublamination of $K \diamond \Gamma$ over every connected component of $\mathbb{B}^{m} \setminus E$. Since a sublamination is a union of leaves, every leaf of $K \diamond \Gamma$ over such a connected component is contained in $A_{i}$ or disjoint from $A_{i}$.

Since $E \supseteq E_{\mathrm{lam}}(\Gamma)$, Theorem~\ref{thm:4.7} and Lemma~\ref{lem:4.2}(2) show that $\Gamma$ is laminated over $\mathbb{B}^{m} \setminus E$. By Lemma~\ref{lem:4.4}, each complementary band of $\Gamma$ over a connected component of $\mathbb{B}^{m} \setminus E$ is a connected open subset of $(\mathbb{B}^{m} \times \mathbb{B}) \setminus \Gamma$, and hence lies in a connected component of it. Therefore, by Lemma~\ref{lem:4.2}(2), every $A_{i} \cap (K \times \mathbb{B})$ is a sublamination of $K \times \mathbb{B}$ over every complementary band of $\Gamma$ over a connected component of $\mathbb{B}^{m} \setminus E$. So every leaf of $K \times \mathbb{B}$ over such a band is contained in $A_{i}$ or disjoint from $A_{i}$.

Now let $C$ be a leaf of $K$ over a connected component $W$ of $\mathbb{B}^{m} \setminus E$, and let $Y \subseteq C$ be connected. By Lemma~\ref{lem:4.10}(1) and (3), the set $Y \times \mathbb{B}$ is the union of the leaves $Y \diamond L$ of $Y \diamond \Gamma$, with $L$ a leaf of $\Gamma$ over $W$, and of its complementary bands $Y \diamond V$, with $V$ a complementary band of $\Gamma$ over $W$. Since $Y \subseteq C$, each $Y \diamond L$ lies in the leaf $C \diamond L$ of $K \diamond \Gamma$ over $W$, and each $Y \diamond V$ lies in the leaf $C \diamond V$ of $K \times \mathbb{B}$ over $V$, by Lemma~\ref{lem:4.11}(1) and (2). By the two previous paragraphs, these leaves are contained in $A_{i}$ or disjoint from $A_{i}$. Hence so are the sets $Y \diamond L$ and $Y \diamond V$, and $A_{i} \cap (Y \times \mathbb{B})$ is a union of leaves and complementary bands of $Y \diamond \Gamma$.
\end{proof}

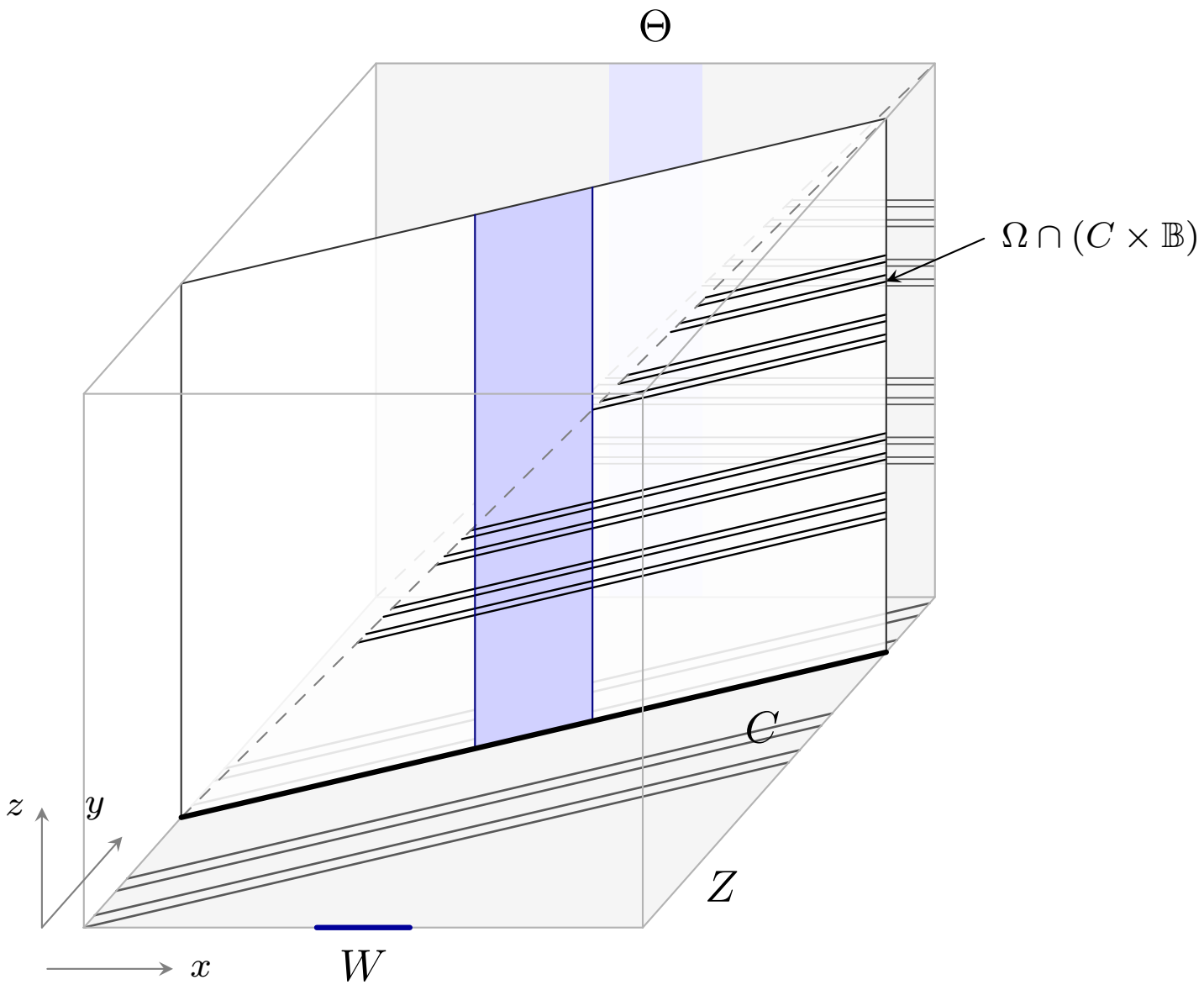
\begin{figure}[htbp]\centering
\begin{tikzpicture}[x={(2.2cm,0cm)}, y={(1.15cm,1.3cm)}, z={(0cm,2.1cm)}, line cap=round, line join=round]
  \def\cantorpts{-0.5000, -0.4753, -0.4259, -0.4012, -0.2778, -0.2531, -0.2037, -0.1790, 0.1667, 0.1914, 0.2407, 0.2654, 0.3889, 0.4136, 0.4630, 0.4877}
  \def\cantorptsfloor{-0.5000, -0.4259, -0.2778, -0.2037, 0.1667, 0.2407, 0.3889, 0.4630}
  \def\t{0.1667}
  \def\l{-0.1667}
  \def\r{0.1667}
  \fill[gray!8] (-1,1,-1) -- (1,1,-1) -- (1,1,1) -- (-1,1,1) -- cycle;
  \fill[blue!10] (\l,1,-1) -- (\r,1,-1) -- (\r,1,1) -- (\l,1,1) -- cycle;
  \foreach \u in \cantorpts {
    \draw[black!65, line width=0.35pt] (\u,1,\u) -- (1,1,\u);
  }
  \draw[dashed, gray] (-1,1,-1) -- (1,1,1);
  \fill[gray!8] (-1,-1,-1) -- (1,-1,-1) -- (1,1,-1) -- (-1,1,-1) -- cycle;
  \foreach \c in \cantorptsfloor {
    \draw[black!65, line width=0.5pt] (-1,{-0.5+\c},-1) -- (1,{0.5+\c},-1);
  }
  \draw[gray!60] (-1,1,-1) -- (1,1,-1) -- (1,1,1) -- (-1,1,1) -- cycle;
  \draw[gray!60] (-1,-1,-1) -- (-1,1,-1);
  \draw[gray!60] (1,-1,-1) -- (1,1,-1);
  \draw[gray!60] (-1,-1,-1) -- (1,-1,-1);
  \fill[white, fill opacity=0.85] (-1,{-0.5+\t},-1) -- (1,{0.5+\t},-1) -- (1,{0.5+\t},1) -- (-1,{-0.5+\t},1) -- cycle;
  \fill[blue!18] (\l,{\l/2+\t},-1) -- (\r,{\r/2+\t},-1) -- (\r,{\r/2+\t},1) -- (\l,{\l/2+\t},1) -- cycle;
  \foreach \u in \cantorpts {
    \draw[black, line width=0.45pt] (\u,{\u/2+\t},\u) -- (1,{0.5+\t},\u);
  }
  \draw[dashed, gray] (-1,{-0.5+\t},-1) -- (1,{0.5+\t},1);
  \draw[black!80] (-1,{-0.5+\t},-1) -- (1,{0.5+\t},-1) -- (1,{0.5+\t},1) -- (-1,{-0.5+\t},1) -- cycle;
  \draw[blue!50!black] (\l,{\l/2+\t},-1) -- (\l,{\l/2+\t},1);
  \draw[blue!50!black] (\r,{\r/2+\t},-1) -- (\r,{\r/2+\t},1);
  \draw[very thick] (-1,{-0.5+\t},-1) -- (1,{0.5+\t},-1);
  \draw[very thick, blue!60!black] (\l,-1,-1) -- (\r,-1,-1);
  \node[anchor=north] at (0,-1,-1.02) {\small $W$};
  \draw[gray!60] (-1,-1,1) -- (1,-1,1) -- (1,1,1);
  \draw[gray!60] (-1,-1,1) -- (-1,1,1);
  \draw[gray!60] (-1,-1,-1) -- (-1,-1,1);
  \draw[gray!60] (1,-1,-1) -- (1,-1,1);
  \draw[->,>=stealth,gray] (-1,-1.25,-1) -- (-0.55,-1.25,-1) node[right,black] {\scriptsize $x$};
  \draw[->,>=stealth,gray] (-1.15,-1,-1) -- (-1.15,-0.45,-1) node[above left,black] {\scriptsize $y$};
  \draw[->,>=stealth,gray] (-1.15,-1,-1) -- (-1.15,-1,-0.55) node[left,black] {\scriptsize $z$};
  \node[anchor=west] at (1.03,-0.75,-1) {\small $Z$};
  \node[anchor=south] at (0,1,1.02) {\small $\Theta$};
  \node[anchor=north west] at (0.55,{0.275+\t},-1.02) {\small $C$};
  \draw[<-,>=stealth] (1,{0.5+\t},0.3889) -- (1.35,{0.5+\t},0.55) node[right] {\scriptsize $\Omega \cap (C \times \mathbb{B})$};
\end{tikzpicture}
\caption{The running example in Section~5, with $\mathcal{C}$ drawn schematically. Over a leaf $C$ of $Z$, the set $\Omega \cap (C \times \mathbb{B})$ is a copy of $\Theta$, and over the gap $W = (-1/6, 1/6)$ of $\mathcal{C}$ it consists of leaves of $C \diamond \Theta$, with the complementary bands shaded.}\label{fig-theta}
\end{figure}

\emph{Running example.} Recall the sets $Z = \{(x, y) \in \mathbb{B}^{2} : y - x/2 \in \mathcal{C}\}$ and $\Omega = \{(x, y, z) \in \mathbb{B}^{3} : y - x/2 \in \mathcal{C}, z \in \mathcal{C}, z \le x\}$ from the introduction. Corollary~\ref{cor:5.3}, applied to $K := Z$ and $A_{1} := \Omega$, holds with $E := \mathcal{C}$ and, in place of $\Gamma$, the projection of $\Omega$ to the plane of the coordinates $(x, z)$,
\[
\Theta := \{(x, z) \in \mathbb{B}^2 : z \in \mathcal{C},\ z \le x\}.
\]
Indeed, along every leaf $C$ of $Z$ the set $\Omega \cap (C \times \mathbb{B})$ is a copy of $\Theta$. Let $W = (\ell, r)$ be a gap of $\mathcal{C}$. Over $W$ the set $\Theta$ is $W \times (\mathcal{C} \cap (-\infty, \ell])$, a union of horizontal leaves. Hence, for every leaf $C$ of $Z$ over $W$, the set $\Omega \cap (C \times \mathbb{B})$ is a union of leaves of $C \diamond \Theta$. Thus over $W$ both $\Omega$ and its complement in $Z \times \mathbb{B}$ intersect every $C \times \mathbb{B}$ in a union of leaves and complementary bands of $C \diamond \Theta$. Figure \ref{fig-theta} shows $\Omega$ along one leaf $C$ of $Z$. The running example in Section~\ref{sec:6} shows how such a set is used to decompose $\Omega$.

\section{Cylindrical grid decompositions and the main theorem}\label{sec:6} 
In this section we show that every finite family of Boolean combinations of $D_{\Sigma}$ subsets of $\mathbb{B}^{n}$ is compatible with a cylindrical grid decomposition of $\mathbb{B}^{n}$, that is, every set of the family is a union of grids (Theorem~\ref{thm:6.6}). These decompositions play the role of the grid decompositions of \cite{FH} for d-minimal structures. They are defined by recursion on $n$, so that projections of unions of cells are again unions of cells (Lemma~\ref{lem:6.2}(1)). Since every set definable in $\mathcal{R}^{\circ}$ is obtained from $D_{\Sigma}$ sets by finitely many Boolean operations and projections, this gives Theorems A and B (Theorem~\ref{thm:6.7} and Corollary~\ref{cor:6.8}).

We write $\operatorname{Bool}(D_{\Sigma})$ for the class of finite Boolean combinations of $D_{\Sigma}$ sets, that is, $\operatorname{Bool}(\Sigma_{1})$ in the notation of Definition~\ref{def:2.9}.

\subsection{Cylindrical grid decompositions}\label{sec:6.1} 
In this subsection we define cylindrical grid decompositions and collect the properties of their grids and cells that we need.

\begin{definition}[{cylindrical grid decompositions}]\label{def:6.1} A \emph{cylindrical grid decomposition} of $\mathbb{B}^{n}$ is a sequence $\mathcal{D} = (\mathcal{D}_{0}, \mathcal{D}_{1}, \dots, \mathcal{D}_{n})$, where each $\mathcal{D}_{i}$ is a finite partition of $\mathbb{B}^{i}$ into nonempty definable sets, the \emph{grids} of $\mathcal{D}_{i}$, each with a \emph{type} in $\{0,1\}^{i}$, such that:

\begin{enumerate}
\item The partition $\mathcal{D}_{0}$ is $\{\mathbb{B}^{0}\}$, and the point is the only cell of its only grid.
\item For every $i \in \{1, \dots, n\}$ and every grid $P \in \mathcal{D}_{i}$ of type $(v, w_{i})$, with $v \in \{0,1\}^{i-1}$ and $w_{i} \in$ \{0,1\}, there is a grid $Q \in \mathcal{D}_{i-1}$ of type $v$ such that $\pi_{i-1}(P)$ is a union of cells of $Q$ and such that for every cell $C$ of $Q$ with $C \subseteq \pi_{i-1}(P)$ the following holds:
\begin{enumerate}[label=\upshape(\alph*), ref=\alph*]
\item If $w_{i} = 1$, then $P \cap (C \times \mathbb{B})$ is a union of pairwise disjoint bands over $C$.
\item If $w_{i} = 0$, then $P \cap (C \times \mathbb{B})$ has a lamination over $C$.
\end{enumerate}
\item For every $i \in \{1, \dots, n\}$, every grid of $\mathcal{D}_{i}$ of type $(1, \dots, 1, 0)$ is nowhere dense in $\mathbb{B}^{i}$.
\end{enumerate}
\end{definition}

In (2), the \emph{cells} of $P$ are these bands if $w_{i} = 1$, and the leaves of these laminations if $w_{i} = 0$.

The \emph{grids} and \emph{cells} of $\mathcal{D}$ are those of $\mathcal{D}_{n}$, and for $i \in \{0, \dots, n\}$ the \emph{truncation} of $\mathcal{D}$ to $\mathbb{B}^{i}$ is the cylindrical grid decomposition $(\mathcal{D}_{0}, \dots, \mathcal{D}_{i})$ of $\mathbb{B}^{i}$. A grid of type $(1, \dots, 1)$ is called \emph{open}. When we refine a decomposition, we discard empty sets. A set $A$ is \emph{compatible} with $\mathcal{D}$ if it is a union of grids of $\mathcal{D}$. For a class $\mathcal{K}$ of sets, we say that $\mathcal{D}$ is \emph{in} $\mathcal{K}$ if the grids of every $\mathcal{D}_{i}$ lie in $\mathcal{K}$, and that $\mathcal{D}$ is \emph{definable in} $\mathcal{R}^{\circ}$ if they are all definable in $\mathcal{R}^{\circ}$. For a type $w \in \{0,1\}^{i}$ we call $|w|$ the \emph{dimension} of a grid of type $w$ and of its cells. For $m, i \in \{0, \dots, n\}$ with $m < i$ and $x \in \mathbb{B}^{m}$, a grid $P$ of $\mathcal{D}_{i}$ \emph{lies over} $x$ if $x \in \pi_{m}(P)$.

Let $Q$ be a grid of type $v$ of a cylindrical grid decomposition of $\mathbb{B}^{i-1}$. A nonempty definable set $P \subseteq \mathbb{B}^{i}$ with a type $(v, w_{i})$ is a \emph{grid over} $Q$ if it satisfies conditions (2) and (3) of Definition~\ref{def:6.1} with this grid $Q$. Thus every grid of $\mathcal{D}_{i}$ is a grid over a grid of $\mathcal{D}_{i-1}$, and the conditions on a grid of $\mathcal{D}_{i}$ involve only this grid of $\mathcal{D}_{i-1}$. A grid over $Q$ need not lie over all of $Q$, since $\pi_{i-1}(P)$ is only required to be a union of cells of $Q$. Thus projections of grids are in general only unions of cells (Lemma~\ref{lem:6.2}(1)), but grids can be refined without changing the lower levels (Lemma~\ref{lem:6.3}(1)). This is needed, because the classes $\operatorname{Bool}(\Sigma_{k})$ used in the proofs are not closed under projections.

For example, let $\mathcal{D}_{1}$ consist of the grid $Q := \mathbb{B} \setminus \{0\}$ of type (1), whose cells are $(-1, 0)$ and $(0, 1)$, and the grid \{0\} of type (0). The sets $(-1, 0) \times \mathbb{B}$ and $(0, 1) \times \mathbb{B}$ are grids over $Q$ of type $(1, 1)$, and together with the grid $\{0\} \times \mathbb{B}$ of type $(0, 1)$ they form the partition $\mathcal{D}_{2}$ of a cylindrical grid decomposition of $\mathbb{B}^{2}$. The grid $\{0\} \times \mathbb{B}$ is a single band over the cell \{0\}. The projection $(-1, 0)$ of the first of them is a cell of $Q$, but not a grid of $\mathcal{D}_{1}$.

\begin{figure}[htbp]\centering
\begin{tikzpicture}[x=1cm,y=1cm,line cap=round]
  \def\cantor{2.6,2.75,3.05,3.2,3.8,3.95,4.25,4.4}
  \def\curves{0.8/0.12/20, 1.7/0.15/60, 2.0/0.1/90, 2.9/0.12/30}
  \fill[blue!12] (0,0) rectangle (7,3.6);
  \draw[gray!60] (0,0) rectangle (7,3.6);
  \node[anchor=east] at (-0.05,1.8) {\small $\mathbb{B}$};
  \foreach \p in \cantor \draw[gray!70, line width=0.6pt] (\p,0) -- (\p,3.6);
  \foreach \p in \cantor \fill (\p,-0.07) circle (1.2pt);
  \node[anchor=north] at (3.5,-0.18) {\small $Q_0$};
  \node[anchor=north] at (3.5,-0.5) {\scriptsize zero-dimensional grid};
  \node[anchor=north] at (1.3,-0.18) {\small open grids};
  \node[anchor=north] at (5.7,-0.18) {\small open grids};
  \foreach \c/\a/\q in \curves
    { \draw[thick] plot[domain=0:7,samples=100] (\x,{\c+\a*sin(\x*60+\q)}); }
  \foreach \p in \cantor { \foreach \c/\a/\q in \curves \fill (\p,{\c+\a*sin(\p*60+\q)}) circle (1.3pt); }
  \draw[<-,>=stealth] (6.2,2.45) -- (7.4,2.45) node[right] {\small type $(1, 1)$};
  \draw[<-,>=stealth] (6.3,{1.7+0.15*sin(6.3*60+60)}) -- (7.4,1.85) node[right] {\small type $(1, 0)$};
  \draw[<-,>=stealth] (3.05,3.35) -- (2.3,4.15) node[above] {\small type $(0, 1)$};
  \draw[<-,>=stealth] (3.8,{2.9+0.12*sin(3.8*60+30)}) -- (4.7,4.15) node[above] {\small type $(0, 0)$};
\end{tikzpicture}
\caption{A cylindrical grid decomposition of $\mathbb{B}^2$ over a decomposition of $\mathbb{B}$ into a zero-dimensional grid $Q_0$ and open grids.}\label{fig-grid}
\end{figure}
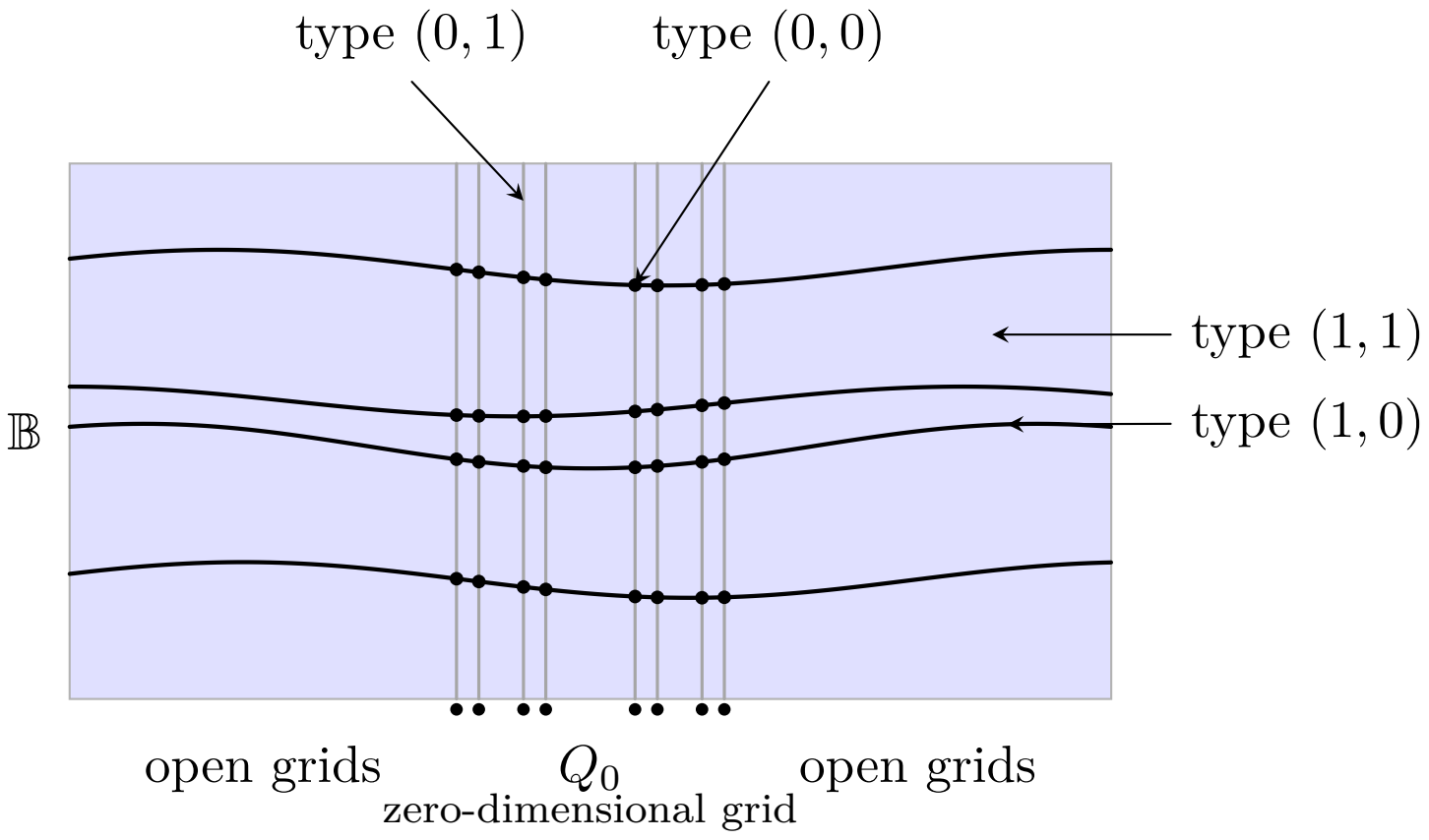

We borrow the term \emph{grid} from \cite{FH}. Remark~\ref{rem:6.10}(2) compares the two notions. For $n = 1$, the partition $\mathcal{D}_{1}$ of $\mathbb{B}$ consists of finitely many definable open sets and finitely many definable nowhere dense sets. Nowhere density is required in Definition~\ref{def:6.1} only for grids of type $(1, \dots, 1, 0)$. For every other grid that is not open it is automatic (Lemma~\ref{lem:6.2}(5)). For grids of type $(1, \dots, 1, 0)$ it is not. For example, the set $\mathbb{B} \times (\mathbb{Q} \cap \mathbb{B})$ has a lamination over $\mathbb{B}$ with the zero-dimensional transversal $\mathbb{Q} \cap \mathbb{B}$, but it is dense in $\mathbb{B}^{2}$. Figure \ref{fig-grid} shows a cylindrical grid decomposition of $\mathbb{B}^{2}$.

\begin{lemma}[{cells}]\label{lem:6.2} Let $\mathcal{D}$ be a cylindrical grid decomposition of $\mathbb{B}^{n}$. Then:

\begin{enumerate}
\item For every $m \in \{0, \dots, n\}$, every cell of a grid of $\mathcal{D}$ is mapped by $\pi_{m}$ onto a cell of a grid of $\mathcal{D}_{m}$. In particular, the projection $\pi_{m}$ maps every union of grids of $\mathcal{D}$ onto a union of cells of grids of $\mathcal{D}_{m}$.
\item The cells of every grid of $\mathcal{D}$ are its connected components.
\item Every cell of a grid of type $w$ is the graph of a continuous map on a connected open subset of $\mathbb{B}^{w}$. In particular, every cell of a grid of type $w$ is homeomorphic to a connected open subset of $\mathbb{R}^{|w|}$.
\item The open grids of $\mathcal{D}$ are open sets.
\item Every grid of $\mathcal{D}$ that is not open is nowhere dense. In particular, the union of the grids of $\mathcal{D}$ that are not open is nowhere dense.
\end{enumerate}
\end{lemma}

\begin{proof} (1) The case $m = n$ is trivial. Since $\pi_{m}$ is the composition of the projections $\mathbb{B}^{i} \to \mathbb{B}^{i-1}$ for $i \in \{m + 1, \dots, n\}$, and the truncations of $\mathcal{D}$ are cylindrical grid decompositions, it suffices to treat $m = n - 1$. Let $P$ be a grid of $\mathcal{D}$, and let $Q \in \mathcal{D}_{n-1}$ be the grid with $\pi_{n-1}(P) \subseteq Q$. By Definition~\ref{def:6.1}, every cell of $P$ is a band $(\ell, r)$ over a cell $C$ of $Q$ or a leaf of a lamination over a cell $C$ of $Q$. A band projects onto $C$, since $\ell < r$, and a leaf projects onto $C$, since it is the graph of a map on $C$. The second assertion follows, since grids are unions of cells.

We prove (2) and (3) by induction on $n$. For $n = 0$ there is nothing to prove. Let $n \ge 1$.

(2) Let $P$ be a grid of $\mathcal{D}$ of type $(v, w_{n})$, and let $Q \in \mathcal{D}_{n-1}$ be the grid with $\pi_{n-1}(P) \subseteq Q$. By (2) for the truncation of $\mathcal{D}$ to $\mathbb{B}^{n-1}$, the cells of $Q$ are connected. Every cell of $P$ is a band over a cell $C$ of $Q$, which is homeomorphic to $C \times (0, 1)$, or a leaf over a cell $C$ of $Q$, which is homeomorphic to $C$. Thus every cell of $P$ is connected. Now let $Y \subseteq P$ be connected. Then $\pi_{n-1}(Y)$ is a connected subset of $Q$, so it lies in a single cell $C$ of $Q$, again by (2) for the truncation. If $w_{n} = 1$, then $Y$ lies in a single band over $C$, since these bands are pairwise disjoint and open in $C \times \mathbb{B}$. If $w_{n} = 0$, then $Y$ lies in a single leaf over $C$, since the transversal of the lamination is zero-dimensional and hence totally disconnected, as in the proof of Lemma~\ref{lem:4.2}(1). So the cells of $P$ are its connected components.

(3) Let $C$ be a cell of a grid of type $v$ of $\mathcal{D}_{n-1}$. By (3) for the truncation of $\mathcal{D}$ to $\mathbb{B}^{n-1}$, the projection $\pi_{v}$ maps $C$ homeomorphically onto a connected open set $O \subseteq \mathbb{B}^{v}$. Let $\gamma : O \to C$ be the inverse. Then $\pi_{v} \times \mathrm{id}_{\mathbb{B}}$ maps a band $(\ell, r)$ over $C$ homeomorphically onto the connected open set
\[
\{(o, y) : o \in O,\ \ell(\gamma(o)) < y < r(\gamma(o))\} \subseteq \mathbb{B}^v \times \mathbb{B},
\]
and $\pi_{v}$ maps a leaf of a lamination over $C$ homeomorphically onto $O$, since the leaf is the graph of a continuous map on $C$. Since $\mathbb{B}^{(v,1)} = \mathbb{B}^{v} \times \mathbb{B}$ and $\mathbb{B}^{(v,0)} = \mathbb{B}^{v}$, this proves the first assertion. The second holds, since $\mathbb{B}^{w}$ is homeomorphic to $\mathbb{R}^{|w|}$.

(4) Let $P$ be an open grid, and let $w = (1, \dots, 1)$ be its type. Then $\mathbb{B}^{w} = \mathbb{B}^{n}$. By (3), every cell of $P$ is therefore an open subset of $\mathbb{B}^{n}$. Hence $P$ is open.

(5) We use induction on $n$. For $n = 0$ there is nothing to prove. Let $n \ge 1$, let $P$ be a grid of $\mathcal{D}$ that is not open, and let $Q \in \mathcal{D}_{n-1}$ be the grid with $\pi_{n-1}(P) \subseteq Q$. If $Q$ is not open, then $Q$ is nowhere dense by (5) for the truncation of $\mathcal{D}$ to $\mathbb{B}^{n-1}$, and hence so is $P \subseteq Q \times \mathbb{B}$. Otherwise $Q$ is open, and since $P$ is not open, it has type $(1, \dots, 1, 0)$. So $P$ is nowhere dense by Definition~\ref{def:6.1}.
\end{proof}

By Lemma~\ref{lem:6.2}(2), the cells of a grid are its connected components and do not depend on the decomposition. We also call a set $P \subseteq \mathbb{B}^{n}$ a \emph{grid} of type $w$ if it is a grid of type $w$ of some cylindrical grid decomposition of $\mathbb{B}^{n}$. A \emph{subgrid} of a grid $P$ is a nonempty definable union of cells of $P$.

\begin{lemma}[{refinements and unions of cells}]\label{lem:6.3} Let $n \in \mathbb{N}$ with $n \ge 1$, and let $\mathcal{D} = (\mathcal{D}_{0}, \dots, \mathcal{D}_{n})$ be a cylindrical grid decomposition of $\mathbb{B}^{n}$.

\begin{enumerate}
\item Let $P \in \mathcal{D}_{n}$, and let $P_{1} \ne P$ be a subgrid of $P$. Then $P \setminus P_{1}$ is a subgrid of $P$, and replacing $P$ by $P_{1}$ and $P \setminus P_{1}$, both with the type of $P$, yields a cylindrical grid decomposition with the same truncation to $\mathbb{B}^{n-1}$.
\item Let $E$ be the closure of the union of the grids of $\mathcal{D}$ that are not open, and let $A$ be a union of cells of grids of $\mathcal{D}$. Then $E$ is definable, closed and nowhere dense, and $A \setminus E$ is open. In particular, the set $A$ is a union of an open set and a nowhere dense set.
\end{enumerate}
\end{lemma}

\begin{proof} (1) Let $Q \in \mathcal{D}_{n-1}$ be the grid with $\pi_{n-1}(P) \subseteq Q$. By Lemma~\ref{lem:6.2}(2), the cells of $P$ are its connected components, so they partition $P$. Hence $P \setminus P_{1}$, like $P_{1}$, is a union of cells of $P$. Both sets are definable, and they are nonempty, since $P_{1} \ne P$. Let $C$ be a cell of $Q$ with $C \subseteq \pi_{n-1}(P)$. If $P \cap (C \times \mathbb{B})$ is a union of pairwise disjoint bands over $C$, then $P_{1}$ and $P \setminus P_{1}$ intersect $C \times \mathbb{B}$ in unions of some of these bands. Otherwise $P \cap (C \times \mathbb{B})$ has a lamination $\Phi : C \times T \to P \cap (C \times \mathbb{B})$ over $C$. Since $P_{1}$ is a union of leaves of $\Phi$, there is $T_{1} \subseteq T$ with $P_{1} \cap (C \times \mathbb{B}) = \Phi(C \times T_{1})$ and $(P \setminus P_{1}) \cap (C \times \mathbb{B}) = \Phi(C \times (T \setminus T_{1}))$. The restrictions of $\Phi$ to $C \times T_{1}$ and to $C \times (T \setminus T_{1})$ are laminations of these sets over $C$, since subspaces of $T$ are again zero-dimensional and Hausdorff. By Lemma~\ref{lem:6.2}(1), these bands and leaves project onto $C$. So $\pi_{n-1}(P_{1})$ and $\pi_{n-1}(P \setminus P_{1})$ are unions of cells of $Q$, and $P_{1}$ and $P \setminus P_{1}$ are grids over $Q$ of the type of $P$. If $P$ has type $(1, \dots, 1, 0)$, then $P_{1}$ and $P \setminus P_{1}$ are nowhere dense, since they are contained in $P$. Replacing $P$ by $P_{1}$ and $P \setminus P_{1}$ therefore yields a cylindrical grid decomposition with the same truncation to $\mathbb{B}^{n-1}$.

(2) The grids of $\mathcal{D}$ are definable, and there are finitely many of them. Hence $E$ is definable and closed, and it is nowhere dense by Lemma~\ref{lem:6.2}(5). Let $a \in A \setminus E$. Since $A$ is a union of cells, $a$ lies in a cell $C \subseteq A$ of a grid of $\mathcal{D}$, and this grid is open, since $a \notin E$. By Lemma~\ref{lem:6.2}(3), the cell $C$ is open in $\mathbb{B}^{n}$, so $C \setminus E$ is an open neighborhood of a contained in $A \setminus E$. Thus $A \setminus E$ is open. The last assertion follows, since $A \cap E$ is nowhere dense.
\end{proof}

\begin{lemma}[{dimension of grids}]\label{lem:6.4} Let $P \subseteq \mathbb{B}^{n}$ be a grid of type $w$, and let $E \subseteq \mathbb{B}^{w}$ have empty interior. Then every grid contained in $P$ has dimension at most $|w|$, and every grid contained in $P \cap \pi_{w}^{-1}(E)$ has dimension at most $|w| - 1$.
\end{lemma}

\begin{proof} Set $d := |w|$, let $Q \subseteq P$ be a grid, let $k$ be its dimension, and let $C$ be a cell of $Q$. By Lemma~\ref{lem:6.2}(2), the cell $C$ is connected, so it lies in a single cell of $P$. By Lemma~\ref{lem:6.2}(3), the projection $\pi_{w}$ maps this cell of $P$, and hence $C$, homeomorphically onto a subset of $\mathbb{B}^{w} \cong \mathbb{R}^{d}$. By Lemma~\ref{lem:6.2}(3) again, the cell $C$ is homeomorphic to an open subset of $\mathbb{R}^{k}$. Towards a contradiction, suppose that $k > d$. Then $C$ contains a subset homeomorphic to an open set $O \subseteq \mathbb{R}^{d+1}$, and $\pi_{w}$ induces a continuous injective map from $O$ into $\mathbb{R}^{d} \times \{0\} \subseteq \mathbb{R}^{d+1}$. By Brouwer's invariance of domain, the image of this map is open in $\mathbb{R}^{d+1}$. This contradicts the fact that it lies in $\mathbb{R}^{d} \times \{0\}$. Hence $k \le d$. This proves the first bound.

Now suppose that $Q \subseteq P \cap \pi_{w}^{-1}(E)$, and towards a contradiction that $k = d$. Then $\pi_{w}(C)$ is a nonempty open subset of $\mathbb{B}^{w}$, again by invariance of domain, and it is contained in $E$. This contradicts the fact that $E$ has empty interior. Hence $k \le d - 1$. This proves the second bound.
\end{proof}

\begin{lemma}[{refining along a lamination}]\label{lem:6.5} Let $n \in \mathbb{N}$ with $n \ge 1$, let $Q \subseteq \mathbb{B}^{n-1}$ be a grid of type $w$, let $u \in \{0,1\}^{n-1}$, let $U \subseteq \mathbb{B}^{u}$ be open with $\pi_{u}(Q) \subseteq U$, let $\Gamma \subseteq \mathbb{B}^{u} \times \mathbb{B}$ be closed, definable and laminated over $U$, and let $Q \diamond \Gamma \subseteq \mathbb{B}^{u} \times \mathbb{B}^{\bar{u}} \times \mathbb{B} = \mathbb{B}^{n}$ be the fiber product of $Q$ and $\Gamma$ over $\mathbb{B}^{u}$. Then $(Q \times \mathbb{B}) \setminus (Q \diamond \Gamma)$ is a grid over $Q$ of type $(w, 1)$, and $Q \diamond \Gamma$ is empty or a grid over $Q$ of type $(w, 0)$.
\end{lemma}

\begin{proof} Let $C$ be a cell of $Q$. By Lemma~\ref{lem:6.2}(2), it is connected. Its projection $\pi_{u}(C)$ is connected, so it lies in a single connected component $W$ of $U$. By Lemma~\ref{lem:4.2}(2), the set $\Gamma$ is laminated over $W$. We apply Lemma~\ref{lem:4.10} with $Y := C$, using the identification $\mathbb{B}^{n-1} = \mathbb{B}^{u} \times \mathbb{B}^{\bar{u}}$. By Lemma~\ref{lem:4.10}(1) and (2), the set $(Q \diamond \Gamma) \cap (C \times \mathbb{B}) = C \diamond \Gamma$ has a lamination over $C$ and is nowhere dense in $C \times \mathbb{B}$. By Lemma~\ref{lem:4.10}(3), the set $(C \times \mathbb{B}) \setminus (C \diamond \Gamma)$ is the union of the pairwise disjoint bands $C \diamond V$ over $C$, with $V$ a complementary band of $\Gamma$ over $W$. Each leaf of $C \diamond \Gamma$ projects onto $C$, since it is the graph of a map on $C$, and each band $C \diamond V$ projects onto $C$, since its boundary functions satisfy $\ell < r$. Hence the projections of $Q \diamond \Gamma$ and $(Q \times \mathbb{B}) \setminus (Q \diamond \Gamma)$ are unions of cells of $Q$. Both sets are definable, and $(Q \times \mathbb{B}) \setminus (Q \diamond \Gamma)$ is nonempty, since $C \diamond \Gamma$ is nowhere dense in $C \times \mathbb{B}$. If $w = (1, \dots, 1)$, then by Lemma~\ref{lem:6.2}(2) and (4) the cells of $Q$ are pairwise disjoint open sets covering $Q$. For every cell $C$ of $Q$, the closure of $Q \diamond \Gamma$ intersects the open set $C \times \mathbb{B}$ inside the closure of $C \diamond \Gamma$, which is nowhere dense in $C \times \mathbb{B}$. So $Q \diamond \Gamma$ is nowhere dense in the open set $Q \times \mathbb{B}$, and hence in $\mathbb{B}^{n}$. Thus $(Q \times \mathbb{B}) \setminus (Q \diamond \Gamma)$ is a grid over $Q$ of type $(w, 1)$, and $Q \diamond \Gamma$, if it is nonempty, is a grid over $Q$ of type $(w, 0)$.
\end{proof}

Lemma~\ref{lem:6.5} is the laminated form of the step in o-minimal cell decomposition \cite{vdD98} that builds graphs and bands of finitely many boundary functions over a cell. Here the boundary functions over the cells of $Q$, which are in general not definable, are the leaves of $\Gamma$, a single definable set for all of them.

\subsection{The decomposition theorems}\label{sec:6.2} 
We now prove the decomposition theorems, first for Boolean combinations of $D_{\Sigma}$ sets, by induction on $n$ (Theorem~\ref{thm:6.6}), and then for the levels $\operatorname{Bool}(\Sigma_{k})$ of the projective hierarchy, by induction on $k$ (Theorem~\ref{thm:6.7}). By Lemma~\ref{lem:2.11}, the latter covers all sets definable in $\mathcal{R}^{\circ}$.

\begin{theorem}[{decomposition for Boolean combinations of $D_{\Sigma}$ sets}]\label{thm:6.6} For every $n \in \mathbb{N}$ the following statements hold:

\begin{itemize}[leftmargin=*,labelindent=0pt,align=left]
\item[\upshape (GD)$_{n}$] Every finite family $\mathcal{A}$ of subsets of $\mathbb{B}^{n}$ in $\operatorname{Bool}(D_{\Sigma})$ is compatible with a cylindrical grid decomposition of $\mathbb{B}^{n}$ in $\operatorname{Bool}(D_{\Sigma})$.
\item[\upshape (Dim)$_{n}$] Let $P \subseteq \mathbb{B}^{n}$ be a grid in $\operatorname{Bool}(D_{\Sigma})$ of dimension $d$, and let $u \in \{0,1\}^{n}$ with $|u| > d$. Then $\pi_{u}(P)$ is nowhere dense in $\mathbb{B}^{u}$.
\item[\upshape (Prep)$_{n}$] For every finite family $\mathcal{A}$ of subsets of $\mathbb{B}^{n}$ in $\operatorname{Bool}(D_{\Sigma})$ there is a cylindrical grid decomposition of $\mathbb{B}^{n}$ in $\operatorname{Bool}(D_{\Sigma})$ such that every member of $\mathcal{A}$ is a union of cells of it.
\end{itemize}
\end{theorem}

\begin{proof} The structure of the proof follows the proof of the cell decomposition theorem in \cite[Chapter 3]{vdD98} and its adaptation to d-minimal structures in \cite{FH}. We prove the three statements by simultaneous induction on $n$. For $n = 0$, all three statements are trivial. Let $n \ge 1$, and suppose that $(\mathrm{GD})_{n-1}$ and $(\mathrm{Dim})_{n-1}$ hold. We prove $(\mathrm{Prep})_{n}$, $(\mathrm{GD})_{n}$ and $(\mathrm{Dim})_{n}$ in this order.

We first prove $(\mathrm{Prep})_{n}$. Let $\mathcal{A} = \{A_{1}, \dots, A_{r}\}$ be a finite family of subsets of $\mathbb{B}^{n}$ in $\operatorname{Bool}(D_{\Sigma})$. The proof has three steps. First, we attach to every grid $P \subseteq \mathbb{B}^{n-1}$ in $\operatorname{Bool}(D_{\Sigma})$ a closed nowhere dense set $E_{P}$ in the base of $P$ and a lamination $\Gamma_{P}$ that controls the sets $A_{i}$ over the part of $P$ outside $E_{P}$. Second, we show that $\mathbb{B}^{n-1}$ has a cylindrical grid decomposition each of whose grids lies in one of these parts. Third, we build the decomposition of $\mathbb{B}^{n}$ with Lemma~\ref{lem:6.5}.

\emph{Step 1: good parts.} Let $P \subseteq \mathbb{B}^{n-1}$ be a grid in $\operatorname{Bool}(D_{\Sigma})$ of type $w$ and dimension $d$, and let $q_{1} < \cdots < q_{k}$ be the indices $q \in \{1, \dots, n - 1\}$ with $w_{q} = 0$. For every such $q$, let $e_{q} \in \{0,1\}^{n-1}$ be the $q$-th unit vector, and set
\[
Z_{P,q} := \operatorname{cl} \pi_{w + e_q}(P).
\]
Since $|w + e_{q}| = d + 1$, the projection $\pi_{w+e_{q}}(P)$ is nowhere dense in $\mathbb{B}^{w+e_{q}}$ by $(\mathrm{Dim})_{n-1}$. Hence $Z_{P,q}$ is a definable closed nowhere dense subset of $\mathbb{B}^{w+e_{q}}$. Each $Z_{P,q}$ has the single fiber coordinate $q$ over $\mathbb{B}^{w}$. Set $E_{0} := E_{\mathrm{lam}}(Z_{P,q_{1}}) \cup \cdots \cup E_{\mathrm{lam}}(Z_{P,q_{k}})$, a definable closed nowhere dense set by Lemma~\ref{lem:3.6}(3). By Theorem~\ref{thm:4.7}, each $Z_{P,q}$ is laminated over $\mathbb{B}^{w} \setminus E_{\mathrm{lam}}(Z_{P,q})$, and hence, by Lemma~\ref{lem:4.2}(2), over $\mathbb{B}^{w} \setminus E_{0}$. By Lemma~\ref{lem:4.9}(1), applied $k - 1$ times, the fiber product over $\mathbb{B}^{w}$
\[
K_P := Z_{P,q_1} \diamond Z_{P,q_2} \diamond \cdots \diamond Z_{P,q_k}
\]
is therefore laminated over $\mathbb{B}^{w} \setminus E_{0}$. Since the fiber coordinates $q_{1}, \dots, q_{k}$ of the factors are the coordinates $j$ with $w_{j} = 0$, it is a closed definable subset of $\mathbb{B}^{n-1}$. It contains $P$, since $\pi_{w+e_{q}}(P) \subseteq Z_{P,q}$ for every $q \in \{1, \dots, n - 1\}$ with $w_{q} = 0$. For $d = n - 1$ the fiber product has no factors and $K_{P} = \mathbb{B}^{n-1}$, and for $d = 0$ the base $\mathbb{B}^{w}$ is a point. We apply Corollary~\ref{cor:5.3} over the base $\mathbb{B}^{w}$ to $K_{P}$ with this $E_{0}$ and to $A_{1}, \dots, A_{r}$, using the identification $\mathbb{B}^{n} = \mathbb{B}^{w} \times \mathbb{B}^{\bar{w}} \times \mathbb{B}$. It gives a definable closed nowhere dense set $E_{P} \subseteq \mathbb{B}^{w}$ with $E_{P} \supseteq E_{0}$ and a closed definable set $\Gamma_{P} \subseteq \mathbb{B}^{w} \times \mathbb{B}$, laminated over $\mathbb{B}^{w} \setminus E_{P}$, with the following property. For every $i \in \{1, \dots, r\}$ and every connected subset $Y$ of a leaf of $K_{P}$ over a connected component of $\mathbb{B}^{w} \setminus E_{P}$, the set $A_{i} \cap (Y \times \mathbb{B})$ is a union of leaves and complementary bands of $Y \diamond \Gamma_{P}$. For every grid $P \subseteq \mathbb{B}^{n-1}$ in $\operatorname{Bool}(D_{\Sigma})$ we fix such sets $E_{P}$ and $\Gamma_{P}$. We call $Y_{P} := P \setminus \pi_{w}^{-1}(E_{P})$ the \emph{good part} and $P \cap \pi_{w}^{-1}(E_{P})$ the \emph{bad part} of $P$. Both lie in $\operatorname{Bool}(D_{\Sigma})$, since $P$ does and $\pi_{w}^{-1}(E_{P})$ is closed and definable. Since $E_{P}$ has empty interior, every grid contained in the bad part of $P$ has dimension at most $d - 1$ by Lemma~\ref{lem:6.4}.

\emph{Step 2: grids inside good parts.} We show by induction on $t \in \{0, \dots, n\}$ that there is a cylindrical grid decomposition $\mathcal{Q}^{t}$ of $\mathbb{B}^{n-1}$ in $\operatorname{Bool}(D_{\Sigma})$ such that every grid of $\mathcal{Q}^{t}$ of dimension at least $n - t$ lies in the good part of some grid in $\operatorname{Bool}(D_{\Sigma})$. Every grid in $\mathbb{B}^{n-1}$ has dimension at most $n - 1$. So for $t = 0$ this is no condition, and we let $\mathcal{Q}^{0}$ be the cylindrical grid decomposition $(\{\mathbb{B}^{0}\}, \{\mathbb{B}\}, \dots, \{\mathbb{B}^{n-1}\})$. Let $t \in \{0, \dots, n - 1\}$, and let $\mathcal{Q}^{t}$ be such a decomposition. By $(\mathrm{GD})_{n-1}$ there is a cylindrical grid decomposition $\mathcal{Q}^{t+1}$ of $\mathbb{B}^{n-1}$ in $\operatorname{Bool}(D_{\Sigma})$ that is compatible with every grid of $\mathcal{Q}^{t}$ lying in a good part, and with the good part and the bad part of every other grid of $\mathcal{Q}^{t}$. These sets partition $\mathbb{B}^{n-1}$, so every grid $Q$ of $\mathcal{Q}^{t+1}$ lies in one of them. If $Q$ lies in a grid of $\mathcal{Q}^{t}$ that lies in a good part, or in a good part itself, then $Q$ lies in a good part. Otherwise $Q$ lies in the bad part of a grid $P$ of $\mathcal{Q}^{t}$ that does not lie in a good part. Then $P$ has dimension at most $n - t - 1$ by the induction hypothesis, and $Q$ has dimension at most $n - t - 2$ by Step 1. Thus every grid of $\mathcal{Q}^{t+1}$ of dimension at least $n - t - 1$ lies in a good part. Set $\mathcal{Q} := \mathcal{Q}^{n}$. Then every grid of $\mathcal{Q}$ lies in a good part.

\emph{Step 3: the decomposition.} Let $\mathcal{Q}$ be the decomposition of $\mathbb{B}^{n-1}$ given by Step 2, and let $Q$ be a grid of $\mathcal{Q}$. By Step 2, there is a grid $P \subseteq \mathbb{B}^{n-1}$ in $\operatorname{Bool}(D_{\Sigma})$ such that $Q$ is contained in the good part $Y_{P}$. Let $w$ be the type of $P$, and set $\Gamma_{Q} := \Gamma_{P}$. Then $\pi_{w}(Q) \subseteq \mathbb{B}^{w} \setminus E_{P}$. By Lemma~\ref{lem:6.5}, applied with $u := w, U := \mathbb{B}^{w} \setminus E_{P}$ and $\Gamma := \Gamma_{P}$, the set $(Q \times \mathbb{B}) \setminus (Q \diamond \Gamma_{Q})$ and, if it is nonempty, the set $Q \diamond \Gamma_{Q}$ are grids over $Q$. Let $\mathcal{Q} = (\mathcal{Q}_{0}, \dots, \mathcal{Q}_{n-1})$, and set $\mathcal{D} := (\mathcal{Q}_{0}, \dots, \mathcal{Q}_{n-1}, \mathcal{D}_{n})$, where
\[
\mathcal{D}_n := \{(Q \times \mathbb{B}) \setminus (Q \diamond \Gamma_Q) : Q \in \mathcal{Q}_{n-1}\} \cup \{Q \diamond \Gamma_Q : Q \in \mathcal{Q}_{n-1},\ Q \diamond \Gamma_Q \neq \emptyset\}.
\]
The sets $Q \times \mathbb{B}$ with $Q \in \mathcal{Q}_{n-1}$ partition $\mathbb{B}^{n}$, so $\mathcal{D}_{n}$ is a partition of $\mathbb{B}^{n}$. By Lemma~\ref{lem:6.5}, the sequence $\mathcal{D}$ is therefore a cylindrical grid decomposition of $\mathbb{B}^{n}$. It is in $\operatorname{Bool}(D_{\Sigma})$, since $\mathcal{Q}$ is and every $\Gamma_{Q}$ is closed and definable. Let $C$ be a cell of a grid $Q$ of $\mathcal{Q}$, with $Q \subseteq Y_{P}$ as above. By Lemma~\ref{lem:6.2}(2), the cell $C$ is connected. Since $C \subseteq P \subseteq K_{P}$ and $\pi_{w}(C) \subseteq \mathbb{B}^{w} \setminus E_{P}$, it lies in a leaf of $K_{P}$ over a connected component of $\mathbb{B}^{w} \setminus E_{P}$ by Lemma~\ref{lem:4.2}(1) and (2). By Step 1, applied with $Y := C$, for every $i \in \{1, \dots, r\}$ the set $A_{i} \cap (C \times \mathbb{B})$ is a union of leaves and complementary bands of $C \diamond \Gamma_{Q}$. By the proof of Lemma~\ref{lem:6.5}, these leaves and bands are the cells of $\mathcal{D}$ contained in $C \times \mathbb{B}$. So every $A_{i}$ is a union of cells of $\mathcal{D}$.

Next we prove $(\mathrm{GD})_{n}$. A decomposition that is compatible with the atoms of the Boolean algebra generated by $\mathcal{A}$ is compatible with every member of $\mathcal{A}$. Replacing $\mathcal{A}$ by these atoms $A_{1}, \dots, A_{r}$, we may therefore assume that $\mathcal{A}$ is a partition of $\mathbb{B}^{n}$ into sets in $\operatorname{Bool}(D_{\Sigma})$. Let $\mathcal{D}$ be the decomposition of $\mathbb{B}^{n}$ given by $(\mathrm{Prep})_{n}$. Since every $A_{i}$ is a union of cells of $\mathcal{D}$, for every grid $P$ of $\mathcal{D}$ and every $i \in \{1, \dots, r\}$ the set $A_{i} \cap P$ is empty or a subgrid of $P$. Since the $A_{i}$ partition $\mathbb{B}^{n}$, applying Lemma~\ref{lem:6.3}(1) repeatedly to these subgrids yields a cylindrical grid decomposition of $\mathbb{B}^{n}$ in $\operatorname{Bool}(D_{\Sigma})$ whose grids are the nonempty sets $A_{i} \cap P$. It is compatible with every $A_{i}$.

Finally we prove $(\mathrm{Dim})_{n}$. Let $P \subseteq \mathbb{B}^{n}$ be a grid in $\operatorname{Bool}(D_{\Sigma})$ of dimension $d$, let $u \in \{0,1\}^{n}$ with $|u| > d$, and let $\sigma$ be a permutation of the coordinates that moves the coordinates $j$ with $u_{j} = 1$ to the first $|u|$ places. The set $\sigma(P)$ lies in $\operatorname{Bool}(D_{\Sigma})$ by Lemma~\ref{lem:2.10}(3), and $\pi_{u}(P)$ is its projection to the first $|u|$ coordinates. By $(\mathrm{GD})_{n}$ there is a cylindrical grid decomposition $\mathcal{D}_{\sigma}$ of $\mathbb{B}^{n}$ in $\operatorname{Bool}(D_{\Sigma})$ compatible with $\sigma(P)$. Let $Q \subseteq \sigma(P)$ be a grid of $\mathcal{D}_{\sigma}$, let $k$ be its dimension, and let $C$ be a cell of $Q$. By Lemma~\ref{lem:6.2}(2), the cell $C$ is connected, and the cells of $P$ are the connected components of $P$. Since $\sigma$ is a homeomorphism, $\sigma^{-1}$ maps $C$ into a cell $C_{1}$ of $P$. By Lemma~\ref{lem:6.2}(3), the cells $C$ and $C_{1}$ are homeomorphic to open subsets of $\mathbb{R}^{k}$ and $\mathbb{R}^{d}$, so an open subset of $\mathbb{R}^{k}$ embeds into $\mathbb{R}^{d}$. By invariance of domain, we have $k \le d < |u|$. By Definition~\ref{def:6.1}, the set $\pi_{|u|}(Q)$ lies in a grid of the truncation of $\mathcal{D}_{\sigma}$ to $\mathbb{B}^{|u|}$ whose type consists of the first $|u|$ entries of the type of $Q$. At most $k < |u|$ of these entries are 1, so this grid is not open. Since $\sigma(P)$ is a union of grids $Q$ as above, the set $\pi_{u}(P)$ lies in the union of the grids of this truncation that are not open. By Lemma~\ref{lem:6.2}(5), this union is nowhere dense, and hence so is $\pi_{u}(P)$.
\end{proof}

Iterating Theorem~\ref{thm:6.6} along the classes $\operatorname{Bool}(\Sigma_{k})$ gives the decomposition for all sets definable in the open core.

\begin{theorem}[{cylindrical grid decomposition}]\label{thm:6.7} Let $k, n \in \mathbb{N}$ with $k \ge 1$, and let $\mathcal{A}$ be a finite family of subsets of $\mathbb{B}^{n}$ in $\operatorname{Bool}(\Sigma_{k})$. Then there is a cylindrical grid decomposition of $\mathbb{B}^{n}$ in $\operatorname{Bool}(\Sigma_{k})$ that is compatible with every $A \in \mathcal{A}$.
\end{theorem}

\begin{proof} We use induction on $k$. For $k = 1$ this is $(\mathrm{GD})_{n}$ of Theorem~\ref{thm:6.6}. Now suppose that the theorem holds for $k$ and every $n$, and let $\mathcal{A}$ be a finite family of subsets of $\mathbb{B}^{n}$ in $\operatorname{Bool}(\Sigma_{k+1})$. Since $\mathcal{A}$ is finite, there are $S_{1}, \dots, S_{q} \in \Sigma_{k+1}$ such that every $A \in \mathcal{A}$ is a Boolean combination of $S_{1}, \dots, S_{q}$. Since every $A \in \mathcal{A}$ is a subset of $\mathbb{B}^{n}$, it is also a Boolean combination, relative to $\mathbb{B}^{n}$, of the sets $S_{i} \cap \mathbb{B}^{n}$, which lie in $\Sigma_{k+1}$ by Lemma~\ref{lem:2.10}(2). Replacing every $S_{i}$ by $S_{i} \cap \mathbb{B}^{n}$, we may therefore assume that $S_{1}, \dots, S_{q} \subseteq \mathbb{B}^{n}$. By Corollary~\ref{cor:2.14}, for every $i \in \{1, \dots, q\}$ there is $B_{i} \in \operatorname{Bool}(\Sigma_{k})$ with $B_{i} \subseteq \mathbb{B}^{n+1}$ and $S_{i} = \pi_{n}(B_{i})$. By the induction hypothesis there is a cylindrical grid decomposition of $\mathbb{B}^{n+1}$ in $\operatorname{Bool}(\Sigma_{k})$ compatible with every $B_{i}$. Let $\mathcal{Q}$ be its truncation to $\mathbb{B}^{n}$. By Lemma~\ref{lem:6.2}(1), each $S_{i}$ is a union of cells of grids of $\mathcal{Q}$. Hence, for every grid $P$ of $\mathcal{Q}$ and every $i \in \{1, \dots, q\}$, the set $P \cap S_{i}$ is empty or a subgrid of $P$. Applying Lemma~\ref{lem:6.3}(1) repeatedly to these subgrids, we refine $\mathcal{Q}$ to a cylindrical grid decomposition $\mathcal{D}$ of $\mathbb{B}^{n}$ compatible with every $S_{i}$. Its grids are Boolean combinations of grids of $\mathcal{Q}$ and of the sets $S_{i}$, and its truncation to $\mathbb{B}^{n-1}$ is that of $\mathcal{Q}$. Thus $\mathcal{D}$ is in $\operatorname{Bool}(\Sigma_{k+1})$. Every $A \in \mathcal{A}$, being a Boolean combination of the $S_{i}$, is a union of grids of $\mathcal{D}$.
\end{proof}

We now prove the main results.

\begin{proof}[Proof of Theorem B] By Lemma~\ref{lem:2.11}, the members of the family lie in $\operatorname{Bool}(\Sigma_{k})$ for some $k$. By Theorem~\ref{thm:6.7}, they are compatible with a cylindrical grid decomposition of $\mathbb{B}^{n}$ in $\operatorname{Bool}(\Sigma_{k})$. Such a decomposition is definable in $\mathcal{R}^{\circ}$, since every set in $\operatorname{Bool}(\Sigma_{k})$ is.
\end{proof}

\begin{corollary}\label{cor:6.8} Let $\mathcal{R}$ be an expansion of the real field that does not define $\mathbb{Z}$, and let $A \subseteq \mathbb{R}^{n}$ be definable in $\mathcal{R}^{\circ}$. Then there is a closed nowhere dense set $E \subseteq \mathbb{R}^{n}$ definable in $\mathcal{R}^{\circ}$ such that $A \setminus E$ is open. In particular, $A$ is a union of an open set and a nowhere dense set, $\operatorname{bd}(A)$ is nowhere dense, and $A$ has interior or $\operatorname{cl}(A)$ is nowhere dense.
\end{corollary}

\begin{proof} Applying Theorem B and Lemma~\ref{lem:6.3}(2) to $H_{n}(A)$, and pulling back along the homeomorphism $H_{n}$, we obtain such a set $E$. Then $A$ is the union of the open set $A \setminus E$ and the nowhere dense set $A \cap E$, and $\operatorname{bd}(A) \subseteq \operatorname{bd}(A \setminus E) \cup E$ is nowhere dense. If $A$ has empty interior, then $A \subseteq E$, so that $\operatorname{cl}(A) \subseteq E$ is nowhere dense.
\end{proof}

\begin{proof}[Proof of Theorem A] This is the case $n = 1$ of Corollary~\ref{cor:6.8}.
\end{proof}

By \cite{DM01}, Theorem A also shows that every expansion of the real field by constructible sets that does not define $\mathbb{Z}$ is noiseless, and that for every set $X \subseteq \mathbb{R}^{n}$ such that $(\mathbb{R}, <, +, \cdot, X)$ does not define $\mathbb{Z}$, the closure of $X$ is definable in a noiseless structure. By the Main Lemma of \cite{M05}, the noiselessness of $\mathcal{R}^{\circ}$ already implies that every subset of $\mathbb{R}^{n}$ definable in $\mathcal{R}^{\circ}$ has interior or is nowhere dense. Applied to $A \setminus \operatorname{int}(A)$, this gives Corollary~\ref{cor:6.8} again, with $E := \operatorname{cl}(A \setminus \operatorname{int}(A))$. The Main Lemma of \cite{M05} also provides the fiber lemma, the dimension inequalities and the other basic tameness properties for all sets definable in $\mathcal{R}^{\circ}$.

\begin{lemma}[{fibers of a decomposition}]\label{lem:6.9} Let $\mathcal{D}$ be a cylindrical grid decomposition of $\mathbb{B}^{m+n}$ definable in $\mathcal{R}^{\circ}$, and let $x \in \mathbb{B}^{m}$. For $j \in \{1, \dots, n\}$, let $\mathcal{D}^{x}_{j}$ be the set of fibers $P_{x}$ of the grids $P$ of $\mathcal{D}_{m+j}$ that lie over $x$, where $P_{x}$ gets the type $v$ if $P$ has type $(u, v)$ with $u \in \{0,1\}^{m}$. Then $\mathcal{D}^{x} := (\{\mathbb{B}^{0}\}, \mathcal{D}^{x}_{1}, \dots, \mathcal{D}^{x}_{n})$ is a cylindrical grid decomposition of $\mathbb{B}^{n}$ definable in $\mathcal{R}^{\circ}$. The cells of $\mathcal{D}^{x}$ are the fibers $C_{x}$ of the cells $C$ of $\mathcal{D}$ with $x \in \pi_{m}(C)$. Moreover, for every $A \subseteq \mathbb{B}^{m+n}$ compatible with $\mathcal{D}$, the fiber $A_{x}$ is compatible with $\mathcal{D}^{x}$.
\end{lemma}

\begin{proof} By Lemma~\ref{lem:6.2}(1), for every $j \in \{1, \dots, n\}$ and every grid $P$ of $\mathcal{D}_{m+j}$, the set $\pi_{m}(P)$ is a union of cells of grids of $\mathcal{D}_{m}$. We show by induction on $j \in \{0, \dots, n\}$ that for every grid $P$ of $\mathcal{D}_{m+j}$ lying over $x$, the cells of $P_{x}$ are the sets $C_{x}$ with $C$ a cell of $P$ and $x \in \pi_{m}(C)$, and that these sets are connected. For $j = 0$ there is nothing to show. Let $j \ge 1$, let $P \in \mathcal{D}_{m+j}$ lie over $x$, let $Q_{0} \in \mathcal{D}_{m+j-1}$ be the grid with $\pi_{m+j-1}(P) \subseteq Q_{0}$, and let $C_{0}$ be a cell of $Q_{0}$ with $x \in \pi_{m}(C_{0})$. By the induction hypothesis, $(C_{0})_{x}$ is a connected cell of $(Q_{0})_{x}$. By Definition~\ref{def:6.1}, the set $P \cap (C_{0} \times \mathbb{B})$ is a union of pairwise disjoint bands over $C_{0}$, or it has a lamination $\Phi : C_{0} \times T \to P \cap (C_{0} \times \mathbb{B})$ over $C_{0}$. Restricting to the slice over $x$, the set $P_{x} \cap ((C_{0})_{x} \times \mathbb{B})$ is a union of pairwise disjoint bands over $(C_{0})_{x}$, or it has a lamination over $(C_{0})_{x}$ with transversal $T$. These bands and leaves are connected, and they are the sets $C_{x}$ with $C$ a cell of $P$ lying over $C_{0}$. This completes the induction. Moreover, the fibers over $x$ of the grids of $\mathcal{D}_{m+j}$ lying over $x$ partition $\mathbb{B}^{j}$, since the grids of $\mathcal{D}_{m+j}$ partition $\mathbb{B}^{m+j}$. Hence $\mathcal{D}^{x}$ satisfies the conditions of Definition~\ref{def:6.1} on grids, with the stated types and cells. Its grids are definable in $\mathcal{R}^{\circ}$ with the parameter $x$. It remains to check the nowhere density required in Definition~\ref{def:6.1}. Let $P_{x}$ have type $(1, \dots, 1, 0)$. Then $(Q_{0})_{x}$ is open in $\mathbb{B}^{j-1}$, being a union of iterated bands over the point $x$, and the fibers of $P_{x}$ over the points of $(Q_{0})_{x}$ are homeomorphic to a zero-dimensional space and contain no interval. Thus $P_{x}$ has no interior. Being definable in $\mathcal{R}^{\circ}$, it is nowhere dense by Corollary~\ref{cor:6.8}. Finally, let $A \subseteq \mathbb{B}^{m+n}$ be compatible with $\mathcal{D}$. Then $A_{x}$ is a union of fibers $P_{x}$, and hence compatible with $\mathcal{D}^{x}$.
\end{proof}

\begin{remark}\label{rem:6.10} \leavevmode
\end{remark}

(1) In \cite{FH}, the cells of a grid are definable, so the proof there can treat one cell at a time. Here a cell of positive dimension is built from leaves of laminations and bands over them, and in general it is not definable. Step 1 of the proof of $(\mathrm{Prep})_{n}$ therefore treats all leaves of the laminated set $K_{P} \supseteq P$ at once. Corollary~\ref{cor:5.3} gives a single closed definable set $\Gamma_{P} \subseteq \mathbb{B}^{w} \times \mathbb{B}$ such that, for every leaf $C$ of $K_{P}$ over a connected component of $\mathbb{B}^{w} \setminus E_{P}$, each $A_{i} \cap (C \times \mathbb{B})$ is a union of leaves and complementary bands of $C \diamond \Gamma_{P}$. Thus, for every $x \in \mathbb{B}^{w} \setminus E_{P}$ and every point $y$ of $K_{P}$ over $x$, the fiber of each $A_{i}$ over $y$ is a union of points and gaps of the same closed nowhere dense set $(\Gamma_{P})_{x}$, although there may be uncountably many such points $y$. This uniformity is where the strong Baire category theorem enters. The proof never laminates along a leaf; it only laminates sets with one fiber coordinate (Theorem~\ref{thm:4.7}) and their fiber products (Lemma~\ref{lem:4.9}(1)).

(2) Compared with the grids of \cite[Definitions 3.6, 4.1 and 6.1]{FH}, the transversals $T$ of our grids need not be countable or locally compact, and our grids need not be locally closed. For example, let $\mathcal{C}$ be a Cantor set given by \cite{FKMS10} such that the expansion of the real field by $\mathcal{C}$ does not define $\mathbb{Z}$, and let $L(\mathcal{C})$ be the set of left endpoints of gaps of $\mathcal{C}$. The sets $\mathbb{B} \times \mathcal{C}$ and $\mathbb{B} \times (\mathbb{B} \setminus \mathcal{C})$ are the grids of a cylindrical grid decomposition of $\mathbb{B}^{2}$ definable in the open core of $(\mathbb{R}, <, +, \cdot, \mathcal{C})$, and $\mathbb{B} \times L(\mathcal{C})$ is a subgrid of $\mathbb{B} \times \mathcal{C}$. The transversal $\mathcal{C}$ of $\mathbb{B} \times \mathcal{C}$ is uncountable. The transversal $L(\mathcal{C})$ of $\mathbb{B} \times L(\mathcal{C})$ is a countable space without isolated points, hence not locally compact by the Baire category theorem, and $\mathbb{B} \times L(\mathcal{C})$ is not locally closed. In a d-minimal structure every definable nowhere dense subset of $\mathbb{R}$ is countable, so all transversals are countable there.

\emph{Running example.} Recall the sets $Z = \{(x, y) \in \mathbb{B}^{2} : y - x/2 \in \mathcal{C}\}$ and $\Omega = \{(x, y, z) \in \mathbb{B}^{3} : y - x/2 \in \mathcal{C}, z \in \mathcal{C}, z \le x\}$ from the introduction, and the set $\Theta = \{(x, z) \in \mathbb{B}^{2} : z \in \mathcal{C}, z \le x\}$ from the running example in Section~\ref{sec:5}. We follow the proof of Theorem~\ref{thm:6.6} for $n = 3$ and the family $\{\Omega\}$. Suppose that Step 2 of the proof of $(\mathrm{Prep})_{3}$ gives the following cylindrical grid decomposition $\mathcal{Q}$ of $\mathbb{B}^{2}$. Its partition of $\mathbb{B}$ consists of the grid $P_{g} := \mathbb{B} \setminus \mathcal{C}$ of type (1), whose cells are the gaps of $\mathcal{C}$, and the grid $P_{\mathcal{C}} := \mathcal{C}$ of type (0), whose cells are its points. Its partition of $\mathbb{B}^{2}$ consists of the grids
\[
Q_{10} := Z \cap (P_g \times \mathbb{B}), \quad Q_{11} := (P_g \times \mathbb{B}) \setminus Z, \quad Q_{00} := Z \cap (P_{\mathcal{C}} \times \mathbb{B}), \quad Q_{01} := (P_{\mathcal{C}} \times \mathbb{B}) \setminus Z,
\]
of types $(1, 0)$, $(1, 1)$, $(0, 0)$ and $(0, 1)$. The cells of $Q_{10}$ are the segments of the lines $y = x/2 + t$ over the gaps of $\mathcal{C}$, and those of $Q_{11}$ are the bands between consecutive such segments.

\begin{figure}[b]\centering
\begin{tikzpicture}[line cap=round]
\begin{scope}[shift={(0,0)}]
  \fill[blue!10] (-2.000,-2.000) rectangle (-1.000,2.000);
  \fill[blue!10] (-0.778,-2.000) rectangle (-0.556,2.000);
  \fill[blue!10] (-0.333,-2.000) rectangle (0.333,2.000);
  \fill[blue!10] (0.556,-2.000) rectangle (0.778,2.000);
  \fill[blue!10] (1.000,-2.000) rectangle (2.000,2.000);
  \fill[gray!25] (-1.000,-2.000) rectangle (-0.778,2.000);
  \fill[gray!25] (-0.556,-2.000) rectangle (-0.333,2.000);
  \fill[gray!25] (0.333,-2.000) rectangle (0.556,2.000);
  \fill[gray!25] (0.778,-2.000) rectangle (1.000,2.000);
  \draw[black, line width=0.5pt] (-2.000,-1.000) -- (-1.000,-1.000);
  \draw[black, line width=0.5pt] (-2.000,-0.778) -- (-1.000,-0.778);
  \draw[black, line width=0.5pt] (-2.000,-0.556) -- (-1.000,-0.556);
  \draw[black, line width=0.5pt] (-2.000,-0.333) -- (-1.000,-0.333);
  \draw[black, line width=0.5pt] (-2.000,0.333) -- (-1.000,0.333);
  \draw[black, line width=0.5pt] (-2.000,0.556) -- (-1.000,0.556);
  \draw[black, line width=0.5pt] (-2.000,0.778) -- (-1.000,0.778);
  \draw[black, line width=0.5pt] (-2.000,1.000) -- (-1.000,1.000);
  \draw[black, line width=0.5pt] (-0.778,-1.000) -- (-0.556,-1.000);
  \draw[black, line width=0.5pt] (-0.778,-0.778) -- (-0.556,-0.778);
  \draw[black, line width=0.5pt] (-0.778,-0.556) -- (-0.556,-0.556);
  \draw[black, line width=0.5pt] (-0.778,-0.333) -- (-0.556,-0.333);
  \draw[black, line width=0.5pt] (-0.778,0.333) -- (-0.556,0.333);
  \draw[black, line width=0.5pt] (-0.778,0.556) -- (-0.556,0.556);
  \draw[black, line width=0.5pt] (-0.778,0.778) -- (-0.556,0.778);
  \draw[black, line width=0.5pt] (-0.778,1.000) -- (-0.556,1.000);
  \draw[black, line width=0.5pt] (-0.333,-1.000) -- (0.333,-1.000);
  \draw[black, line width=0.5pt] (-0.333,-0.778) -- (0.333,-0.778);
  \draw[black, line width=0.5pt] (-0.333,-0.556) -- (0.333,-0.556);
  \draw[black, line width=0.5pt] (-0.333,-0.333) -- (0.333,-0.333);
  \draw[black, line width=0.5pt] (-0.333,0.333) -- (0.333,0.333);
  \draw[black, line width=0.5pt] (-0.333,0.556) -- (0.333,0.556);
  \draw[black, line width=0.5pt] (-0.333,0.778) -- (0.333,0.778);
  \draw[black, line width=0.5pt] (-0.333,1.000) -- (0.333,1.000);
  \draw[black, line width=0.5pt] (0.556,-1.000) -- (0.778,-1.000);
  \draw[black, line width=0.5pt] (0.556,-0.778) -- (0.778,-0.778);
  \draw[black, line width=0.5pt] (0.556,-0.556) -- (0.778,-0.556);
  \draw[black, line width=0.5pt] (0.556,-0.333) -- (0.778,-0.333);
  \draw[black, line width=0.5pt] (0.556,0.333) -- (0.778,0.333);
  \draw[black, line width=0.5pt] (0.556,0.556) -- (0.778,0.556);
  \draw[black, line width=0.5pt] (0.556,0.778) -- (0.778,0.778);
  \draw[black, line width=0.5pt] (0.556,1.000) -- (0.778,1.000);
  \draw[black, line width=0.5pt] (1.000,-1.000) -- (2.000,-1.000);
  \draw[black, line width=0.5pt] (1.000,-0.778) -- (2.000,-0.778);
  \draw[black, line width=0.5pt] (1.000,-0.556) -- (2.000,-0.556);
  \draw[black, line width=0.5pt] (1.000,-0.333) -- (2.000,-0.333);
  \draw[black, line width=0.5pt] (1.000,0.333) -- (2.000,0.333);
  \draw[black, line width=0.5pt] (1.000,0.556) -- (2.000,0.556);
  \draw[black, line width=0.5pt] (1.000,0.778) -- (2.000,0.778);
  \draw[black, line width=0.5pt] (1.000,1.000) -- (2.000,1.000);
  \draw[gray!70] (-2.0,-2.0) rectangle (2.0,2.0);
  \draw[dashed, red!70!black] (-2.0,-2.0) -- (2.0,2.0);
  \draw[line width=2pt] (-1.000,-2.120) -- (-0.778,-2.120);
  \draw[line width=2pt] (-0.556,-2.120) -- (-0.333,-2.120);
  \draw[line width=2pt] (0.333,-2.120) -- (0.556,-2.120);
  \draw[line width=2pt] (0.778,-2.120) -- (1.000,-2.120);
  \node[anchor=north] at (0,-2.200) {\scriptsize $x$};
  \node[anchor=east] at (-2.050,0) {\scriptsize $z$};
  \node[anchor=south east, red!70!black] at (2.000,2.000) {\scriptsize $z = x$};
  \node[anchor=south] at (0,2.300) {\small after Lemma 6.5};
\end{scope}
\begin{scope}[shift={(5.4,0)}]
  \fill[blue!10] (-2.000,-2.000) rectangle (-1.000,2.000);
  \fill[blue!10] (-0.778,-2.000) rectangle (-0.556,2.000);
  \fill[blue!10] (-0.333,-2.000) rectangle (0.333,2.000);
  \fill[blue!10] (0.556,-2.000) rectangle (0.778,2.000);
  \fill[blue!10] (1.000,-2.000) rectangle (2.000,2.000);
  \fill[gray!25] (-1.000,-2.000) rectangle (-0.778,2.000);
  \fill[gray!25] (-0.556,-2.000) rectangle (-0.333,2.000);
  \fill[gray!25] (0.333,-2.000) rectangle (0.556,2.000);
  \fill[gray!25] (0.778,-2.000) rectangle (1.000,2.000);
  \draw[gray!70, line width=0.5pt, dash pattern=on 2pt off 1.2pt] (-2.000,-1.000) -- (-1.000,-1.000);
  \draw[gray!70, line width=0.5pt, dash pattern=on 2pt off 1.2pt] (-2.000,-0.778) -- (-1.000,-0.778);
  \draw[gray!70, line width=0.5pt, dash pattern=on 2pt off 1.2pt] (-2.000,-0.556) -- (-1.000,-0.556);
  \draw[gray!70, line width=0.5pt, dash pattern=on 2pt off 1.2pt] (-2.000,-0.333) -- (-1.000,-0.333);
  \draw[gray!70, line width=0.5pt, dash pattern=on 2pt off 1.2pt] (-2.000,0.333) -- (-1.000,0.333);
  \draw[gray!70, line width=0.5pt, dash pattern=on 2pt off 1.2pt] (-2.000,0.556) -- (-1.000,0.556);
  \draw[gray!70, line width=0.5pt, dash pattern=on 2pt off 1.2pt] (-2.000,0.778) -- (-1.000,0.778);
  \draw[gray!70, line width=0.5pt, dash pattern=on 2pt off 1.2pt] (-2.000,1.000) -- (-1.000,1.000);
  \draw[black, line width=1.3pt] (-0.778,-1.000) -- (-0.556,-1.000);
  \draw[black, line width=1.3pt] (-0.778,-0.778) -- (-0.556,-0.778);
  \draw[gray!70, line width=0.5pt, dash pattern=on 2pt off 1.2pt] (-0.778,-0.556) -- (-0.556,-0.556);
  \draw[gray!70, line width=0.5pt, dash pattern=on 2pt off 1.2pt] (-0.778,-0.333) -- (-0.556,-0.333);
  \draw[gray!70, line width=0.5pt, dash pattern=on 2pt off 1.2pt] (-0.778,0.333) -- (-0.556,0.333);
  \draw[gray!70, line width=0.5pt, dash pattern=on 2pt off 1.2pt] (-0.778,0.556) -- (-0.556,0.556);
  \draw[gray!70, line width=0.5pt, dash pattern=on 2pt off 1.2pt] (-0.778,0.778) -- (-0.556,0.778);
  \draw[gray!70, line width=0.5pt, dash pattern=on 2pt off 1.2pt] (-0.778,1.000) -- (-0.556,1.000);
  \draw[black, line width=1.3pt] (-0.333,-1.000) -- (0.333,-1.000);
  \draw[black, line width=1.3pt] (-0.333,-0.778) -- (0.333,-0.778);
  \draw[black, line width=1.3pt] (-0.333,-0.556) -- (0.333,-0.556);
  \draw[black, line width=1.3pt] (-0.333,-0.333) -- (0.333,-0.333);
  \draw[gray!70, line width=0.5pt, dash pattern=on 2pt off 1.2pt] (-0.333,0.333) -- (0.333,0.333);
  \draw[gray!70, line width=0.5pt, dash pattern=on 2pt off 1.2pt] (-0.333,0.556) -- (0.333,0.556);
  \draw[gray!70, line width=0.5pt, dash pattern=on 2pt off 1.2pt] (-0.333,0.778) -- (0.333,0.778);
  \draw[gray!70, line width=0.5pt, dash pattern=on 2pt off 1.2pt] (-0.333,1.000) -- (0.333,1.000);
  \draw[black, line width=1.3pt] (0.556,-1.000) -- (0.778,-1.000);
  \draw[black, line width=1.3pt] (0.556,-0.778) -- (0.778,-0.778);
  \draw[black, line width=1.3pt] (0.556,-0.556) -- (0.778,-0.556);
  \draw[black, line width=1.3pt] (0.556,-0.333) -- (0.778,-0.333);
  \draw[black, line width=1.3pt] (0.556,0.333) -- (0.778,0.333);
  \draw[black, line width=1.3pt] (0.556,0.556) -- (0.778,0.556);
  \draw[gray!70, line width=0.5pt, dash pattern=on 2pt off 1.2pt] (0.556,0.778) -- (0.778,0.778);
  \draw[gray!70, line width=0.5pt, dash pattern=on 2pt off 1.2pt] (0.556,1.000) -- (0.778,1.000);
  \draw[black, line width=1.3pt] (1.000,-1.000) -- (2.000,-1.000);
  \draw[black, line width=1.3pt] (1.000,-0.778) -- (2.000,-0.778);
  \draw[black, line width=1.3pt] (1.000,-0.556) -- (2.000,-0.556);
  \draw[black, line width=1.3pt] (1.000,-0.333) -- (2.000,-0.333);
  \draw[black, line width=1.3pt] (1.000,0.333) -- (2.000,0.333);
  \draw[black, line width=1.3pt] (1.000,0.556) -- (2.000,0.556);
  \draw[black, line width=1.3pt] (1.000,0.778) -- (2.000,0.778);
  \draw[black, line width=1.3pt] (1.000,1.000) -- (2.000,1.000);
  \draw[gray!70] (-2.0,-2.0) rectangle (2.0,2.0);
  \draw[dashed, red!70!black] (-2.0,-2.0) -- (2.0,2.0);
  \draw[line width=2pt] (-1.000,-2.120) -- (-0.778,-2.120);
  \draw[line width=2pt] (-0.556,-2.120) -- (-0.333,-2.120);
  \draw[line width=2pt] (0.333,-2.120) -- (0.556,-2.120);
  \draw[line width=2pt] (0.778,-2.120) -- (1.000,-2.120);
  \node[anchor=north] at (0,-2.200) {\scriptsize $x$};
  \node[anchor=east] at (-2.050,0) {\scriptsize $z$};
  \node[anchor=south east, red!70!black] at (2.000,2.000) {\scriptsize $z = x$};
  \node[anchor=south] at (0,2.300) {\small after Lemma 6.3(1)};
\end{scope}
  \begin{scope}[shift={(-2,-3.0)}]
    \fill[blue!10] (0,0) rectangle (0.5,0.25); \draw[gray!60] (0,0) rectangle (0.5,0.25); \node[anchor=west] at (0.55,0.125) {\scriptsize complementary bands, type $(1,0,1)$};
    \draw[black, line width=0.5pt] (0,-0.35) -- (0.5,-0.35); \node[anchor=west] at (0.55,-0.35) {\scriptsize leaves of $C \diamond (\mathbb{B} \times \mathcal{C})$, type $(1,0,0)$};
    \draw[black, line width=1.3pt] (6.4,0.125) -- (6.9,0.125); \node[anchor=west] at (6.95,0.125) {\scriptsize leaves in $\Omega$};
    \draw[gray!70, line width=0.5pt, dash pattern=on 2pt off 1.2pt] (6.4,-0.35) -- (6.9,-0.35); \node[anchor=west] at (6.95,-0.35) {\scriptsize leaves not in $\Omega$};
    \fill[gray!25] (0,-0.85) rectangle (0.5,-0.6); \node[anchor=west] at (0.55,-0.72) {\scriptsize over $\mathcal{C}$ (grids over $Q_{00}$, drawn schematically)};
  \end{scope}
\end{tikzpicture}
\caption{The running example in Section~6 along a leaf of $Z$, in the coordinates $(x, z)$, with the points of $\mathcal{C}$ marked on the $x$-axis. Left: after Lemma~6.5, the part of the sheet over each gap of $\mathcal{C}$ is cut into the leaves of $C \diamond (\mathbb{B} \times \mathcal{C})$ and the complementary bands. Over the gaps, the set $\Omega$ consists of the leaves below the diagonal $z = x$. Right: the refinement of Lemma~6.3(1) separates the leaves in $\Omega$ from the others, so that $\Omega$ becomes a union of grids.}\label{fig-stages}
\end{figure}
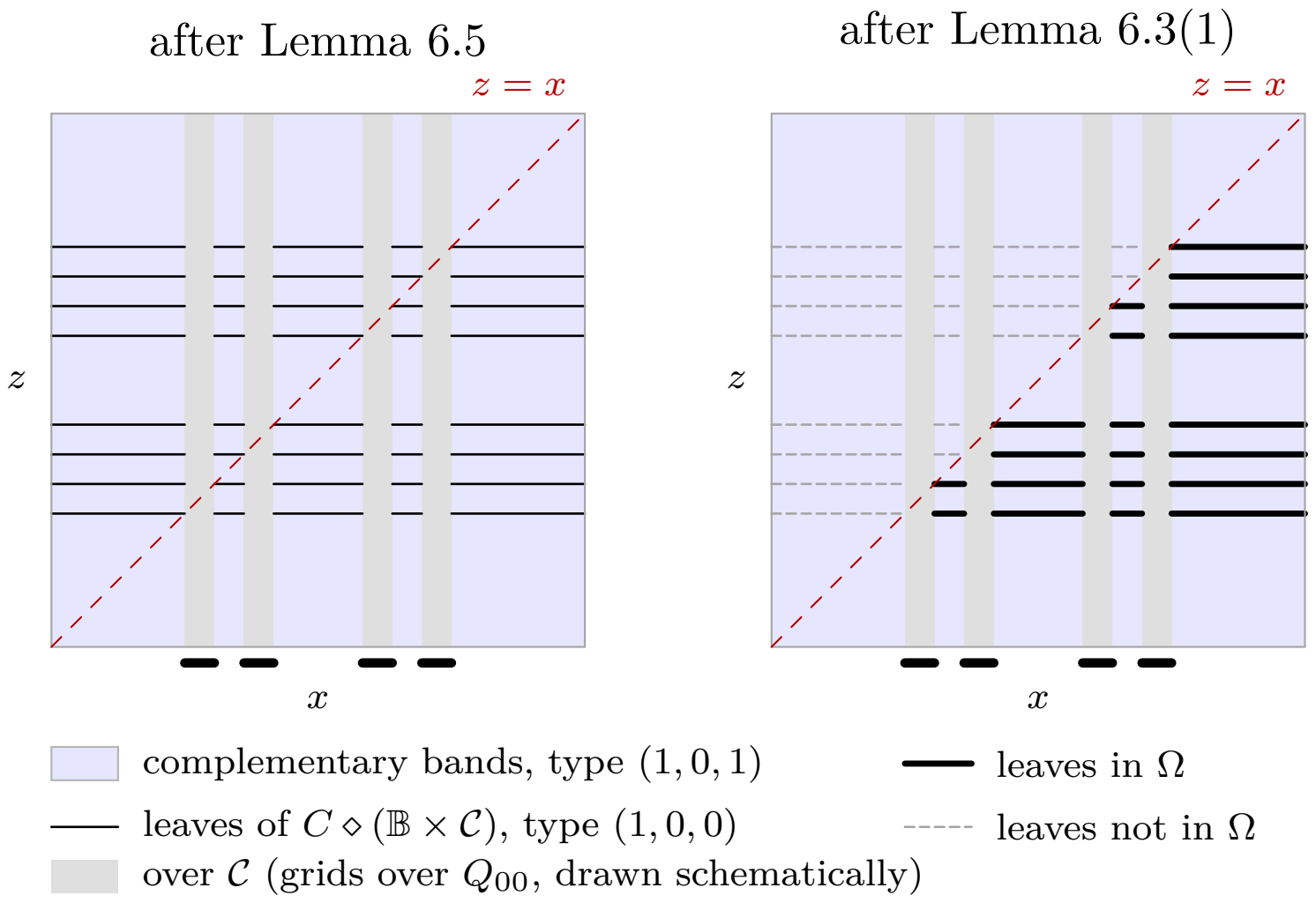

The first stage is Lemma~\ref{lem:6.5}. Over the $x$-axis, that is, with $u := (1, 0)$, take $\Gamma_{Q} := \mathbb{B} \times \mathcal{C}$ for $Q \in \{Q_{10}, Q_{00}\}$ and $\Gamma_{Q} := \emptyset$ for $Q \in \{Q_{11}, Q_{01}\}$. Over $Q_{10}$ the set $\Theta$ of the running example in Section~\ref{sec:5} would also do, and with it $\Omega \cap (Q_{10} \times \mathbb{B}) = Q_{10} \diamond \Theta$ would already be a grid after the first stage. We take the coarser set $\mathbb{B} \times \mathcal{C}$, which Corollary~\ref{cor:5.3} equally allows, so that the second stage is visible. Then $Q \diamond \Gamma_{Q} = Q \times \mathcal{C}$, and Lemma~\ref{lem:6.5} extends $\mathcal{Q}$ to a cylindrical grid decomposition $\mathcal{D}$ of $\mathbb{B}^{3}$ whose partition of $\mathbb{B}^{3}$ consists of the grids $Q_{10} \times \mathcal{C}$ and $Q_{00} \times \mathcal{C}$ of types (1, 0, 0) and (0, 0, 0), the grids $Q_{10} \times (\mathbb{B} \setminus \mathcal{C})$ and $Q_{00} \times (\mathbb{B} \setminus \mathcal{C})$ of types (1, 0, 1) and (0, 0, 1), and the grids $Q_{11} \times \mathbb{B}$ and $Q_{01} \times \mathbb{B}$ of types (1, 1, 1) and (0, 1, 1). The set $\Omega$ is a union of cells of $\mathcal{D}$, as $(\mathrm{Prep})_{3}$ asserts. Indeed, let $C$ be a cell of $Q_{10}$ lying over a gap $(\ell, r)$ of $\mathcal{C}$. Then $\Omega \cap (C \times \mathbb{B}) = C \times (\mathcal{C} \cap (-\infty, \ell])$, a union of leaves of $C \diamond \Gamma_{Q_{10}} = C \times \mathcal{C}$. Similarly, over a point $(x, y)$ of $Q_{00}$ the fiber of $\Omega$ is $\mathcal{C} \cap (-\infty, x$], a union of leaves of $\{(x, y)\} \times \mathcal{C}$.

The second stage is the refinement in the proof of $(\mathrm{GD})_{3}$. The set $\Omega$ is not yet a union of grids of $\mathcal{D}$, since it intersects the grids $Q_{10} \times \mathcal{C}$ and $Q_{00} \times \mathcal{C}$ in proper subgrids. Lemma~\ref{lem:6.3}(1) splits $Q_{10} \times \mathcal{C}$ into $\Omega \cap (Q_{10} \times \mathbb{B})$ and $(Q_{10} \times \mathcal{C}) \setminus \Omega$, and $Q_{00} \times \mathcal{C}$ into $\Omega \cap (Q_{00} \times \mathbb{B})$ and $(Q_{00} \times \mathcal{C}) \setminus \Omega$, with the types unchanged. The resulting decomposition is compatible with $\Omega$. Thus $\Omega$ is the union of a grid of type (1, 0, 0), of dimension 1, and a grid of type (0, 0, 0), as stated in the introduction. Figure \ref{fig-stages} shows the two stages along a leaf of $Z$. The decomposition actually produced by the proof of Theorem~\ref{thm:6.6} is in general finer, since its exceptional sets also contain artifacts of the lamination theorem, like those in the running examples of Sections~\ref{sec:3.2} and \ref{sec:4.1}.

\section{Dimension and concluding remarks}\label{sec:7} 
We write ind for the topological (small inductive) dimension, dim for the naive dimension, so that $\dim A$ is the largest $|u|$ with $u \in \{0,1\}^{n}$ such that $\pi_{u}(A)$ has interior, and Dim for the Assouad dimension, as in \cite{HM20}. By \cite[1.2 and 4.3]{HM20}, for bounded sets the upper Minkowski dimension lies between dim and Dim.

\begin{lemma}[{dimension of unions of grids}]\label{lem:7.1} Let $\mathcal{D}$ be a cylindrical grid decomposition of $\mathbb{B}^{n}$ definable in $\mathcal{R}^{\circ}$, and let $X$ be a nonempty union of grids of $\mathcal{D}$. Then
\[
\dim X = \max\{|w_P| : P \in \mathcal{D}_n,\ P \subseteq X\},
\]
where $w_{P}$ denotes the type of $P$.
\end{lemma}

\begin{proof} Let $P$ be a grid of $\mathcal{D}$ of type $w$. By Lemma~\ref{lem:6.2}(3), the projection $\pi_{w}$ maps every cell of $P$ homeomorphically onto an open subset of $\mathbb{B}^{w}$, so $\pi_{w}(P)$ has interior. The proof of $(\mathrm{Dim})_{n}$ in Theorem~\ref{thm:6.6}, with Theorem B in place of $(\mathrm{GD})_{n}$, shows that $\pi_{u}(P)$ is nowhere dense for every $u \in \{0,1\}^{n}$ with $|u| > |w|$. So $\dim P = |w|$. Since $X$ is a finite union of grids, and a finite union of nowhere dense sets is nowhere dense, the formula follows.
\end{proof}

In this notation, Theorem C says that $\operatorname{ind} A = \dim A = \operatorname{Dim} A$ for every set $A \subseteq \mathbb{R}^{n}$ definable in $\mathcal{R}^{\circ}$. This answers the question of Hieronymi and Miller \cite[Section 5]{HM20} whether ind = dim = Dim on all sets definable in the open core of an expansion of the real field that does not define $\mathbb{Z}$. Consequently the dimension theory of $D_{\Sigma}$ sets in structures that do not define $\mathbb{Z}$, developed in \cite{FHW17}, holds for all sets definable in $\mathcal{R}^{\circ}$. In particular, for $A, B \subseteq \mathbb{R}^{n}$ and $X \subseteq \mathbb{R}^{m} \times \mathbb{R}^{n}$ definable in $\mathcal{R}^{\circ}$, we have $\operatorname{ind} A = n$ if and only if $A$ has interior, $\operatorname{ind}(A \cup B) = \max(\operatorname{ind} A, \operatorname{ind} B)$ by Corollary~\ref{cor:6.8}, and, by \cite[2.2]{HM20}, for every $k \in \mathbb{N}$ the set $\{x \in \mathbb{R}^{m} : \operatorname{ind} X_{x} \ge k\}$ is definable in $\mathcal{R}^{\circ}$.

\begin{proof}[Proof of Theorem C] The structure $\mathcal{R}^{\circ}$ does not define $\mathbb{Z}$, and hence does not define $\mathbb{N}$. By \cite[Corollary 1.5]{HM20}, applied to $\mathcal{R}^{\circ}$, it therefore suffices to show that $\dim A \le \operatorname{ind} A$ for every set $A \subseteq \mathbb{R}^{n}$ definable in $\mathcal{R}^{\circ}$. The normalization $H_{n}$ of Section~\ref{sec:2.4} is a homeomorphism that commutes with coordinate projections and maps sets definable in $\mathcal{R}^{\circ}$ to sets definable in $\mathcal{R}^{\circ}$, so it preserves ind and dim, and we may assume that $A \subseteq \mathbb{B}^{n}$. By Theorem B, the set $A$ is a union of grids of a cylindrical grid decomposition of $\mathbb{B}^{n}$ definable in $\mathcal{R}^{\circ}$. By Lemma~\ref{lem:7.1}, one of these grids has dimension $\dim A$, and by Lemma~\ref{lem:6.2}(3) its cells are homeomorphic to open subsets of $\mathbb{R}^{\dim A}$. Hence $\dim A \le \operatorname{ind} A$ by monotonicity of the topological dimension.
\end{proof}

\begin{theorem}[{fiber formula}]\label{thm:7.2} Let $\mathcal{R}$ be an expansion of the real field that does not define $\mathbb{Z}$, let $d \in \mathbb{N}$, let $A \subseteq \mathbb{R}^{n}$ be definable in $\mathcal{R}^{\circ}$, and let $f : A \to \mathbb{R}^{m}$ be continuous and definable in $\mathcal{R}^{\circ}$ such that for every $b \in f(A)$ the fiber $f^{-1}(b)$ has topological dimension $d$. Then $\operatorname{ind} A = \operatorname{ind} f(A) + d$.
\end{theorem}

For $D_{\Sigma}$ sets, a fiber formula of this kind is part of the dimension theory of \cite{FHW17}. Our proof is different and goes through Theorem B.

\begin{proof} The set $\{(b, a) : a \in A, b = f(a)\}$ is definable in $\mathcal{R}^{\circ}$, homeomorphic to $A$, projects onto $f(A)$, and has fiber $f^{-1}(b)$ over $b$. Thus by Theorem C, and after normalizing, it suffices to prove $\dim X = \dim \pi_{m}(X) + d$ for a set $X \subseteq \mathbb{B}^{m} \times \mathbb{B}^{n}$ definable in $\mathcal{R}^{\circ}$ whose fibers $X_{x}$ with $x \in \pi_{m}(X)$ all have dimension $d$. By Theorem B, there is a cylindrical grid decomposition $\mathcal{D}$ of $\mathbb{B}^{m+n}$ definable in $\mathcal{R}^{\circ}$ compatible with $X$. Let $\mathcal{D}_{m}$ be its partition of $\mathbb{B}^{m}$. Two facts about $\mathcal{D}$ give the formula.

(a) By Lemma~\ref{lem:7.1},
\[
\dim X = \max\{|w_P| : P \in \mathcal{D}_{m+n},\ P \subseteq X\}.
\]
Moreover, by Lemma~\ref{lem:6.2}(1), the set $\pi_{m}(X)$ is a union of cells of grids of $\mathcal{D}_{m}$. On the one hand, the set $\pi_{m}(X)$ is contained in the union of the grids $Q$ of $\mathcal{D}_{m}$ that intersect it. By Lemma~\ref{lem:7.1}, applied to the truncation of $\mathcal{D}$ to $\mathbb{B}^{m}$, its dimension is therefore at most the largest of the numbers $|w_{Q}|$. On the other hand, the set $\pi_{m}(X)$ contains a cell of each of these grids $Q$, and by Lemma~\ref{lem:6.2}(3) such a cell projects onto an open subset of $\mathbb{B}^{w_{Q}}$. Thus $\dim \pi_{m}(X) \ge |w_{Q}|$ for each of them, and
\[
\dim \pi_m(X) = \max\{|w_Q| : Q \in \mathcal{D}_m,\ Q \cap \pi_m(X) \neq \emptyset\}.
\]
(b) Let $x \in \mathbb{B}^{m}$. By Lemma~\ref{lem:6.9} the fibers $P_{x}$ of the grids of $\mathcal{D}$ lying over $x$ form a cylindrical grid decomposition $\mathcal{D}^{x}$ of $\mathbb{B}^{n}$ definable in $\mathcal{R}^{\circ}$, in which $P_{x}$ has type $v_{P}$ when $P$ has type $(u_{P}, v_{P})$ with $u_{P} \in \{0,1\}^{m}$, and $X_{x}$ is compatible with $\mathcal{D}^{x}$. By Lemma~\ref{lem:7.1}, applied to $\mathcal{D}^{x}$,
\[
d = \dim X_x = \max\{|v_P| : P \subseteq X \text{ lies over } x\} \quad \text{for every } x \in \pi_m(X).
\]
Now let $P \subseteq X$ be a grid of $\mathcal{D}$, and let $Q \in \mathcal{D}_{m}$ be the grid with $\pi_{m}(P) \subseteq Q$, so that $P$ lies over every $x \in \pi_{m}(P) \subseteq Q \cap \pi_{m}(X)$. Then, by (a) and (b),
\[
|w_P| = |w_Q| + |v_P| \le \dim \pi_m(X) + d,
\]
so $\dim X \le \dim \pi_{m}(X) + d$. Conversely, by (a) there is $Q \in \mathcal{D}_{m}$ with $Q \cap \pi_{m}(X) \ne \emptyset$ and $|w_{Q}| = \dim \pi_{m}(X)$. Let $x \in Q \cap \pi_{m}(X)$. By (b) there is a grid $P \subseteq X$ of $\mathcal{D}$ over $x$ with $|v_{P}| = d$, and $\pi_{m}(P) \subseteq Q$. Hence
\[
\dim X \ge \dim P = \dim \pi_m(X) + d. \qedhere
\]
\end{proof}

Theorem C, Corollary~\ref{cor:6.8}, \cite[2.2]{HM20} and Theorem~\ref{thm:7.2} together show that the naive dimension, restricted to the sets definable in $\mathcal{R}^{\circ}$, is a dimension function in the sense of van den Dries \cite{vdD89}. Indeed, the axioms (Dim 1) and (Dim 3) hold by definition, and (Dim 2) holds, since $\operatorname{ind}(A \cup B) = \max(\operatorname{ind} A, \operatorname{ind} B)$. For (Dim 4), the sets $\{x \in \mathbb{R}^{m} : \operatorname{ind} X_{x} \ge k\}$ are definable in $\mathcal{R}^{\circ}$, and the dimension of a set is the sum of the dimensions of its projection and its fibers by Theorem~\ref{thm:7.2}, applied to a coordinate projection. This proves the conjecture of Fornasiero \cite[Conjecture 7.1]{F11} for the sets definable in the open core of an expansion of the real field that does not define $\mathbb{Z}$. For all sets definable in $\mathcal{R}$, the conjecture remains open.

\section*{Notation}

{\small
\begin{longtable}{@{}p{0.26\textwidth}p{0.48\textwidth}p{0.16\textwidth}@{}}
\toprule
\textbf{Symbol or term} & \textbf{Meaning} & \textbf{Where} \\
\midrule
$\mathbb{B}, \mathbb{B}^{n}, H_{n}$ & the interval $(-1, 1)$, the open box, and the normalization $\mathbb{R}^{n} \to \mathbb{B}^{n}$ & Section~\ref{sec:2.4} \\
$D_{\Sigma}, \Sigma_{k}, \operatorname{Bool}(\mathcal{K})$ & projections of closed definable sets; the projective hierarchy over them; finite Boolean combinations of sets in $\mathcal{K}$ & Definitions~\ref{def:2.1}, \ref{def:2.9} \\
$D, n_{d}, J_{d}$ & a sequence set; the number of gaps of $Z_{x}$ of width greater than $d$; the set where it jumps & Definitions~\ref{def:2.12}, \ref{def:3.4} \\
$\Lambda(Z), E_{\mathrm{lsc}}(Z)$ & the points where the fiber map of $Z$ is not lower semicontinuous, and the closure of their projection & Section~\ref{sec:3.1} \\
gap, width, $g_{Z}(x, y)$ & connected components of $\mathbb{B} \setminus Z_{x}$, their length, and the gap of $Z_{x}$ containing $y$ & Definitions~\ref{def:3.3}, \ref{def:3.4} \\
$O_{Z}$ & the good base of $Z$ & Definition~\ref{def:3.4} \\
$E_{\mathrm{lam}}(Z)$ & the exceptional set for the lamination of $Z$ & Definition~\ref{def:3.4} \\
band $(\ell, r)$ & a set $\{\ell < y < r\}$ over a connected set, with $\ell < r$ continuous & Definition~\ref{def:4.3} \\
complementary band & a band whose fibers are gaps & Definition~\ref{def:4.3} \\
$\Psi, T$, leaves & a lamination, its transversal and its leaves & Definition~\ref{def:4.1} \\
sublamination & a union of leaves & Definition~\ref{def:4.1} \\
$X_{1} \diamond X_{2}$ & the fiber product over the common base & Definition~\ref{def:4.8} \\
laminated over $U$ & laminated over every connected component of an open set $U$ & Definition~\ref{def:4.1} \\
$\Gamma$ & a closed definable set in one fiber coordinate laminated over an open set, with its complementary bands & Definitions~\ref{def:4.1}, \ref{def:4.3} \\
$K \diamond \Gamma, K \times \mathbb{B}$ & the fiber products of a laminated set $K$ with $\Gamma$ and with $\mathbb{B}$, laminated over $U$ and over the complementary bands of $\Gamma$ & Lemma~\ref{lem:4.11} \\
$\mathcal{D}$, grids, cells, compatible & a cylindrical grid decomposition, its grids and their connected components, and unions of grids & Definition~\ref{def:6.1} \\
subgrid & a nonempty definable union of cells of a grid & Section~\ref{sec:6.1} \\
grid over $Q$ & a set satisfying the conditions of Definition~\ref{def:6.1} relative to a grid $Q$ one level below & Section~\ref{sec:6.1} \\
$\mathcal{D}$ in $\mathcal{K}, \mathcal{D}$ definable in $\mathcal{R}^{\circ}$ & the grids of every level of $\mathcal{D}$ lie in $\mathcal{K}$, or are definable in $\mathcal{R}^{\circ}$ & Section~\ref{sec:6.1} \\
$w, \pi_{w}, \mathbb{B}^{w}, \|w\|$ & a type in $\{0,1\}^{n}$, the projection onto the coordinates $j$ with $w_{j} = 1$, its image, and the dimension & Definition~\ref{def:6.1} \\
$\mathcal{D}_{i}$, truncation, open grid & the partition of $\mathbb{B}^{i}$ in $\mathcal{D} = (\mathcal{D}_{0}, \dots, \mathcal{D}_{n})$, the decomposition $(\mathcal{D}_{0}, \dots, \mathcal{D}_{i})$, and a grid of type $(1, \dots, 1)$ & Definition~\ref{def:6.1} \\
ind, dim, Dim & the topological, the naive and the Assouad dimension & Section~\ref{sec:7} \\
\bottomrule
\end{longtable}}

\bibliographystyle{amsalpha}
\bibliography{references}

\end{document}